\pdfoutput=1
\RequirePackage{ifpdf}
\ifpdf 
\documentclass[pdftex]{sigma}
\else
\documentclass{sigma}
\fi

\numberwithin{equation}{section}

\newtheorem{Theorem}{Theorem}[section]
\newtheorem{Corollary}[Theorem]{Corollary}
\newtheorem{Lemma}[Theorem]{Lemma}
\newtheorem{Proposition}[Theorem]{Proposition}

\theoremstyle{definition}
\newtheorem{Remark}[Theorem]{Remark}

\def\beql#1{\begin{equation}\label{#1}}

\newcommand{\beq}{\begin{equation}}
\newcommand{\eeq}{\end{equation}}

\newcommand{\ben}{\begin{equation*}}
\newcommand{\een}{\end{equation*}}

\newcommand{\bth}{\begin{Theorem}}
\renewcommand{\eth}{\end{Theorem}}

\newcommand{\bpr}{\begin{Proposition}}
\newcommand{\epr}{\end{Proposition}}

\newcommand{\ble}{\begin{Lemma}}
\newcommand{\ele}{\end{Lemma}}

\newcommand{\bco}{\begin{Corollary}}
\newcommand{\eco}{\end{Corollary}}

\newcommand{\bre}{\begin{Remark}}
\newcommand{\ere}{\end{Remark}}

\newcommand{\bpf}{\begin{proof}}
\newcommand{\epf}{\end{proof}}

\newcommand{\Ab}{\bar{\rm A}}
\newcommand{\al}{\alpha}
\newcommand{\Ar}{{\rm A}}
\newcommand{\At}{\widetilde{A}}

\newcommand{\be}{\beta}
\newcommand{\Bt}{\widetilde{B}}
\newcommand{\bt}{ \raise-0.5pt\hbox{\small$\boxtimes$} }

\newcommand{\CC}{\mathbb{C}}
\newcommand{\Cc}{\mathcal{C}}
\newcommand{\Cr}{{\rm C}}
\newcommand{\Ct}{\widetilde{C}}

\newcommand{\Dc}{\mathcal{D}}
\newcommand{\di}{\partial}
\newcommand{\De}{\Delta}
\newcommand{\de}{\delta}
\newcommand{\degpr}{{\rm deg}^{ \prime}}
\newcommand{\Det}{\Delta^{\prime}}
\newcommand{\Dr}{{\rm D}}
\newcommand{\Dt}{\widetilde{D}}

\newcommand{\Ec}{\mathcal{E}}
\newcommand{\End}{{\rm{End} }}
\newcommand{\Et}{{\widetilde{E}}}

\newcommand{\fand}{\qquad\text{and}\qquad}
\newcommand{\fb}{\bar{f}}

\newcommand{\ga}{\gamma}
\newcommand{\gl}{\mathfrak{gl}}
\newcommand{\gr}{{\rm gr} }
\newcommand{\grpr}{{\rm gr}^{ \prime}}
\newcommand{\Gt}{\widetilde{G}}

\newcommand{\h}{\mathfrak h}
\newcommand{\He}{\mathfrak H}
\newcommand{\Hom}{{\rm{Hom} }}
\newcommand{\Ht}{\widetilde{H}}

\newcommand{\id}{{\rm id}}
\newcommand{\Ib}{ \overline{\hspace{-0.5pt}\rm I\hspace{-0.5pt}} }
\newcommand{\io}{\iota}
\newcommand{\Ir}{{\rm I}}

\newcommand{\Jb}{ \overline{\!\rm J\hspace{-0.5pt}} }
\newcommand{\Jp}{{\rm J}^{ \prime}}
\newcommand{\Jpb}{ \overline{\!\rm J\hspace{-1pt}} ^{ \prime}}
\newcommand{\Jr}{{\rm J}}

\newcommand{\la}{\lambda}
\newcommand{\lap}{\la^{\ast}}

\newcommand{\mup}{\mu^{\ast}}

\newcommand{\n}{\mathfrak n}

\newcommand{\np}{{\mathfrak n}^{ \prime}}

\newcommand{\om}{\omega}
\newcommand{\op}{\oplus}
\newcommand{\ot}{\otimes}

\newcommand{\p}{\mathfrak p}
\newcommand{\PD}{{\rm PD}}
\renewcommand{\Pr}{{\rm P}}

\newcommand{\q}{\mathfrak q}
\newcommand{\qp}{\q^{ \prime}}
\newcommand{\QQ}{\mathbb{Q}}

\newcommand{\Rt}{\widetilde{R}}

\newcommand{\Sc}{{\mathcal S}}
\newcommand{\si}{\sigma}
\newcommand{\so}{\mathfrak{so}}
\renewcommand{\sp}{\mathfrak{sp}}
\newcommand{\Sr}{{\rm S}}
\newcommand{\Sym}{\mathfrak S}

\newcommand{\U}{{\rm U}}
\newcommand{\Uo}{\overline{\U(\h)} }
\newcommand{\up}{\upsilon}

\newcommand{\ve}{\varepsilon}
\newcommand{\vp}{\varphi}

\newcommand{\Y}{{\rm Y}}

\newcommand{\Zr}{{\rm Z}}

\newcommand{\ZZ}{\mathbb{Z}}

\begin{document}

\allowdisplaybreaks

\renewcommand{\PaperNumber}{123}

\FirstPageHeading

\ShortArticleName{Yangians and Degenerate Affine Hecke Algebras}

\ArticleName{Yangians and Degenerate Affine Hecke Algebras}

\Author{Sergey KHOROSHKIN~$^{\rm a}$ and Maxim NAZAROV~$^{\rm b}$}

\AuthorNameForHeading{S.~Khoroshkin and M.~Nazarov}

\Address{$^{\rm a)}$~Faculty of Mathematics, Israel Institute of Technology, Haifa 3200003, Israel}
\EmailD{\mail{skhoroshkin@gmail.com}}

\Address{$^{\rm b)}$~Department of Mathematics, University of York, York YO10 5GH, UK}
\EmailD{\mail{maxim.nazarov@york.ac.uk}}

\ArticleDates{Received May 17, 2026, in final form December 10, 2026; Published online December 18, 2026}

\Abstract{We give a~detailed account of two known constructions related to the degenerate affine Hecke algebra $\mathfrak H_n$ of the general linear Lie algebra $\mathfrak{gl}_{n} $. The first of them is a~functor from the category of modules over another Lie algebra $\mathfrak{gl}_{m}$ to the category of $\mathfrak H_n $-modules, due to Cherednik. The second of them is a~functor from the latter category to the category of modules over the Yangian ${\rm Y}(\mathfrak{gl}_N)$ of yet another general linear Lie algebra $\mathfrak{gl}_N $, due to Drinfeld. We use the composition of the two functors to establish a~correspondence between the ``extremal cocycle'' on the symmetric group $\mathfrak{S}_m$ defined by Zhelobenko and intertwining operators on tensor products of evaluation modules over ${\rm Y}(\mathfrak{gl}_N)$. We establish a~connection between that composition and the centralizer construction of ${\rm Y}(\mathfrak{gl}_N)$ found by Olshanski.}


\Classification{16T20; 17B37}

\section{Introduction}\label{sec:intro}

The main subject of this survey article is a~Hopf algebra which
appeared in the framework of the {\it quantum inverse scattering method}
introduced by Faddeev, Sklyanin and their collaborators,
see, for instance,~\cite{f:im,ks,s,s:qv,stf}.
This algebra then became a~part of a~particular family
of examples in the theory of quantum groups due to Drinfeld
\cite{d:ha,d:qg,d:nr}. He gave to this family the name
\textit{Yangians} in honour of
the author of a~seminal work~\cite{y}. The Yangian which we are considering
corresponds to the general linear Lie algebra $\gl_N$.
It is a~canonical deformation of the universal enveloping
algebra of the polynomial current Lie algebra $\gl_N[ t ]$
in the class of Hopf algebras. We denote this Yangian by $\Y(\gl_N)$.
Its definition is given in our Section~\ref{sec:yang}.

Another subject of this article is an associative algebra coming from the
representation theory of $p $-adic groups. For any prime number $p$,
take the general linear group $\operatorname{GL}_n$ over the
field $\QQ_{ p}$. Its {\it Iwahori subgroup}
consists of all $n\times n$ matrices
with entries from the ring of $p $-adic integers
$\ZZ_{ p}$
and with the determinant in $\ZZ_{ p}^\times$
such that the entries below the main diagonal are in 
$p \ZZ_{ p} $.
The corresponding affine Hecke algebra is the convolution algebra
of all complex-valued, compactly supported functions on
$\operatorname{GL}_n$ which are invariant under left and right translations
by the Iwahori subgroup, see, for instance,~\cite{h:cm}.
Once this algebra is presented by generators and relations,
the prime number $p$ can be replaced by a~complex parameter.
By tending the parameter to $1$, one defines the degenerate
affine Hecke algebra of $\operatorname{GL}_n$, see~\cite{l:jams} for details
of this step. We denote the latter algebra by~$\He_n $.
Its presentation by generators and relations is given
in our Section~\ref{sec:daha}.
 A~connection between the degenerate affine Hecke algebra $\He_n$ and
the Yangian $\Y(\gl_N)$ was also discovered by Drinfeld~\cite{d:fa}.
He introduced a~functor from the category
of all $\He_n $-modules to the
category of modules of the Yangian $\Y(\gl_N)$.
We denote this functor by~$\Dc_n$. Its definition
is given in Section~\ref{sec:drinfun}.
This functor maps an irreducible module to an irreducible one or to zero.
We include the proof of this known property.
The family of functors $\Dc_1, \Dc_2, \dots$
also has another principal property. For any positive integer~$l$
the tensor product $\He_{ l}\otimes\He_n$ can be regarded as a~subalgebra of $\He_{ l+n}$. Let~$U$ and~$W$ be any
modules over the algebras $\He_{ l}$ and $\He_n$, respectively.
Consider $U\ot W$ as a~module over that subalgebra of $\He_{ l+n}$.
It turns out that the functor
$\Dc_{ l+n}$ maps the $\He_{ l+n} $-module
induced from $U\ot W$ to the tensor product
$\Dc_l(U)\ot\Dc_n(W)$ of modules over the Yangian $\Y(\gl_N)$.
This property is also known, and we include its proof
in Section~\ref{sec:drinfun}.

There is also a~remarkable connection between $\He_n $-modules and
modules over the Lie algebra~$\gl_{ m}$
for any positive integer $m$.
Namely, there is a~functor from the category of $\gl_{ m} $-modules
to the category of bimodules over $\He_n$ and a~Cartan subalgebra
$\h\subset\gl_{m}$. This functor comes from the works of Cherednik,
see, for instance,~\cite{c:msj}. We denote this functor by~$\Cc_{ m}$.
Its definition is given in our Section~\ref{sec:chefun}.
For any given $\la\in\h^\ast$ and every $\gl_{ m} $-module $V$,
by taking the vectors of weight $\la$ in $\Cc_{ m}(V)$,
we get a~module over the algebra $\He_n$.
This construction yields important results about $\He_n $-modules
by using the representation theory of $\gl_{ m}$,
see, for instance,~\cite{as:jal,s:ejrt,s:aspm}.
In turn, the composition of the functors $\Cc_{ m}$ and $\Dc_n$
can be employed to study $\Y(\gl_N) $-modules.

Degenerate affine Hecke algebras are defined
for all root systems~\cite{l:jams}. But analogues of the functors
$\Cc_{ m}$ and $\Dc_n$
are unknown in any case other than that of $\operatorname{GL}_n$.
Let us now consider the direct sum over $n=1,2, \dots$
of the compositions of the two functors. To that sum we can
add the functor which maps any $\gl_{ m} $-module
to the space of its coinvariants relative to a~maximal nilpotent
subalgebra $\n\subset\gl_{ m}$. This summand carries the trivial
action of the Yangian, defined via the counit homomorphism $\Y(\gl_N)\to\CC$.
The resulting direct sum
has an analogue for the orthogonal and symplectic Lie algebras
$\so_{ 2 m}$ and $\sp_{ 2 m}$ instead of $\gl_{ m}$.
It was defined in~\cite{kn:sel}.

Affine Hecke algebras are not involved in the definition of the analogue.
The role of $\Y(\gl_N)$
is then played by the {\it twisted Yangians}
introduced by Olshanski~\cite{o:ty}.
These are certain one-sided coideal subalgebras of $\Y(\gl_N)$ corresponding to the symplectic and orthogonal
subalgebras $\sp_N$ and $\so_N$
of the Lie algebra $\gl_N$. In the case of $\sp_N$, the
number $N$ is even. The present
article does not state the definition of this analogue
but can be used as an introduction to its details.
This survey presents known results only.
Where helpful, we give more details of known proofs.
We also provide an extensive list of references, with our
notes on them collected in Section~\ref{sec:bibnot}.

\section{Degenerate affine Hecke algebra}\label{sec:daha}

Let us recall the definition of the
\textit{degenerate affine Hecke algebra}~$\He_n$
corresponding to the general linear group $\operatorname{GL}_n$ over a~local
non-Archimedean field. Here 
$n$ is any positive integer.
The unital associative algebra $\He_n$
over the field $\CC$ has generators
$s_1, \dots, s_{n-1}$ and $x_1,\dots,x_n$. The generators~$x{_1, \dots, x_n}$ pairwise commute while the generators
$s_1, \dots, s_{n-1}$ satisfy the defining relations
for the symmetric group $\Sym_n$
$s_p^2=1 $;
$s_p s_{p+1} s_p=s_{p+1} s_p s_{p+1}$ for $ p<n-1$,
$s_p s_q=s_q s_p$ for $ p<q-1 $.
There are also cross-relations
\begin{align}
\label{cross1}
s_{p} x_q&=x_q s_{p}\qquad \text{for} \ q\neq p,p+1 ;
\\
\label{cross2}
s_{p} x_p&=x_{p+1} s_{p}-1.
\end{align}

Let us write $(p,q)\in\Sym_n$
for the transposition of the numbers $p$ and $q$ when $p\neq q$.
For each $q=1,\dots,n$, consider an element
of the symmetric group ring $\CC \Sym_n$
\beql{murel}
z_q=(1,q)+\dots+(q-1,q).
\eeq
In particular, $z_1=0$.
All the $z_1, \dots, z_n$ are called the \textit{Jucys--Murphy elements} of
the ring $\CC \Sym_n$.

\bpr\label{prop:murphy} A~homomorphism $\He_n\to\CC \Sym_n$
can be defined by mapping
\beql{evalhecke}
s_p\mapsto(p,p+1)
\fand
x_q\mapsto z_q.
\eeq
Moreover, an embedding $\CC \Sym_n\to\He_n$ can be defined by mapping
$(p,p+1)\mapsto s_p$.
\epr

\bpf
By definition, the element $z_q$ 
commutes with
each permutation from the subgroup $\Sym_{q-1}\subset\Sym_n $.
This implies that $z_p z_q=z_q z_p$ for $p<q$, and that
${
(p,p+1) z_q=z_q (p,p+1)}
$
for $p+1<q $. The last displayed equality
also holds for $q<p$, directly by~\eqref{murel}. The relation~${
(p,p+1) z_p=z_{p+1} (p,p+1)-1}
$
follows directly from the definitions of the elements
$z_p$ and~$z_{p+1}$ too. Thus we have proved that the
mappings~\eqref{evalhecke} define a~homomorphism of algebras~${\He_n\to\CC \Sym_n}$.

Using the defining relations for
$s_1,\dots,s_{n-1}\in\He_n$, we can define a~homomorphism of algebras~${\CC \Sym_n\to\He_n}$ by mapping $(p,p+1)\mapsto s_p$ for every
$p=1,\dots,n-1$. This homomorphism is injective, because
its composition with the homomorphism~\eqref{evalhecke} is an identity map.
\epf

By using Proposition~\ref{prop:murphy}, we will be regarding
the symmetric group ring $\CC \Sym_n$ as a~subalgebra of $\He_n$
so that $s_p=(p,p+1)$.
Our Proposition~\ref{prop:pbwhecke} will imply that the
free commutative ring~${\CC[x_1,\dots,x_n]}$ can also be regarded as a~subalgebra of $\He_n$.
We will also use the elements of~$\He_n$ 
\beql{driel}
y_q=x_q-z_q,
\qquad \text{where} \quad q=1,\dots,n.
\eeq
The homomorphism $\He_n\to\CC \Sym_n$ defined by~\eqref{evalhecke}
maps $y_q\mapsto0$. For any permutation $s\in\Sym_n$,
\beql{yrel}
s y_q s^{-1}=y_{s(q)}.
\eeq

Indeed, it suffices to verify~\eqref{yrel} when
$s=s_p$ and $p=1,\dots,n-1$. Then~\eqref{yrel} is equivalent to 
\eqref{cross1}, \eqref{cross2}.
The elements $y_1, \dots, y_n$ do not commute but satisty
the commutation relations
\begin{equation}
\label{ycom}
[ y_p,y_q ]=(p,q)\cdot(y_p-y_q).
\end{equation}
Let us prove the equality~\eqref{ycom}.
Both sides of~\eqref{ycom} are antisymmetric in $p$ and $q $,
so it suffices to consider only the case when $p<q $. Then
\begin{align*}
&[ y_p,x_q ]=[ x_p-z_p,x_q ]=0,
\\
&[ y_p,y_q ]=[ y_p,y_q-x_q ]=- [ y_p,z_q ]=
- [ y_p,(p,q) ]=(p,q)\cdot(y_p-y_q),
\end{align*}
where we used~\eqref{yrel}.
The algebra $\He_n$ is generated by the elements
$s\in\Sym_n$ and the elements~${y_1,\dots,y_n }$.
Together with relations in $\CC \Sym_n$, our
\eqref{yrel} and~\eqref{ycom} are defining relations for~$\He_n$.

\bpr\label{prop:pbwhecke} A~basis of the vector space $\He_n$ is formed by the elements
\beql{basishecke}
s y_1^{ d_1}\cdots y_n^{ d_n},
\eeq
where $s$ ranges over $\Sym_n$ and $d_1, \dots, d_n$ range over
the set of non-negative integers.
\epr

\bpf
For any $l=0,1,2,\dots$, one can define a~homomorphism
$\He_n\to\CC \Sym_{l+n}$ by mapping
\beql{evalheckem}
s_p\mapsto( l+p,l+p+1 )
\fand
x_q\mapsto z_{ l+q}
\eeq
for all $p=1,\dots,n-1$ and $q=1,\dots,n$.
The proof of the homorphism property is similar to that
of Proposition~\ref{prop:murphy} and is omitted.
Note that~\eqref{evalhecke} is a~particular case
of the homomorphism~\eqref{evalheckem} corresponding to $l=0$.
For any $l\geqslant0$ the homomorphism~\eqref{evalheckem} maps
$
y_q\mapsto (1,l+q)+\dots+(l,l+q) $.

Take any element~\eqref{basishecke}. 
Choose $l=d_1+\dots+d_n$. Write the image of~\eqref{basishecke} under
\eqref{evalheckem}
as a~linear combination of elements $f\in\Sym_{ l+n}$.
Consider the non-zero terms in this linear combination where the element
$f$ has the maximal number of non-fixed
points in the set $\{ 1,\dots,l \}$.
Every such element $f$ is obtained by multiplying the image of
$s$ under~\eqref{evalheckem} on the right by\!
\beql{arrowprod}
\prod_{q=1}^n\
\Biggl( \prod_{r\in\Sc_q}^{\longrightarrow}
( r,l+q ) \Biggr),
\eeq
where $\Sc_q$ is a~sequence of length $d_q$ and
the concatenated sequence $\Sc_1, \dots, \Sc_n$ is a~permutation
of $1,\dots,l$. In~\eqref{arrowprod}, the arrow
indicates the ordering of factors
determined by the sequence $\Sc_q$ while
the groups of factors
corresponding to $q=1,\dots,n$ are arranged from left to right.
Any such element $f$ uniquely
determines the element $s\in\Sym_n$ and
the exponents $d_1,\dots,d_n$. 
Indeed, by removing the numbers $1, \dots, l$
from the disjoint cycles of $f$
we get a~cycle presentation of the image of $s$ under~\eqref{evalheckem}.
By dividing $f$ on the left
by this image, we recover the product~\eqref{arrowprod}
as an element of $\Sym_{ l+n}$. In the latter element,
the cycle containing $l+q$ has length $d_q+1$.

By using the relations~\eqref{yrel} and~\eqref{ycom},
every element of the algebra
$\He_n$ can be expressed as a~linear combination of the products~\eqref{basishecke}. Take any such a~linear
combination and consider its non-zero terms where the sum
$d_1+\dots+d_n$ is maximal. The above argument shows
that images of the elements~\eqref{basishecke} in these leading terms
by the homomorphism~\eqref{evalheckem} with $l=d_1+\dots+d_n$
are linearly independent in $\CC \Sym_{l+n}$.
\epf

\bco\label{cor:pbwhecke} A~basis of the vector space $\He_n$ is formed by the elements
$s x_1^{d_1}\cdots x_n^{d_n}$,
where $s$ ranges over $\Sym_n$ and $d_1, \dots, d_n$ range over
the set of non-negative integers.
\eco

\section{Cherednik functor}
\label{sec:chefun}

Let $m$ and $n$ be any positive integers.
Let $V$ be any module over the complex general linear Lie algebra
$\gl_{ m}$. Let $E_{ab}\in\gl_{ m}$ with $a,b=1,\dots,m$ be the
standard matrix units. To avoid confusion,
the image of $E_{ab}$ in the associative algebra
$\End\CC^m$ will be denoted by $e_{ab}$.
Consider the tensor product \smash{$V\ot\bigl(\CC^m\bigr)^{\ot n}$}
of $\gl_{ m} $-modules. Here each of the $n$
tensor factors $\CC^m$ is a~copy of the natural $\gl_{ m} $-module. Let us use the indices
$1, \dots, n$ to label these tensor factors.
For every index $p=1,\dots,n$, introduce a~linear operator
on the vector space $\bigl(\CC^m\bigr)^{\ot n}$
\ben
e^{(p)}_{ab}=1^{ \ot (p-1)}\ot e_{ab}\ot1^{ \ot (n-p)}.
\een

\bpr\label{prop:ast}
An action of the algebra $\He_n$ on the space
\smash{$V\ot\bigl(\CC^m\bigr)^{\ot n}$} can be defined as follows:
the group $\Sym_n\subset \He_n$ acts naturally by
permutations of the $n$ tensor factors $\CC^m$, while any element
$y_p\in\He_n$ acts as
\beql{yact}
\sum_{a,b=1}^m E_{ ba}\ot e_{ab}^{(p)}
\in\U(\gl_{ m})\ot\End(\CC^m)^{\ot n}.
\eeq
Furthermore,
this action of $\He_n$ commutes with the diagonal action of
$\gl_{ m}$ on \smash{$V\ot\bigl(\CC^m\bigr)^{\ot n} $}.
\epr

\begin{proof}
The defining relation~\eqref{yrel} is obviously satisfied in this
representation of the algebra $\He_n$ by operators on
$V\ot\bigl(\CC^m\bigr)^{\ot n} $.
To verify the relation~\eqref{ycom} in this representation, let us
denote by $Y_p$ the element~\eqref{yact}.
For any indices $p,q=1,\dots,n$ with $p\neq q$, we have the equalities
\begin{align*}
[ Y_p,Y_q ]
&=
\sum_{a,b,c,d=1}^m
\big[ E_{ ba}\ot e_{ab}^{(p)},E_{dc}\ot e_{cd}^{(q)} \big]=
\sum_{a,b,c,d=1}^m
\bigl( \de_{ad} E_{ bc}-\de_{bc} E_{da}\bigr)\ot
e_{ab}^{(p)} e_{cd}^{(q)}
\\
&=
\sum_{a,b,c=1}^m E_{ bc}\ot e_{ab}^{(p)} e_{ca}^{(q)}
-
\sum_{a,b,d=1}^m E_{da}\ot e_{ab}^{(p)} e_{ bd}^{(q)},
\end{align*}
where square brackets denote the commutator.
Multiplying on the left
the sum over~$a$,~$b$,~$c$ by the element of
\smash{$\U(\gl_{ m})\ot\End\bigl(\CC^m\bigr)^{\ot n}$}
corresponding to the transposition $(p,q)\in\Sym_n$
results in exchanging the first indices $a$ and $c$ in the factors
\smash{$e_{ab}^{(p)}$} and \smash{$e_{ca}^{(q)}$} in every summand. Since~\smash{$
\sum_{a=1}^m e_{aa}^{(q)}=1 $},
the resulting sum equals
\smash{$
\sum_{b,c=1}^m E_{ bc}\ot e_{cb}^{(p)}=Y_p $}.
Multiplying on the left~the sum over $a$, $b$, $d$ by the element of
$\U(\gl_{ m})\ot\End\bigl(\CC^m\bigr)^{\ot n}$
corresponding to the transposition~$(p,q)$,
we similarly get the element $Y_q $.
This completes the proof of the first assertion of the proposition.

The proof of the second assertion consists of a~direct verification
that for any $p=1,\dots,n$ and $c,d=1,\dots,m$
the element~\eqref{yact} commutes with the sum
\ben
E_{cd}\ot1+1\ot\bigl( e_{cd}^{(1)}+\dots+e_{cd}^{(n)} \bigr),
\een
which describes the action of $E_{cd}\in\gl_{ m}$
on \smash{$V\ot\bigl(\CC^m\bigr)^{\ot n} $}. We omit the verification.
The mutual commuting of the actions of $\Sym_n$ and $\gl_{ m}$ on
\smash{$V\ot\bigl(\CC^m\bigr)^{\ot n}$} is obvious.
\epf

Let us now consider the {triangular decomposition}
of the Lie algebra $\gl_{ m}$,
$
\gl_{ m}=\n\oplus\h\oplus\np$
where $\h$ is the Cartan subalgebra of $\gl_{ m}$ with the basis vectors
$E_{11},\dots, E_{mm} $. Here
$\n$ and~$\np$ are the nilpotent
subalgebras of $\gl_{ m}$
spanned respectively by the elements $E_{ ba}$ and
$E_{ab}$ for all~${a,b=1,\dots,m}$ such that $a<b $.
For any $\gl_{ m} $-module $W$, let us denote by
$W_{\n}$ the vector space $W/( \n W)$ of the
{\it coinvariants} of the action of the subalgebra $\n\subset\gl_{ m}$ on $W$.
Note that the Cartan subalgebra $\h\subset\gl_{ m}$ acts on
the vector space $W_{\n}$.

Now consider the tensor product
$W=V\ot\bigl(\CC^m\bigr)^{\ot n}$ as a~left module over the algebra $\He_n $.
The action of $\He_n$ on this module commutes with the
action of the Lie algebra $\gl_{ m}$,
and hence with the action of the subalgebra $\n\subset\gl_{ m} $.
So the space $\bigl( V\ot\bigl(\CC^m\bigr)^{\ot n}\bigr)_{ \n}$
of coinvariants of the action of $\n$
is a~quotient of the $\He_n$-module \smash{$V\ot\bigl(\CC^m\bigr)^{\ot n}$}.
We get a~functor from the category of all
$\gl_{ m} $-modules to the category of bimodules over
the Lie algebra $\h$ and the associative algebra~$\He_n\!$
\beql{cherfun}
V\mapsto\bigl( V\ot(\CC^m)^{\ot n}\bigr)_{ \n}.
\eeq
We will denote it by $\Cc_{ m}$ and call
the \textit{Cherednik functor},
see, for instance,~\cite[Section 2.2]{c:msj} and our Section~\ref{sec:bibnot}.
We will study the composition of $\Cc_{ m}$
with another functor defined in our Section~\ref{sec:drinfun}.
The dependence of the functor $\Cc_{ m}$ on the other parameter $n$
is implicit in our notation.

\section[Yangian of gl\_N]{Yangian of $\boldsymbol{\gl_N}$}
\label{sec:yang}

Let $N$ be a~positive integer.
The \textit{Yangian} of the Lie algebra $\gl_N$
is a~unital associative algebra over the complex field $\CC$ denoted by
$\Y(\gl_N)$ and defined as follows.
The algebra $\Y(\gl_N)$ has a~set of
generators \smash{$T_{ij}^{ (r)}$} where $r=1,2,\dots$ and
$i,j=1,\dots,N$. Defining relations for these generators
are written by using two indeterminates $u$ and $v$.
Introduce the formal power series in $u^{-1}$
\beql{tiju}
T_{ij}(u) = \de_{ij} + T^{ (1)}_{ij} u^{-1} + T^{ (2)}_{ij}u^{-2}+\cdots
\eeq
with coefficients in $\Y(\gl_N)$.
The relations in $\Y(\gl_N)$ can be then written as
\beql{defrel}
(u-v) [ T_{ij}(u),T_{kl}(v) ]=
T_{kj}(u) T_{il}(v)-T_{kj}(v) T_{il}(u),
\eeq
where $i,j,k,l=1,\dots,N$ and the square brackets denote the commutator.
The indeterminates~$u$ and $v$ are assumed to be commuting
with each other and with the elements of $\Y(\gl_N)$.

Now consider the universal enveloping algebra $\U(\gl_N) $.
It immediately follows from the above definition
that a~surjective homomorphism $\pi_N\colon \Y(\gl_N)\to\U(\gl_N)$
can be defined by mapping
\beql{eval}
\pi_N\colon\
T_{ij}(u)\mapsto \delta_{ij}+E_{ij} u^{-1}.
\eeq
It is called
the {\it evaluation homomorphism} for $\Y(\gl_N)$.
There also is an injective homomorphism\!
\beql{embed}
\U(\gl_N)\to\Y(\gl_N)\colon E_{ij}\mapsto T_{ij}^{ (1)}.
\eeq
For a~proof of the homomorphism property of~\eqref{embed}, see
\cite[Section 1.1]{m:ams} or~\cite[Section 1]{n:jjm}.
The injectivity of~\eqref{embed} follows from the observation
that the composition of~\eqref{embed} with the evaluation homomorphism
$\pi_N$ is the identity map on $\U(\gl_N)$.

Further, one can define an involutive automorphism $\theta_N$ of the algebra
$\Y(\gl_N)$ by mapping
\beql{sin}
\theta_N\colon\
T_{ij}(u)\mapsto T_{ji}(-u).
\eeq
For a~proof of the homomorphism property of $\theta_N$, see
\cite[Section 1.3]{m:ams} or~\cite[Section 3]{n:jjm}.

Furthermore, the defining relations~\eqref{defrel} imply that for
any $t\in\CC$ an automorphism $\tau_{\hspace{1pt}t}$ of the algebra
$\Y(\gl_N)$ can be defined by mapping
\beql{shift}
\tau_{\hspace{1pt}t}\colon\
T_{ij}(u)\mapsto T_{ij}(u-t).
\eeq
Here the formal power series in $(u-t)^{-1}$ should be re-expanded in
$u^{-1} $.

The defining relations~\eqref{defrel} arise from their matrix form.
Let us introduce the $N\times N$ matrix~$T(u)$ whose $ij$-th
entry is the series $T_{ij}(u)$. We will also regard $T(u)$ as an element
of the algebra $\End\CC^N\ot \Y(\gl_N) \bigl[\bigl[u^{-1}\bigr]\bigr]$. Then
\beql{tutens}
T(u)=\sum_{i,j=1}^N e_{ij}\ot T_{ij}(u),
\eeq
where $e_{ij}\in\End\CC^N$ are the standard matrix units.
Using the element~\eqref{tutens},
the relations~\eqref{defrel} can be rewritten as follows.

Like in Section~\ref{sec:chefun},
for $p=1,\dots,n$ introduce a~linear operator
on the vector space \smash{$\bigl(\CC^N\bigr)^{\ot n}$}
\beql{epij}
e^{(p)}_{ij}=
1^{ \ot (p-1)}\ot e_{ij}\ot1^{ \ot (n-p)}.
\eeq
Here we identify the algebra
$\End\bigl(\CC^N\bigr)^{\ot n}$ with $\bigl(\End\CC^N\bigr)^{\ot n}$.
If $O$ is any element of
\smash{$\bigl(\End\CC^N\bigr)^{\ot 2}$},
then for $p,q=1,\dots,n$ with $p\neq q$ we will denote by $O_{pq}$
the image of $O$ under the embedding
\beql{ee2n}
\bigl(\End\CC^N\bigr)^{\ot 2}\to\bigl(\End\CC^N\bigr)^{\ot n}\colon\
e_{ij}\ot e_{kl}\mapsto {\rm e}^{(p)}_{ij} {\rm e}^{(q)}_{kl}.
\eeq

Now consider the linear operator $P$ on the vector space $\bigl(\CC^N\bigr)^{\ot 2}$
exchanging the two tensor factors. By identifying the algebra
\smash{$\End\bigl(\CC^N\bigr)^{\ot 2}$} with \smash{$\bigl(\End\CC^N\bigr)^{\ot 2}$}, we can write
\beql{pmatrix}
P=\sum_{i,j=1}^N e_{ij}\ot e_{ji}\in\bigl(\End\CC^N\bigr)^{\ot 2}.
\eeq
The rational function
\beql{rmatrix}
R(u)=1-P u^{-1}
\eeq
with values in \smash{$\bigl(\End\CC^N\bigr)^{\ot 2}$} is
the {\it Yang} $R$-{\it matrix}.
Here and below, we write $1$ instead of
$1\ot 1$~for brevity.
The element~\eqref{rmatrix} satisfies the Yang--Baxter relation
in the algebra $\bigl(\End \CC^N\bigr)^{\ot3}(u,v)$
\beql{ybe}
R_{12}(u) R_{13}(u+v) R_{23}(v)=
R_{23}(v) R_{13}(u+v) R_{12}(u).
\eeq
This fact is well known and can be easily verified.
We will also use the rational function
\beql{rtmatrix}
\Rt (u)=1-{Q} {u^{-1}}
\eeq
with values in \smash{$\bigl(\End\CC^N\bigr)^{\ot 2}$},
where
\beql{qmatrix}
Q=\sum_{i,j=1}^N e_{ij}\ot e_{ij}\in\bigl(\End\CC^N\bigr)^{\ot 2}.
\eeq
So the function
\eqref{rtmatrix} can be obtained from~\eqref{rmatrix}
by matrix transposition
in either tensor factor of \smash{$\bigl(\End\CC^N\bigr)^{\ot 2}$}.
Note that $Q$ is a~rank one operator
on $\CC^N\ot\CC^N$ such that $Q^2=N Q$.

We will also use the tensor product algebra
$\bigl(\End\CC^N\bigr)^{\ot n}\ot\Y(\gl_N)$.
For every $p=1,\dots,n$, introduce a~formal power series in $u^{-1}$
with the coefficients from the latter algebra,
\ben
T_p(u)=\sum_{i,j=1}^N e^{(p)}_{ij}\ot T_{ij}(u).
\een
Using these series when $n=2$,
the defining relations~\eqref{defrel} are equivalent to a~single equality
\beql{ternary}
(R(u-v)\ot1) T_1(u) T_2 (v)=T_2 (v) T_1(u) (R(u-v)\ot1).
\eeq
To verify the equivalence, both sides of~\eqref{ternary}
should be multiplied by $u-v$. Then the proof
becomes straightforward, see, for instance,
\cite[Section 1.2]{m:ams} or~\cite[Section 2]{n:jjm}.

The element~\eqref{tutens} is invertible as a~formal power series in $u^{-1}$
with coefficients in the algebra~${\End\CC^N\ot\Y(\gl_N)}$.
We can define an involutive automorphism $\om_N$ of 
$\Y(\gl_N)$ by mapping
\begin{gather}\label{1.51}
\id\ot\om_N\colon \ T(u)\mapsto T(-u)^{-1}.
\end{gather}
For a~proof of the homomorphism property of $\om_N$, again see
\cite[Section 1.3]{m:ams} or~\cite[Section 3]{n:jjm}.

The Yangian $\Y(\gl_N)$ is a~Hopf algebra with comultiplication
homomorphism
\beql{Delta}
\De\colon \
\Y(\gl_N)\to\Y(\gl_N)\ot\Y(\gl_N)\colon \
T_{ij}(u)\mapsto
\sum_{k=1}^N
T_{ik}(u)\ot T_{kj}(u)
\eeq
and the counit homomorphism $\Y(\gl_N)\to\CC$ which maps
every generator \smash{$T_{ij}^{ (r)}$} to zero. Similarly to~\eqref{1.51},
the antipodal antiautomorphism
of $\Y(\gl_N)$ is defined by mapping
$T(u)\mapsto T(u)^{-1} $.
For verification of the Hopf algebra axioms, see~\cite[Section 1.5]{m:ams}
or~\cite[Section~4]{n:jjm}. Note that the embedding
$\U(\gl_N)\to\Y(\gl_N)$ defined by~\eqref{embed}
is that of Hopf algebras.

We will also use the comultiplication $\Det$
on $\Y(\gl_N)$ \textit{opposite} to the comultiplication
$\De$ defined by the assignment~\eqref{Delta}.
By definition, the map
\ben
\Det\colon \ \Y(\gl_N)\to\Y(\gl_N)\ot\Y(\gl_N)
\een
is just the composition of the comultiplication $\Delta$
with the linear operator on the tensor product~${\Y(\gl_N)\ot\Y(\gl_N)}$
which exchanges the two tensor factors. Thus we have
\ben
\Det\colon \ T_{ij}(u) \mapsto
\sum_{k=1}^N
T_{kj}(u)\ot T_{ik}(u).
\een
With the comultiplication $\Det$
the Yangian $\Y(\gl_N)$ is also a~Hopf algebra. The counit maps for~$\De$ and $\Det$ are the same, whereas the antipodal maps
are inverse to each other. The involutive automorphism~\eqref{sin} of
associative algebra $\Y(\gl_N)$ exchanges the comultiplications $\De$ and $\Det$,
\beql{deltaex}
\De\circ\theta_N=(\theta_N\ot\theta_N)\circ\Det.
\eeq
This property of the automorphism $\theta_N$
immediately follows from the definitions~\eqref{sin} and~\eqref{Delta}.

There are two natural ascending filtrations on
the associative algebra $\Y(\gl_N)$. The first one is defined by setting
the degree
\smash{$
\deg T_{ij}^{(r)}=r
$}
for each $r\geqslant1$.
Let us denote by \smash{$X_{ij}^{(r)}$} the image of the generator \smash{$T_{ij}^{ (r)}$}
in the degree $r$ component of the corresponding graded algebra
$\gr \Y(\gl_N)$.
It follows from the defining relations~\eqref{defrel}
that all these images pairwise commute.
They are also algebraically independent, see below.

The second filtration on $\Y(\gl_N)$ is defined by setting
\smash{$
\degpr T_{ij}^{(r)}=r-1 $}.
Here we use the superscript ${}^\prime$ to distinguish this filtration
from the first one.
Let $\grpr \Y(\gl_N)$ be the corresponding graded algebra.
Let \smash{$Y_{ij}^{ (r)}$} be the image of \smash{$T_{ij}^{(r)}$}
in the component of $\grpr \Y(\gl_N)$ of degree $r-1$.

The graded algebra $\grpr \Y(\gl_N)$
inherits from $\Y(\gl_N)$ the Hopf algebra structure.
By~\eqref{Delta}, for every $r\geqslant1$
the comultiplication homomorphism, the counit homomorphism
and the antipodal antiautomorphism on
the Hopf algebra $\grpr \Y(\gl_N)$ map the element
\smash{$Y_{ij}^{ (r)}$} respectively to
\ben
Y_{ij}^{ (r)}\ot1+1\ot Y_{ij}^{ (r)},\quad
0 \quad \text{and} \quad -Y_{ij}^{ (r)}.
\een

Now consider the polynomial current Lie algebra $\gl_N[ t ]$.
It has a~basis of the elements $
E_{ij}, E_{ij} t, E_{ij} t^2, \dots$,
where $i,j=1,\dots,N$ and $t$ is a~complex variable.
It turns out that the mappings
\beql{asshom}
E_{ij} t^{ r-1}
\mapsto
Y_{ij}^{ (r)}
\eeq
define an isomorphism of associative algebras
$\U(\gl_N[ t ])\to\grpr \Y(\gl_N)$.
For two different proofs of this fact, see~\cite[Section 4]{m:ams}
and~\cite[Section~8]{n:jjm}.
Due to the Poincar\'e --Birkhoff --Witt theorem,
for~${\U(\gl_N[ t ])}$ this fact also implies that the generators
\smash{$X_{ij}^{(r)}$} of the commutative algebra $\gr \Y(\gl_N)$
are algebraically independent.

Further, the universal enveloping algebra
$\U(\gl_N[ t ])$ has a~standard Hopf algebra structure.
The above description of the comultiplication homomorphism, the counit homomorphism and of the antipodal antiautomorphism of $\grpr \Y(\gl_N)$
immediately implies that~\eqref{asshom} is not only
an isomorphism of associative algebras,
but moreover a~Hopf algebra isomorphism.

The element~\eqref{tutens} can also be used to describe
homomorphisms from $\Y(\gl_N)$ to other algebras.
Namely, let ${\rm A}$ be any unital associative algebra over the
field $\CC$. Let $\al$ be any homomorphism~${\Y(\gl_N)\to{\rm A}}$.
For all $i,j=1,\dots,N$
let $S_{ij}(u)$ be the series obtained from
\eqref{tiju} by replacing each coefficient by its image
relative to 
$\al$. The leading term of 
$S_{ij}(u)$ is still $\de_{ij}$ then.
The sum
\ben
S(u)=\sum_{i,j=1}^N e_{ij}\ot S_{ij}(u)
\een
is a~formal power series in $u^{-1}$ with coefficients from the algebra
$\End\CC^N\ot{\rm A}$. Then
\ben
{\id}\ot\al\colon\ T(u)\mapsto S(u).
\een

Choosing $\Ar=\End\CC^N$ and $S(u)=R(u)$,
we can define a~homomorphism $\Y(\gl_N)\to\End\CC^N$
by mapping $T(u)\mapsto R(u)$.
To prove the homomorphism property
by using the matrix form~\eqref{ternary} of the defining relations
of the algebra $\Y(\gl_N) $,
we have to check the equality of rational functions in $u$ and $v$
with values in the algebra \smash{$\bigl(\End \CC^N\bigr)^{\ot3}$}
\ben
R_{12}(u-v) R_{13}(u) R_{23}(v)=
R_{23}(v) R_{13}(u) R_{12}(u-v).
\een
But this equality is just another form of~\eqref{ybe}.
In other words, by mapping $T(u)\mapsto R(u)$ we define a~representation
of the algebra $\Y(\gl_N)$ on the vector space $\CC^N$.
Here by~\eqref{pmatrix} and~\eqref{rmatrix}
\ben
T_{ij}(u)\mapsto\de_{ij}-e_{ji} u^{-1}.
\een

Further, by pulling the defining representation $E_{ij}\mapsto e_{ij}$
of the Lie algebra
$\gl_N$ back through the homomorphism~\eqref{eval} we get a~representation of $\Y(\gl_N)$ on the vector space $\CC^N$ with
\ben
T_{ij}(u)\mapsto\de_{ij}+e_{ij} u^{-1}.
\een
Hence the latter representation can be described by mapping
$T(u)\mapsto\Rt (-u)$, see the definitions~\eqref{rtmatrix} and~\eqref{qmatrix}. Note that the representations
$T(u)\mapsto R(u)$ and $T(u)\mapsto\Rt (-u)$
differ by the involutive automorphism~\eqref{sin}
of the algebra $\Y(\gl_N)$.

For any $t\in\CC$
by pulling the representation $T(u)\mapsto R(u)$
back through the automorphism~\eqref{shift} of $\Y(\gl_N)$
we get a~representation of $\Y(\gl_N)$ on $\CC^N$ with
$T(u)\mapsto R ( u-t )$.
It is called a~\textit{vector representation} of
$\Y(\gl_N) $ and will be denoted by $\rho_{\hspace{1pt}t}$ here.
Thus
\ben
\rho_{\hspace{1pt}t}\colon\
T_{ij}(u)\mapsto\de_{ij}-e_{ji} ( u-t )^{-1}.
\een

By pulling the representation $T(u)\mapsto\Rt (-u)$
back through the automorphism~\eqref{shift},
we obtain a~representation of $\Y(\gl_N)$ on $\CC^N$ with
$T(u)\mapsto\Rt ( t-u )$.
It is called a~\textit{covector representation} of
$\Y(\gl_N)$ and will be denoted by $\si_t$ here. Thus
\ben
\si_t\colon\
T_{ij}(u)\mapsto\de_{ij}+e_{ij} ( u-t )^{-1}.
\een

More generally, for any positive integer $n$ and
$t_1,\dots,t_n\in\CC$ define a~representation $\rho_{ t_1\dots t_n}$ of the algebra
$\Y(\gl_N)$ on the vector space \smash{$\bigl(\CC^N\bigr)^{\ot n}$}
as the tensor product of the representations~${\rho_{ t_1},\dots,\rho_{ t_n}}$.
By taking the tensor product of
$\si_{ t_1}, \dots, \si_{ t_n}$,
we get another representation of the algebra
$\Y(\gl_N)$ on the same vector space \smash{$\bigl(\CC^N\bigr)^{\ot n}$}.
It will be denoted by $\si_{ t_1 \dots t_n}$.
Thus
\ben
\rho_{ t_1\dots t_n},
\si_{ t_1 \dots t_n}\colon\
\Y(\gl_N)\to\bigl(\End\CC^N\bigr)^{\ot n}
\een
by identifying the algebra
$\End\bigl(\CC^N\bigr)^{\ot n}$ with $\bigl(\End\CC^N\bigr)^{\ot n}$.
Here to define the tensor products of representations of $\Y(\gl_N)$
we used the comultiplication map~\eqref{Delta}.

In terms of the element~\eqref{tutens}, the representation
$\rho_{ t_1\dots t_n}$ can be described by mapping
\begin{gather*}
\id\ot\rho_{ t_1\dots t_n}\colon \
\End\CC^N\!\ot\!\Y(\gl_N)\to
\bigl(\End\CC^N\bigr)^{\ot (n+1)}\colon \
T(u)\mapsto R_{12}( u-t_1)\cdots R_{1,n+1}( u-t_n),\!
\end{gather*}
where we again use the definition~\eqref{Delta}.
Similarly,
\begin{gather*}
\id\ot\si_{ t_1\dots t_n}\colon \
\End\CC^N\!\ot\!\Y(\gl_N)\to
\bigl(\End\CC^N\bigr)^{\ot (n+1)}\colon \
T(u)\mapsto
\Rt_{12}( t_1-u )\cdots\Rt_{1,n+1}( t_n-u)
\end{gather*}
by~\eqref{Delta} and by
the definition of the representation $\si_{ t_1\dots t_n} $.
 A~crucial property of the family of all representations
$\rho_{ t_1\dots t_n}$ with $n=1,2,\dots$ is that their
kernels have only zero intersection, see~\cite[Proposition 8.1]{n:jjm}.
It immediately implies that the kernels of all 
$\si_{ t_1\dots t_n}$ also have only zero intersection.
This property of $\rho_{ t_1\dots t_n}$
was used in~\cite{n:jjm} to prove that the mapping
$\U(\gl_N[ t ])\to\grpr \Y(\gl_N)$ defined by~\eqref{asshom} is
injective.


\section{Drinfeld functor}
\label{sec:drinfun}

Let $n$ be any positive integer.
The symmetric group $\Sym_n$ acts on the tensor
product \smash{$\bigl(\CC^N\bigr)^{\ot n}$} from the left
by permutations of the $n$ tensor factors.
Let $W$ be any $\He_n$-module. The group $\Sym_n$ also
acts from the left on $W$, via the embedding $\CC \Sym_n\to\He_n $.
Consider the subspace
\beql{sinv}
\bigl( W\ot\bigl(\CC^N\bigr)^{\ot n} \bigr){}^{ \Sym_n}
\subset
W\ot\bigl(\CC^N\bigr)^{\ot n}
\eeq
of invariants with respect to the diagonal action of $\Sym_n $.
In the next proposition, we use the notation~\eqref{epij} and
the convention that
$( y_p)^0=1$, the identity element of the algebra $\CC \Sym_n $.

\bpr\label{prop:d}
An action of the algebra \smash{$\Y(\gl_N)$} on the subspace~\eqref{sinv}
can be defined so that for any $r=1,2,\dots$ the generator
\smash{$T_{ij}^{ (r)}$} acts as the element
\beql{tact}
\sum_{p=1}^n (- y_p)^{ r-1}\ot e^{(p)}_{ij}
 \in \He_n\ot\End\bigl(\CC^N\bigr)^{\ot n}.
\eeq
\epr

\begin{proof}
As a~linear operator on the vector space \smash{$W\ot\bigl(\CC^N\bigr)^{\ot n}$},
the sum~\eqref{tact}
commutes with the diagonal action of the group $\Sym_n $, due to the
relations~\eqref{yrel} for the generators $y_1, \dots, y_n$ of
the algebra $\He_n $.
So the restriction of the operator~\eqref{tact} to the
subspace~\eqref{sinv} is well defined.

By substituting the sum~\eqref{tact} for every coefficient
\smash{$T_{ij}^{ (r)}$} in~\eqref{tiju}, we get the series in $u^{-1}$
with the coefficients in the algebra \smash{$\He_n\ot\End\bigl(\CC^N\bigr)^{\ot n} $},
\ben
\de_{ij}\ot1 +
\sum_{r=1}^\infty
\sum_{p=1}^n
(- y_p)^{ r-1} u^{-r}\ot
e^{(p)}_{ij}
=
\de_{ij}\ot1 +
\sum_{p=1}^n
(u+y_p)^{-1}\ot
e^{(p)}_{ij}.
\een
Making the respective substitutions for $T_{ij}(u)$ and $T_{kl}(v)$
at the left-hand side of the defining relations~\eqref{defrel},
and then cancelling the commutators with $\de_{ij}\ot1$ and
$\de_{kl}\ot1$, we get the sum
\begin{gather}
\notag
(u-v) \sum_{p,q=1}^n
\bigl(
(u+y_p)^{-1} (v+y_q)^{-1}\ot
{\rm e}^{(p)}_{ij} {\rm e}^{(q)}_{kl}
-
(v+y_q)^{-1} (u+y_p)^{-1}\ot
{\rm e}^{(q)}_{kl} {\rm e}^{(p)}_{ij}
 \bigr)
\\
\qquad=
(u-v) \sum_{p=1}^n
(u+y_p)^{-1} (v+y_p)^{-1}\ot
\bigl[ {\rm e}^{(p)}_{ij},{\rm e}^{(p)}_{kl} \bigr] \label{sum11}
\\
\phantom{\qquad=}{}+
 (u-v) \sum\limits_{\substack{p,q=1\\p\neq q}}^n
\bigl[ (u+y_p)^{-1},(v+y_q)^{-1} \bigr]\ot
{\rm e}^{(p)}_{ij} {\rm e}^{(q)}_{kl}.\label{sum12}
\end{gather}

Making substitutions at the right-hand side of~\eqref{defrel},
and cancelling the two tensor products~${\de_{kj} \de_{il}\ot1}$ in
the resulting difference, we get the sum
\begin{gather}
\label{sum13}
\sum_{p=1}^n
\bigl(
(v+y_p)^{-1}-(u+y_p)^{-1} \bigr)\ot
\bigl( \de_{kj} {\rm e}^{(p)}_{il}-\de_{il} {\rm e}^{ (p)}_{kj} \bigr)
\\
\label{sum14}
\qquad+\sum_{p,q=1}^n
\bigl(
(u+y_p)^{-1} (v+y_q)^{-1}
-
(v+y_p)^{-1} (u+y_q)^{-1}
 \bigr)
\ot
{\rm e}^{(p)}_{kj} {\rm e}^{(q)}_{il}.
\end{gather}
The sums~\eqref{sum11} and~\eqref{sum13} are equal to each other.
In~\eqref{sum14}, the summands with $p=q$ vanish. In every summand
of~\eqref{sum14} with $p\neq q$, the factors
\smash{$e^{(p)}_{kj}$} and \smash{$e^{(q)}_{il}$} commute. Hence
by exchanging the indices $p$ and $q$, the sum~\eqref{sum14} equals
\ben
\sum\limits_{\substack{p,q=1\\p\neq q}}^n
\bigl(
(u+y_q)^{-1} (v+y_p)^{-1}
-
(v+y_q)^{-1} (u+y_p)^{-1}
 \bigr)
\ot
e^{(p)}_{il} e^{(q)}_{kj}.
\een
The action of the latter sum on the subspace~\eqref{sinv}
coincides with the action of
\beql{sum15}
\sum\limits_{\substack{p,q=1\\p\neq q}}^n
\bigl(
(u+y_q)^{-1} (v+y_p)^{-1}
-
(v+y_q)^{-1} (u+y_p)^{-1}
 \bigr)\cdot(p,q)
\ot
e^{(p)}_{ij} e^{(q)}_{kl}.
\eeq

The sum~\eqref{sum12} is equal to~\eqref{sum15}, because for $p\neq q$
we have the relation
\begin{gather*}
\begin{split}
& (u-v)\cdot\bigl[ (u+y_p)^{-1},(v+y_q)^{-1} \bigr]
\\
& \qquad=\bigl(
(u+y_q)^{-1} (v+y_p)^{-1}
-
(v+y_q)^{-1} (u+y_p)^{-1}
 \bigr)\cdot(p,q).
\end{split}
\end{gather*}
To verify this relation, let us multiply both its sides by
$(u+y_p) (v+y_q)$ on the left, and by $(v+y_q) (u+y_p)$
on the right. By using the equality
\ben
(p,q)\cdot(v+y_q) (u+y_p)=(v+y_p) (u+y_q)\cdot(p,q),
\een
we then get the relation
\begin{gather*}
(u-v)\cdot[ u+y_p,v+y_q ]=
\bigl(
(u+y_p) (v+y_q)
-
(v+y_p) (u+y_q)
 \bigr)\cdot(p,q).
\end{gather*}
But the last relation holds due to~\eqref{yrel} and~\eqref{ycom}.
\end{proof}

For any $\He_n $-modules $W$, $W^{ \prime}$ and any
$\He_n $-intertwining operator $\vp\colon W\to W^{ \prime}$
the restriction of
\ben
\vp\ot\id\colon\
W\ot\bigl(\CC^N\bigr)^{\ot n}\to W^{ \prime}\ot\bigl(\CC^N\bigr)^{\ot n}
\een
to the subspace~\eqref{sinv} maps
\ben
\bigl( W\ot\bigl(\CC^N\bigr)^{\ot n} \bigr){}^{ \Sym_n}
\to
\bigl( W^{ \prime}\ot\bigl(\CC^N\bigr)^{\ot n} \bigr){}^{ \Sym_n}.
\een
This restriction commutes with the actions of the algebra $\Y(\gl_N)$
by the definition~\eqref{tact}. Note that if $\vp$ is surjective,
then this restriction is also surjective.
Hence we obtain a~functor from the category of all
$\He_n $-modules to the category of $\Y(\gl_N) $-modules
\beql{drinfun}
W\mapsto\bigl( W\ot\bigl(\CC^N\bigr)^{\ot n} \bigr){}^{ \Sym_n}.
\eeq
We call it
the \textit{Drinfeld functor} for the degenerate affine Hecke algebra
$\He_n$ and denote it by $\Dc_n$.
The dependence of the functor $\Dc_n$ on the other parameter $N$
is implicit in our notation.

\bre
\label{rem:yucomp}
When $r=1 $, the sum~\eqref{tact} describes the action
of the element $E_{ij}\in\gl_N$ on the tensor product space
\smash{$W\ot\bigl(\CC^N\bigr)^{\ot n}$}, and hence on its subspace~\eqref{sinv}.
Here each of the $n$ tensor factors $\CC^N$ is regarded as a~copy
of the natural $\gl_N $-module, and the action of $\gl_N$ on $W$
is trivial. Hence the action of the algebra $\Y(\gl_N)$ on
its module $\Dc_n(W)$
is compatible with the embedding $\U(\gl_N)\to\Y(\gl_N)$
defined by~\eqref{embed}.
\ere

We will state a~basic property of the family
of functors $\Dc_1, \Dc_2, \dots$ 
as Theorem~\ref{thm:drindelt}.
Let us now use the element~\eqref{tutens}
of the algebra $\End\CC^N\ot\Y(\gl_N)\bigl[\bigl[u^{-1}\bigr]\bigr]$.
Assigning the element~\eqref{tact} to
\smash{$T_{ij}^{ (r)}\in\Y(\gl_N)$}
amounts to assigning to $T(u)$ the element
\beql{5.3}
1 + \sum_{p=1}^n
\sum_{i,j=1}^N
e_{ij}\ot(u+y_p)^{-1}\ot e^{(p)}_{ij}
\eeq
of the algebra
\beql{5.55}
\End\CC^N\ot\He_n\ot\End\bigl(\CC^N\bigr)^{\ot n}\big[\big[u^{-1}\big]\big],
\eeq
see the beginning of our proof of Proposition~\ref{prop:d}.
Note that for any two distinct indices $p$, $q$
the transposition $(p,q)\in\Sym_n$
acts on \smash{$\bigl(\CC^N\bigr)^{\ot n}$} as the operator
$P_{pq}\in\End\bigl(\CC^N\bigr)^{\ot n}$.
Here for $O=P$ we use the notation from Section~\ref{sec:yang}
which involves the embedding~\eqref{ee2n}.

Now consider the product of elements of the algebra~\eqref{5.55},
\beql{5.4}
\prod_{p=1,\dots,n}^{\longleftarrow}
\Biggl(
1 +\sum_{i,j=1}^N
e_{ij}\ot(u+x_p)^{-1}\ot {\rm e}^{(p)}_{ij}
 \Biggr),
\eeq
where the arrow indicates that the factors corresponding to
the indices $p=1,\dots,n$
are arranged from right to left. The following lemma shows that
for any $\He_n $-module $W$,
the action of $\Y(\gl_N)$ on
$\Dc_n(W)$ can also be described by assigning
the product~\eqref{5.4} to the element $T(u)$.

\ble\label{lem:bghp}
The difference between the sum~\eqref{5.3} and the product~\eqref{5.4}
belongs to the left ideal in the algebra~\eqref{5.55}
generated by all the elements
\beql{pqpqp}
1-1\ot(p,q)\ot P_{pq},
\qquad\textrm{where}\quad
p\neq q.
\eeq
\ele

\bpf
We will use induction on $n$. When $n=1$, the equality $x_1=y_1$
provides the induction base. Suppose that $n>1$ and that
Lemma~\ref{lem:bghp} is true for $n-1$ instead of $n$. Then
modulo the left ideal in~\eqref{5.55} generated by the elements
$
1-1\ot(p,q)\ot P_{pq}$ where $
p\neq q$ and $
p,q<n$
the difference between~\eqref{5.3} and~\eqref{5.4} equals
\begin{gather*}
\sum_{i,j=1}^N
e_{ij}\ot(u+y_n)^{-1}\ot {\rm e}^{(n)}_{ij}
\\
\qquad-
\sum_{i,j=1}^N
e_{ij}\ot(u+x_n)^{-1}\ot {\rm e}^{(n)}_{ij}
\Biggl(
1 + \sum_{p=1}^{n-1} \sum_{k,l=1}^N
e_{kl}\ot(u+y_p)^{-1}\ot {\rm e}^{(p)}_{kl}
 \Biggr)
\\
\phantom{\qquad-}{}= \sum_{i,j=1}^N
e_{ij}\ot\bigl( (u+y_n)^{-1}-(u+x_n)^{-1} \bigr)\ot {\rm e}^{(n)}_{ij}
\\
\phantom{\qquad}{}-
\sum_{p=1}^{n-1} \sum_{i,j,l=1}^N
e_{il}\ot
(u+x_n)^{-1} (u+y_p)^{-1}
\ot
{\rm e}^{(n)}_{ij}{\rm e}^{(p)}_{jl}.
\end{gather*}
By using for each $p=1,\dots,n-1$ the equality
\smash{$
\sum_{j=1}^N
{\rm e}^{(n)}_{ij}{\rm e}^{(p)}_{jl}
=
{\rm e}^{(n)}_{il}P_{pn}
$},
the last displayed difference equals
\ben
\sum_{i,j=1}^N
e_{ij}\ot
\Biggl(
(u+y_n)^{-1}-(u+x_n)^{-1} -
\sum_{p=1}^{n-1}
(u+x_n)^{-1} (u+y_p)^{-1} (p,n)
\Biggr)
\ot
{\rm e}^{(n)}_{ij}
\een
plus certain elements of the algebra~\eqref{5.55} divisible on the right by
the differences
$
1-1\ot(p,n)\ot P_{pn}$ where $
p<n $.

Lemma~\ref{lem:bghp} now follows from the relation
in the algebra $\He_n\bigl[\bigl[u^{-1}\bigr]\bigr] $,
\ben
(u+y_n)^{-1}-(u+x_n)^{-1} =
\sum_{p=1}^{n-1}
(u+x_n)^{-1} (u+y_p)^{-1} (p,n).
\een
To verify this relation,
let us multiply its both sides by $u+x_n$ on the left
and by $u+y_n$ on the right. Using~\eqref{yrel}, we then get
the relation
$
x_n-y_n =
\sum_{p=1}^{n-1} (p,n)$,
which holds by the definitions~\eqref{murel} and~\eqref{driel}.
\epf

Also consider the product of elements of the algebra~\eqref{5.55},
\beql{5.44}
\prod_{p=1,\dots,n}^{\longrightarrow}
\Bigl(
1 +\sum_{i,j=1}^N
e_{ij}\ot(u+x_p)^{-1}\ot {\rm e}^{(p)}_{ij}
 \Bigr).
\eeq
It differs from the product~\eqref{5.4} by the opposite ordering
of factors.
The proof of the next lemma is similar to that of Lemma~\ref{lem:bghp},
and we omit it.

\ble\label{lem:primebghp}
The difference between the sum~\eqref{5.3} and the product~\eqref{5.44}
belongs to the right ideal in the algebra~\eqref{5.55}
generated by all the elements~\eqref{pqpqp}.
\ele

Let $l$ be any positive integer. Identify the direct product
$\Sym_l\times\Sym_n$ with the subgroup of~$\Sym_{l+n}$
generated by the transpositions $s_p$, where $p=1,\dots,l-1$ or
$p=l+1,\dots,l+n-1$.
The tensor product of associative algebras $\He_{ l}\ot\He_n$
is then identified with the subalgebra of $\He_{l+n}$
generated by $\Sym_l\times\Sym_n$ and by all 
$x_q$ where $q=1,\dots,l+n$.
Take any modules $U$ and $W$ over the algebras~$\He_{ l}$ and
$\He_n$ respectively.
Consider the $\He_{ l+n} $-module induced from the
module $U\ot W$ over the subalgebra
$\He_{ l}\ot\He_n\subset\He_{ l+n}$.
This $\He_{ l+n} $-module will be denoted by $U\bt W$ and
can be defined as follows. The algebra $\He_{ l+n}$
acts on the vector space $\He_{ l+n}\ot U\ot W$
via left multiplication in the first tensor factor. Then
$U\bt W$ is the quotient of the $\He_{ l+n} $-module
$\He_{ l+n}\ot U\ot W$ by the following relations: for all elements
$x\in\He_{ l}$,
$y\in\He_n$,
$z\in\He_{ l+n}$
and vectors $\xi\in U$, $\eta\in W$
\beql{5.5}
z\ot x \xi\ot y \eta=z x^{ \prime}y^{ \prime\prime}\ot\xi\ot\eta,
\eeq
where $x^{ \prime}$ and $y^{ \prime\prime}$
denote the images of the elements
$x\in\He_{ l}$ and $y\in\He_n$ in $\He_{ l+n}$.

\bth
\label{thm:drindelt}
The $\Y(\gl_N)$-modules $\Dc_{l+n}(U\bt W)$ and
$\Dc_l(U)\ot\Dc_n(W)$ are equivalent.
\eth

\bpf
The 
vector space of the 
$\Y(\gl_N)$-module $\Dc_l(U)\ot\Dc_n(W)$
consists of 
$\Sym_l\times\Sym_n $-invariants in
\smash{$
U\ot\bigl(\CC^N\bigr)^{\ot l}\ot W\ot\bigl(\CC^N\bigr)^{\ot n} $}.
Identify this vector space
with \smash{$U\ot W\ot\bigl(\CC^N\bigr)^{\ot (l+n)}$} naturally,
that is by exchanging the two tensor factors \smash{$\bigl(\CC^N\bigr)^{\ot l}$} and $W$. Let
\smash{$
V\subset U\ot W\ot\bigl(\CC^N\bigr)^{\ot (l+n)}
$}
be the subspace of $\Sym_l\times\Sym_n $-invariants
corresponding to the tensor product $\Dc_l(U)\ot\Dc_n(W)$.

The vector space of the $\Y(\gl_N)$-module
$\Dc_{l+n}(U\bt W)$ consists of $\Sym_{l+n} $-invariants
in a~quotient of 
\smash{$
\He_{ l+n}\ot U\ot W\ot\bigl(\CC^N\bigr)^{\ot(l+n)} $}.
Define a~linear map from the vector space
\smash{$U\ot W\ot\bigl(\CC^N\bigr)^{\ot (l+n)}$} to the vector space
of $\Dc_{l+n}(U\bt W)$ by assigning to
the vector $\xi\ot\eta\ot\zeta$ the class of the vector
\beql{interimage}
\frac1{ (l+n) ! }
\sum_{s\in\Sym_{l+n}}
s\ot\xi\ot\eta\ot P_s \zeta
\eeq
in the quotient. Here
$\xi\in U$, $\eta\in W$ and \smash{$\zeta\in\bigl(\CC^N\bigr)^{\ot(l+n)}$}
whereas $P_s$ stands for the element of~\smash{$\End\bigl(\CC^N\bigr)^{\ot(l+n)}$}
corresponding to the permutation $s $.
Let $\psi$ be the restriction of this linear map to the subspace $V$.
We will show that the map $\psi$ is bijective by describing
its inverse explicitly.

The algebra $\He_{ l+n}$ has a~basis of the elements $s z$ where
$s\in\Sym_{l+n}$ whereas $z$ is a~monomial in~${x_1,\dots,x_{ l+n}}$.
Here we use Corollary~\ref{cor:pbwhecke} with $l+n$ instead of $n$.
It follows that our quotient of
\smash{$
\He_{ l+n}\ot U\ot W\ot\bigl(\CC^N\bigr)^{\ot(l+n)}
$}
is spanned by the classes of elements $s\ot\xi\ot\eta\ot\zeta$.
Moreover, such an element is unique in its class up to changing 
$s\ot x \xi\ot y \eta\ot\zeta$ to
$s x^{ \prime}y^{ \prime\prime}\ot\xi\ot\eta\ot\zeta$
for any $x\in\Sym_l$ and $y\in\Sym_n$.
We use the relations~\eqref{5.5}.
Define a~linear map from the quotient to the vector space $V$
by mapping the class of $s\ot\xi\ot\eta\ot\zeta$ to the vector
\ben
\frac1{ l ! n ! }
\sum_{g\in\Sym_l,h\in\Sym_n}
g \xi\ot h \eta\ot P_{g^{ \prime}h^{ \prime\prime} s^{-1}} \zeta.
\een
This map is defined correctly because for any
$x\in\Sym_l$ and $y\in\Sym_n$ 
\ben
\sum_{g\in\Sym_l,h\in\Sym_n}
g x \xi\ot h y \eta\ot
P_{g^{ \prime}h^{ \prime\prime} s^{-1}} \zeta\ =
\sum_{g\in\Sym_l,h\in\Sym_n}
g \xi\ot h \eta\ot
P_{g^{ \prime}h^{ \prime\prime}
( s x^{ \prime}y^{ \prime\prime} )^{-1}} \zeta.
\een
One can verify directly
that the restriction of the latter map to the subspace
of $\Sym_{l+n} $-invariants in the quotient is both left and right
inverse to the above map $\psi$. We omit the verification here.

Let us now show that the map $\psi$ intertwines
the actions of the algebra $\Y(\gl_N)$.
Consider the action of $\Y(\gl_N)$ on its module
$\Dc_{l+n}(U\bt W)$. Acting by $T_{ij}(u)$ on the class of the vector
\eqref{interimage} multiplied by $(l+n) !$
we get the class of the sum
\begin{gather*}
\sum_{s\in\Sym_{l+n}}
\Biggl( \de_{ij} s\ot\xi\ot\eta\ot P_s \zeta +
\sum_{p=1}^{l+n}
(u+y_p)^{-1} s\ot\xi\ot\eta\ot {\rm e}^{(p)}_{ij} P_s \zeta
 \Biggr)
\\
\qquad=\sum_{s\in\Sym_{l+n}}
\Biggl( \de_{ij} s\ot\xi\ot\eta\ot P_s \zeta +
\sum_{p=1}^{l+n}
s (u+y_p)^{-1}\ot\xi\ot\eta\ot P_s {\rm e}^{(p)}_{ij} \zeta
 \Biggr).
\end{gather*}

Let us now organise all the series $T_{ij}(u)$ here
into the matrix $T(u)$, as in~\eqref{tutens}. By using
Lemma~\ref{lem:primebghp} for $l+n$ and $l$ instead of $n $,
and also for $n$ itself, the last displayed sum equals
\begin{gather*}
\sum_{s\in\Sym_{l+n}}
\bigl( \de_{ij} s\ot\xi\ot\eta\ot P_s \zeta+\sum_{p=1}^l
s \bigl( u+y^{ \prime}_p \bigr)^{-1}\ot\xi\ot\eta\ot
P_s {\rm e}^{(p)}_{ij} \zeta
\\
\qquad +
\sum_{q=1}^n
s \bigl( u+y^{ \prime\prime}_q \bigr)^{-1}\ot\xi\ot\eta\ot
P_s {\rm e}^{(l+q)}_{ij} \zeta
\\
\qquad+\sum_{p=1}^l \sum_{q=1}^n \sum_{k=1}^N
s \bigl( u+y^{ \prime}_p \bigr)^{-1}\bigl( u+y^{ \prime\prime}_q \bigr)^{-1}
\ot\xi\ot\eta\ot P_s {\rm e}^{(p)}_{ik}{\rm e}^{(l+q)}_{kj} \zeta
 \bigr),
\end{gather*}
where $y^{ \prime}_p$ and $y^{ \prime\prime}_q$
respectively denote the images of
$y_p\in\He_{ l}$ and $y_q\in\He_n$ in $\He_{ l+n}$.
Using~\eqref{5.5},
the class of the latter sum in the quotient coincides with the class of
\begin{gather*}
\sum_{s\in\Sym_{l+n}}
\Biggl( \de_{ij} s\ot\xi\ot\eta\ot P_s \zeta +
\sum_{p=1}^l
s\ot(u+y_p)^{-1} \xi\ot\eta\ot
P_s {\rm e}^{(p)}_{ij} \zeta\\
\qquad +
\sum_{q=1}^n
s\ot\xi\ot(u+y_q)^{-1} \eta\ot
P_s {\rm e}^{(l+q)}_{ij} \zeta\\
 \qquad+
\sum_{p=1}^l \sum_{q=1}^n \sum_{k=1}^N
s\ot(u+y_p)^{-1} \xi\ot(u+y_q)^{-1} \eta\ot
P_s {\rm e}^{(p)}_{ik}{\rm e}^{(l+q)}_{kj} \zeta
 \Biggr).
\end{gather*}
Using the definitions of the $\Y(\gl_N)$-modules
$\Dc_l(U)$ and $\Dc_n(W)$ along with the definition~\eqref{Delta}
of the comultiplication on $\Y(\gl_N)$
completes the proof of the intertwining property of our $\psi$.
\epf

By twisting the functor $\Dc_n$ with the involutive
automorphism~\eqref{sin} of the algebra $\Y(\gl_N)$, we~get
another functor from the category of
$\He_n $-modules to the category of $\Y(\gl_N) $-modules.
We will denote the latter functor by $\Dc_n^{ \prime} $.
So the action of the algebra $\Y(\gl_N)$ on its module
$\Dc_n^{ \prime}(W)$ is obtained by pulling the action on
$\Dc_n(W)$ back through the automorphism~\eqref{sin}.
By using the relation~\eqref{deltaex} we obtain the
following corollary to Theorem~\ref{thm:drindelt}.

\bco\label{cor:drindel}
The $\Y(\gl_N) $-modules $\Dc_{l+n}^{ \prime}(U\bt W)$ and
$\Dc_n^{ \prime}(W)\ot\Dc_l^{ \prime}(U)$ are equivalent.
\eco

\bre\label{rem:dct}
The action of the algebra $\Y(\gl_N)$ on its module
$\Dc_n^{ \prime}(W)$ can be described by assigning to $T(u)$ the element
of the algebra~\eqref{5.55},
\ben
1 - \sum_{p=1}^n
\sum_{i,j=1}^N
e_{ji}\ot(u-y_p)^{-1}\ot e^{(p)}_{ij}.
\een
Lemma~\ref{lem:bghp} implies that this action of $\Y(\gl_N)$
can also be described by mapping $T(u)$
to the product in the algebra~\eqref{5.55},
\ben
\prod_{p=1,\dots,n}^{\longrightarrow}
\Biggl(
1-\sum_{i,j=1}^N
e_{ji}\ot(u-x_p)^{-1}\ot e^{(p)}_{ij}
\Biggr).
\een
\ere

Now for any $t_1,\dots,t_n\in\CC$
consider the {\it principal series module} $W_{t_1\dots t_n}$
over the degenerate affine Hecke algebra $\He_n $. This is the
module induced from the character of the commutative
subalgebra in $\He_n$ generated by $x_1, \dots, x_n$ such that
$x_p\mapsto t_p$ for each $p=1,\dots,n $.
Recall that towards the end of Section~\ref{sec:yang}
we introduced the tensor products
$\rho_{ t_1\dots t_n}$ and $\si_{ t_1\dots t_n}$
of vector and covector representations of the Yangian $\Y(\gl_N)$.

\bpr\label{prop:prinser}
The representations $\Dc_n(W_{t_1\dots t_n})$
and $\Dc_n^{ \prime}(W_{t_1\dots t_n})$
of $\Y(\gl_N)$ are equivalent to the tensor products
$\si_{-t_1 \dots -t_n}$ and
$\rho_{ t_n\dots t_1}$, respectively.
\epr

\bpf
In view of Theorem~\ref{thm:drindelt} and Corollary~\ref{cor:drindel},
it suffices to consider the case $n=1$ only. For any $t\in\CC$
the vector space of the $\He_1 $-module $W_t$ is $\CC $, and
the generator $x_1=y_1$ acts on it via multiplication by $t $.
The vector space of the $\Y(\gl_N)$-module $\Dc_1(W_t)$ is then
$\CC^N\ot\CC=\CC^N$, and the action of $\Y(\gl_N)$ on it
can be described by mapping
\ben
T(u)\mapsto
1+(u+t)^{-1}\sum_{i,j=1}^N
e_{ij}\ot e_{ij}=\Rt (-u-t)
\een
see~\eqref{rtmatrix} and~\eqref{qmatrix}.
But the latter mapping defines the covector representation $\si_{-t}$
of $\Y(\gl_N)$, see Section~\ref{sec:yang}. Similarly, by using
the definitions~\eqref{pmatrix} and~\eqref{rmatrix}, the action
of $\Y(\gl_N)$ on its module $\Dc_1^{ \prime}(W_t)$ can be described
by mapping
\ben
T(u)\mapsto
1-(u-t)^{-1}\sum_{i,j=1}^N
e_{ji}\ot e_{ij}=R (u-t),
\een
which defines exactly the vector representation $\rho_{ t}$
of $\Y(\gl_N)$.
\epf

Now let $W$ be any finite-dimensional module over the
degenerate affine Hecke algebra $\He_n$.
The most important property of the Drinfeld functor $\Dc_n$ for $\He_n$
is stated as the next theorem.

\bth
\label{thm:hirrep}
Suppose that the $\He_n $-module $W$ is irreducible.
Then the $\Y(\gl_N)$-module $\Dc_n(W)$ is either irreducible or zero.
\eth

\bpf
For short, let us
denote by $U$ the vector space
\eqref{sinv} of the module $\Dc_n(W)$.
Let $U_0\subset U$ be any non-zero subspace preserved by the action
of $\Y(\gl_N)$.

The algebra $\Y(\gl_N)$ contains
$\U(\gl_N)$ as a~subalgebra,
see the definition~\eqref{embed}. Consider the restriction of
the action of $\Y(\gl_N)$ on $U$ to the subalgebra $\U(\gl_N)$.
The resulting action of~$\U(\gl_N)$ can also be obtained by taking the
tensor product of the trivial representation of $\gl_N$ on $W$
with~$n$ copies of the defining representation on $\CC^N$, and then
taking the $\Sym_n$-invariants in the tensor product; see
Remark~\ref{rem:yucomp}. By applying the Schur duality theorem
\cite[Section~2.4]{h:pit} to $\bigl(\CC^N\bigr)^{\ot n} $, there is a~subspace $W_0\subset W$ preserved by the action of the subalgebra
$\CC \Sym_n\subset\He_n$ such that
\ben
U_0=\bigl( W_0\ot\bigl(\CC^N\bigr)^{\ot n} \bigr){}^{ \Sym_n}.
\een
We can now assume that our subspace $W_0\subset W$ with these properties
is minimal. That is, if a~subspace $V_0\subset W_0$ is
preserved by
the action of $\Sym_n$ and satisfies the equality
\ben
U_0=\bigl( V_0\ot\bigl(\CC^N\bigr)^{\ot n} \bigr){}^{ \Sym_n},
\een
then $V_0=W_0$.
Since $U_0$ is non-zero, the subspace $W_0$ is also non-zero.
Then $W_0\subset W$ must be a~$\He_n $-cyclic subspace,
because the $\He_n $-module $W$ is irreducible.

Let us now prove that the subspace $U_0\subset U$ is $\Y(\gl_N) $-cyclic.
Denote by $W^{ \prime}$ the $\He_n $-module induced from the
$\CC \Sym_n $-module $W_0$. The $\He_n $-module $W$ is a~quotient
of $W^{ \prime}$. Instead of $W$, it now suffices to consider
the induced module $W^{ \prime}$.
The latter module can be defined as follows.
The algebra $\He_n$ acts on the vector space $\He_n\ot W_0$
via left multiplication in the first tensor factor. Then
$W^{ \prime}$ is the quotient of the $\He_n $-module
$\He_n\ot W_0$ by the relations
for all elements $y\in\He_n $, $h\in\Sym_n$ and $\eta\in W_0$, $
y\ot h \eta=y h\ot\eta $.

Instead of the subspace $W_0\subset W$,
it will be sufficient to consider the image of the subspace~${1\ot W_0\subset\He_n\ot W_0}$ in this quotient.
Denote by $W^{ \prime}_0$ this image. Further, denote
\begin{align*}
&U^{ \prime}_0=
\bigl( W^{ \prime}_0\ot\bigl(\CC^N\bigr)^{\ot n} \bigr){}^{ \Sym_n},
\qquad U^{ \prime}=
\bigl( W^{ \prime}\ot\bigl(\CC^N\bigr)^{\ot n} \bigr){}^{ \Sym_n}.
\end{align*}
Then it suffices to prove the $\Y(\gl_N)$-cyclicity of the subspace
$U^{ \prime}_0\subset U^{ \prime} $.

There is an ascending filtration on the algebra $\He_n$ such that
the generators $x_1, \dots, x_n$ are of degree one while the generators
$s_1, \dots, s_{n-1}$ are of degree zero, see the defining relations
\eqref{cross1} and~\eqref{cross2}. This filtration on $\He_n$
induces an ascending filtration
on the vector space $\He_n\ot W_0\ot\bigl(\CC^N\bigr)^{\ot n}$
and on its subquotient $U^{ \prime} $.
This filtration on $U^{ \prime}$
is compatible with the action of $\Y(\gl_N) $, if this algebra
is filtered so that the degree of the generator \smash{$T_{ij}^{ (r)}$} is
$r-1$ for any $r\geqslant1 $.
The corresponding graded algebra is isomorphic to $\U(\gl_N[ t ])$,
see the definition~\eqref{asshom}.

The corresponding graded action of the algebra $\U(\gl_N[ t ])$ on
$U^{ \prime}$ can be realised in the subspace of the diagonal
$\Sym_n $-invariants in the vector space
\beql{vsupspace}
\CC [ x_1,\dots,x_n]\ot W_0\ot\bigl(\CC^N\bigr)^{\ot n}.
\eeq
The action of the symmetric group $\Sym_n$ on the tensor factor
$\CC [ x_1,\dots,x_n]$ of~\eqref{vsupspace} is standard,
any permutation $h\in\Sym_n$ maps $x_p\mapsto x_{h(p)}$.
Let us denote by $V$ this subspace of $\Sym_n $-invariants.
The graded action of $\U(\gl_N[ t ])$ on $V$
is determined by its action on the space
\eqref{vsupspace}, whereon the generator
$E_{ij} t^{ r-1}\in\gl_N[ t ]$ acts as the operator
\ben
\sum_{p=1}^n
(- x_p)^{ r-1}\ot1\ot {\rm e}^{(p)}_{ij}.
\een
We will prove that the subspace $1\ot U_0\subset V$
is cyclic under the action of $\U(\gl_N[ t ]) $.

Let $t_1, \dots, t_n$ be independent complex variables.
The symmetric group $\Sym_n$ acts on
\ben
\bigl(\bigl( \End\CC^N \bigr) [ t ] \bigr){}^{\ot n}=
\bigl( \End\CC^N \bigr){}^{\ot n}[ t_1,\dots,t_n ]
\een
by permutations of the $n$ tensor factors
$\bigl( \End\CC^N \bigr)[ t ]$.
Consider the homomorphism
\beql{nendpol}
\U(\gl_N[ t ])\to
( \End\CC^N ){}^{\ot n}[ t_1,\dots,t_n ] \colon\
E_{ij} t^{ r-1}\mapsto
\sum_{p=1}^n
{\rm e}^{(p)}_{ij} t_p^{ r-1}.
\eeq
The image of $\U(\gl_N[ t ])$ under this homomorphism
consists of all the $\Sym_n $-invariant elements.
This follows from the Poincar\'e -Birkhoff -Witt theorem
for $\U(\gl_N[ t ])$.

By considering decompositions of the vector spaces
$W_0$ and \smash{$\bigl(\CC^N\bigr)^{\ot n}$} into direct sums of their
$\Sym_n $-irreducible subspaces, one proves that the subspace
\smash{$
U_0\subset W_0\ot\bigl(\CC^N\bigr)^{\ot n}$}
of diagonal $\Sym_n $-invariants is cyclic
under the action of the algebra \smash{$\bigl( \End\CC^N \bigr){}^{\ot n}$}
on the second tensor factor~\smash{$\bigl(\CC^N\bigr)^{\ot n}$}.
Here we also use the minimality of the subspace $W_0\subset W$.
The above description of the image of $\U(\gl_N[ t ])$ under
\eqref{nendpol} now implies that the subspace $1\ot U_0\subset V$
is cyclic under the action of $\U(\gl_N[ t ]) $.
\epf

\section[The functor Ec\_m]{The functor $\boldsymbol{\Ec_m}$}
\label{sec:funecm}

For any positive integer $n$, we can
apply the functor $\Dc_n$ to the $\He_n$-module
$W=V\ot\bigl(\CC^m\bigr)^{\ot n}$ where~$V$ is any $\gl_{ m}$-module,
see Proposition~\ref{prop:ast}. The vector space of the resulting
$\Y(\gl_N)$-module~is
\ben
\bigl(V\ot(\CC^m)^{\ot n}\ot\bigl(\CC^N\bigr)^{\ot n}\bigr){}^{ \Sym_n}
=
V\ot\bigl(\bigl(\CC^m\ot\CC^N\bigr)^{\ot n}\bigr){}^{ \Sym_n},
\een
where 
$\Sym_n$ acts by permutations of
the $n$ tensor factors $\CC^m\ot\CC^N $. The
resulting vector space is
\begin{equation}
\label{yangmod}
V\ot\Sr^{ n} \bigl(\CC^m\ot\CC^N\bigr),
\end{equation}
where we take the $n $-th symmetric power of $\CC^m\ot\CC^N $. The Lie algebra $\gl_{ m}$ acts on the vector space
\eqref{yangmod} via its actions on $V$ and $\CC^m$.
Setting $n=0$ in~\eqref{yangmod} gives just the $\gl_{ m} $-module
$V $. For $n=0$, we equip~\eqref{yangmod}
with the trivial action of $\Y(\gl_N)$
given by the counit map $\Y(\gl_N)\to\CC$.

Let us identify the vector space $\CC^m\ot\CC^N$ with its dual,
so that the standard basis vectors of $\CC^m\ot\CC^N$
are identified with the corresponding coordinate functions
$x_{ai}$ where $a=1,\dots,m$ and $i=1,\dots,N $.
The symmetric algebra $\Sr \bigl(\CC^m\ot\CC^N\bigr)$
is identified with the ring $\Pr \bigl(\CC^m\ot\CC^N\bigr)$
of polynomial functions on $\CC^m\ot\CC^N $.
The ring of differential operators on $\Pr \bigl(\CC^m\ot\CC^N\bigr)$
with polynomial coefficients is denoted by
$\PD \bigl(\CC^m\ot\CC^N\bigr)$.
Let $\di_{ai}$ be the 
derivation on $\Pr \bigl(\CC^m\ot\CC^N\bigr)$
corresponding to~$x_{ai}$.
We can now describe the action of $\Y(\gl_N)$ on
its module~\eqref{yangmod} explicitly.

\bpr\label{prop:dast}
For $r=1,2, \dots$ and $n=0,1,2,\dots$, the generator
\smash{$T_{ij}^{ (r)}$} of $\Y(\gl_N)$ acts on the vector space~\eqref{yangmod}
as the element of the tensor product
$\U(\gl_{ m})\ot\PD \bigl(\CC^m\ot\CC^N\bigr)$
\beql{combact}
\sum_{c_1,\dots,c_r=1}^m
(-1)^{ r-1} E_{c_2c_1} E_{c_3c_2}\dots E_{c_rc_{r-1}}
\ot x_{c_1i} \di_{c_rj}.
\end{equation}
When $r=1$, the first tensor factor in the summand in
\eqref{combact} is understood as $1$.
Furthermore,
the action of $\Y(\gl_N)$ on~\eqref{yangmod}
commutes with the diagonal action of $\gl_{ m} $.
\epr

\bpf
For any $n>0$, consider the action of the sum~\eqref{tact} on the
vector space \smash{$W\ot\bigl(\CC^N\bigr)^{\ot n}$} where
\smash{$W=V\ot\bigl(\CC^m\bigr)^{\ot n}$}.
By substituting~\eqref{yact} for $y_p$ in~\eqref{tact}, we get the sum
\ben
\sum_{p=1}^n
\Bigg(-
\sum_{a,b=1}^m E_{ ba}\ot e_{ab}^{(p)}
 \Bigg)^{r-1}\ot e^{(p)}_{ij}
\een
acting on the vector space
\smash{$V\ot\bigl(\CC^m\bigr)^{\ot n}\ot\bigl(\CC^N\bigr)^{\ot n}$}.
By using the relations
\ben
e_{ab}^{(p)} e_{cd}^{(p)}=\de_{bc} e_{ad}^{(p)}
\qquad \text{for} \ p=1,\dots,n,
\een
the last displayed sum can be rewritten as
\ben
\sum_{p=1}^n\
\sum_{c_1\dots,c_r=1}^m\
(-1)^{ r-1} E_{c_2c_1}
\dots
E_{c_rc_{r-1}}\ot
e_{c_1c_r}^{(p)}\ot
{\rm e}^{(p)}_{ij}.
\een
For any $n>0$ by identifying the subspace
\ben
\bigl((\CC^m)^{\ot n}\ot\bigl(\CC^N\bigr)^{\ot n}\bigr){}^{ \Sym_n}
\subset
(\CC^m)^{\ot n}\ot\bigl(\CC^N\bigr)^{\ot n}
\een
with the space $\Pr^{ n}\bigl(\CC^m\ot\CC^N\bigr)$
of polynomial functions on $\CC^m\ot\CC^N$
of degree $n$, the operator
\ben
\sum_{p=1}^n
e_{c_1c_r}^{(p)}\ot e^{(p)}_{ij}
\een
on the subspace
is identified with the operator $x_{c_1i} \di_{c_rj}$
on $\Pr^{ n}\bigl(\CC^m\ot\CC^N\bigr)$. Note that the operator~${x_{c_1i} \di_{c_rj}}$ acts on $\Pr^{ 0}\bigl(\CC^m\ot\CC^N\bigr)$
as zero. Hence the sum~\eqref{combact} also acts on the vector space
\eqref{yangmod} with $n=0$ as zero. Thus we proved the first assertion
of Proposition~\ref{prop:dast} for any $n\geqslant0$.
The second assertion of Proposition~\ref{prop:dast}
follows from the respective
assertion of Proposition~\ref{prop:ast}.
\epf

In the proof of Proposition~\ref{prop:ast}, we stated
that any $p=1,\dots,n$ and $c,d=1,\dots,m$
the sum~\eqref{yact} commutes with the element
displayed at the end of that proof. Thus we get the next result.

\bco
\label{cor:ytenprod}
Mapping \smash{$T_{ij}^{ (r)}$}
to the element~\eqref{combact}
defines a~homomorphism of algebras
\beql{lastrem}
\Y(\gl_N) \to \U(\gl_{ m})\ot \PD \bigl(\CC^m\ot\CC^N\bigr).
\eeq
Its image is contained in the
centralizer of the image of $\gl_{ m}$ in
$\U(\gl_{ m})\ot\PD \bigl(\CC^m\ot\CC^N\bigr)$.
\eco

\bre
\label{rem:clad}
The basis element $E_{ab}\in\gl_{ m}$ acts on the space~\eqref{yangmod} as
\beql{eabact}
E_{ab}\ot1+
\sum_{k=1}^N
1\ot x_{ak} \di_{ bk}.
\eeq
One can check by a~straightforward calculation
that the elements~\eqref{combact} and~\eqref{eabact}
of the algebra~${\U(\gl_{ m})\ot\PD \bigl(\CC^m\ot\CC^N\bigr)}$
commute with each other. Moreover, by using the first fundamental theorem
of invariants for the complex group $\operatorname{GL}_m$
one can prove that the commutant of all elements~\eqref{eabact}
with $a,b=1,\dots,m$ in $\U(\gl_{ m})\ot\PD \bigl(\CC^m\ot\CC^N\bigr)$
is generated by the subalgebra~${\Zr (\gl_{ m})\ot1}$ and by all
the elements~\eqref{combact}.
Here $\Zr (\gl_{ m})$ is
the centre of the algebra $\U(\gl_{ m})$,
see the proof of~\cite[Proposition~8.3.2]{m:ams} for a~similar argument.
This property extends the classical theorem
\cite[Section~2.3]{h:pit} stating that two families of operators
on $\Pr \bigl(\CC^m\ot\CC^N\bigr)$,
\begin{align}
\label{glmact}
&\sum_{k=1}^N
x_{ak} \di_{ bk},
\qquad \text{where} \quad a,b=1,\dots,m,
\\
\label{glnact}
&\sum_{c=1}^m
x_{ci} \di_{cj},
\ \qquad \text{where} \quad i,j=1,\dots,N
\end{align}
generate their mutual commutants in $\PD \bigl(\CC^m\ot\CC^N\bigr)$.
The operators~\eqref{glmact} and~\eqref{glnact} describe~the
actions on $\Pr \bigl(\CC^m\ot\CC^N\bigr)$ of the basis elements
$E_{ab}\in\gl_{ m}$ and $E_{ij}\in\gl_N$, respectively.
\ere

Note that by setting $n=0$ in~\eqref{tact} we obtain the zero sum.
The sum~\eqref{5.3} and the products~\eqref{5.4},\eqref{5.44} are
all equal to $1$ in this case.

Let us now consider the infinite direct sum of bimodules over
$\gl_{ m}$ and $\Y(\gl_N)$,
\ben
\mathop{\oplus}\limits_{n=0}^\infty V\ot\Sr^{ n}\bigl(\CC^m\ot\CC^N\bigr)
=V\ot\Sr \bigl(\CC^m\ot\CC^N\bigr).
\een
Denote this bimodule by $\Ec_m(V)$. So $\Ec_m$
is a~functor from the category of all $\gl_{ m} $-modules to the
category of bimodules over $\gl_{ m}$ and $\Y(\gl_N) $.
By identifying the symmetric algebra
$\Sr \bigl(\CC^m\ot\CC^N\bigr)$ with the ring
$\Pr \bigl(\CC^m\ot\CC^N\bigr)$,
the action of \smash{$T_{ij}^{ (r)}$}
on $\Ec_m(V)$ is described by the formula~\eqref{combact}.

We finish this section with an observation
on matrices with entries from the 
algebra $\U(\gl_{ m})$.
Let $E$ be the $m\times m$ matrix whose $ab $-entry is
the generator $E_{ab}\in\gl_{ m}$. Let $\Et$ be the
transposed matrix. Consider the matrix inverse to $u+\Et$
where the summand $u$ indicates a~scalar $m\times m$ matrix
and the inverse is a~formal power
series in $u^{-1}$ with matrix coefficients.
Denote by $F_{ab}(u)$ the $ab $-entry of inverse matrix. Then
\beql{xabu}
F_{ab}(u)=
\de_{ab} u^{-1}-
E_{ ba} u^{-2} +
\sum_{r=1}^\infty
\sum_{c_1,\dots,c_r=1}^m
(-1)^{ r+1}
E_{c_1a} E_{c_2c_1}\cdots E_{c_rc_{r-1}} E_{ b c_r}
u^{ -r-2}
\eeq
by definition.
Therefore, the homomorphism in Corollary~\ref{cor:ytenprod}
can be described by mapping
\ben
T_{ij}(u)\mapsto\de_{ij} +\sum_{a,b=1}^m
F_{ab}(u)\ot x_{ai} \di_{ bj}.
\een
By using this observation, in the next section we will establish a~relation
between the family of functors $\Ec_1, \Ec_2,\dots$
and the comultiplication~\eqref{Delta} on $\Y(\gl_N)$.

\section{Parabolic induction}
\label{sec:parind}

For any $\gl_{ m}$-module $V$, take the bimodule
$\Ec_m(V)$ over the Lie algebra $\gl_{ m}$ and over the Yangian~$\Y(\gl_N)$.
Further, let $U$ be a~module over the Lie algebra $\gl_{ l}$ where
$l$ is any positive integer. Then~$\Ec_{ l}(U)$ is a~bimodule over
$\gl_{ l}$ and $\Y(\gl_N)$. For any $t\in\CC$, denote by
$\Ec_{ l}^{ t} (U)$ the $\Y(\gl_N) $-module obtained
from $\Ec_{ l}(U)$ via pull-back through the automorphism
\eqref{shift} of the algebra $\Y(\gl_N)$.
As a~$\gl_{ l} $-module, $\Ec_{ l}^{ t} (U)$
coincides with $\Ec_{ l} (U)$.

The decomposition $\CC^{ m+l}=\CC^m\oplus\CC^{ l}$
determines an embedding of the direct sum $\gl_{ m}\oplus\gl_{ l}$
of Lie algebras into
$\gl_{ m+l}$. As a~subalgebra of $\gl_{ m+l}$, here
the direct summand $\gl_{ m}$ is spanned by the matrix units
$E_{ab}\in\gl_{ m+l}$, where $a,b=1,\dots,m$.
The direct summand $\gl_{ l}$ is then spanned by~$E_{ab}$, where $a,b=m+1,\dots,m+l$.
Let $\q$ and $\qp$ be
the Abelian subalgebras of $\gl_{ m+l}$
spanned respectively by matrix units $E_{ ba}$ and
$E_{ab}$ for all $a=1,\dots,m$ and $b=m+1,\dots,m+l$. Put
\ben
\p=\gl_{ m}\oplus\gl_{ l}\oplus\qp.
\een
Then $\p$ is a~maximal parabolic subalgebra of the reductive
Lie algebra $\gl_{ m+l}$.
As a~vector space,
$
\gl_{ m+l}=\q\oplus\p.
$
Similarly to the notation we used in Section~\ref{sec:drinfun},
let us now denote by $V\bt U$ the $\gl_{ m+l} $-module
\textit{parabolically induced}
from the $\gl_{ m}\oplus\gl_{ l} $-module $V\ot U$.
To define this $V\bt U $, one first extends the action of the Lie algebra
$\gl_{ m}\oplus\gl_{ l}$ on $V\ot U$ to the Lie algebra $\p$ so that
any element of the subalgebra $\qp\subset\p$ acts on $V\ot U$ as zero.
By definition, $V\!\bt U$ is the $\gl_{ m+l} $-module induced from the
$\p $-module $V\ot U$.

Consider the bimodule $\Ec_{ m+l}( V\bt U )$
over $\gl_{ m+l}$ and $\Y(\gl_N) $.
The action of $\Y(\gl_N)$ commutes with the
action of the Lie algebra $\gl_{ m+l}$,
and hence with the action of the subalgebra $\q\subset\gl_{ m+l}$.
Therefore, the vector space
$\Ec_{ m+l}( V\bt U )_{ \q}$
of coinvariants of the action of the subalgebra $\q$
is a~quotient of the $\Y(\gl_N) $-module
$\Ec_{ m+l}( V\bt U )$. The Lie subalgebra
$\gl_{ m}\oplus\gl_{ l}\subset\gl_{ m+l}$ acts on the quotient space too.

\bth
\label{thm:parind}
The bimodule $\Ec_{ m+l}( V\bt U )_{ \q}$
over the Yangian $\Y(\gl_N)$ and over
the direct sum $\gl_{ m}\oplus\gl_{ l}$
is equivalent to the tensor product
$\Ec_m(V)\ot\Ec_{ l}^{ m} (U) $.
\eth

One can prove this statement by using Theorem~\ref{thm:drindelt}.
We will provide another proof which is based on the following
simple lemma. Consider again
the $m\times m$ matrix $E$ whose $ab $-entry is
the generator $E_{ab}\in\gl_{ m}$. The transposed matrix
is denoted by $\Et $, and
the $ab $-entry $F_{ab}(u)$ of the matrix
inverse to $u+\widetilde{E}$ is given by~\eqref{xabu}.
Let us denote by $Z(u)$ the trace of the inverse matrix,
\ben
Z(u) = \sum_{c=1}^m F_{cc}(u).
\een
Then $Z(u)$ is a~formal power series in $u^{-1}$
with coefficients from $\U(\gl_{ m})$.
Note that the leading term of this series is $m u^{-1} $.
It is well known that the other coefficients of the series $Z(u)$
are free generators of the centre of the algebra $\U(\gl_{ m})$,
see, for instance,~\cite[Section~59]{z:ams}.

Now regard the coefficients of the series $F_{ab}(u)$ and $Z(u)$
as elements of the algebra
$\U(\gl_{ m+l})$ by using our embedding of
the Lie algebra $\gl_{ m}$ to $\gl_{ m+l}$.

\ble
\label{lem:lemma2}
For any $a=1,\dots,m$ and $d=1,\dots,l$,
we have an equality of the series
with coefficients in the algebra $\U(\gl_{ m+l}) $,
\ben
\sum_{b=1}^m E_{ m+d,b} F_{ab}(u)
 =
\sum_{b=1}^m F_{ab}(u) E_{ m+d,b} (1-Z(u)).
\een
\ele

\begin{proof}
For any indices $b,c,e=1,\dots,m$ and $d=1,\dots,l$, we have the equality
\ben
( \de_{ec} u+E_{ec} ) E_{ m+d,b}
 =
E_{ m+d,b} ( \de_{ec} u+E_{ec} )-\de_{eb} E_{ m+d,c}.
\een
Multiplying both sides of this equality by $F_{ac}(u)$ on the left
and taking sums over $c=1,\dots,m$, we obtain the equality
\ben
\de_{ae} E_{ m+d,b}
 = \sum_{c=1}^m
F_{ac}(u) E_{ m+d,b} ( \de_{ec} u+E_{ec} )
 - \sum_{c=1}^m
F_{ac}(u) \de_{eb} E_{ m+d,c}.
\een
Multiplying both sides of the latter equality by $F_{eb}(u)$ on the right
and taking sums over the index $e=1,\dots,m$, we get the equality
\ben
E_{ m+d,b} F_{ab}(u)
 =
F_{ab}(u) E_{ m+d,b}
 - \sum_{c=1}^m
F_{ac}(u) E_{ m+d,c} F_{bb}(u).
\een
By taking sums over $b=1,\dots,m$ here and using the definition
of the series $Z(u)$, we complete the proof of the lemma.
\epf

We will also use a~well-known formula which applies to square matrices over any unital ring.
This formula is easy to verify, see, for instance,
the proof of~\cite[Lemma 3.2]{b:is}.
Take any invertible matrix of size $(m+l)\times(m+l)$ over the ring.
Write this matrix and its inverse as
\beql{blockmat}
\begin{bmatrix}
 A&B
\\
 C&D
\end{bmatrix}
\qquad\textrm{and}\qquad
\begin{bmatrix}
 \At&\Bt
\\
 \Ct&\Dt
\end{bmatrix}
\eeq
where $A$, $B$, $C$, $D$ and $\At$, $\Bt$, $\Ct$, $\Dt$ are matrices of sizes
$m\times m $,
$m\times l $,
$l\times m $,
$l\times l$, respectively.
Suppose that the matrices $A$ and $D$ are also invertible.
Then the matrices
$A-B D^{-1} C$ and~${D-C A^{-1}B}$ are invertible too, and
\beql{blockinverse}
\begin{bmatrix}
 \At&\Bt
\\
 \Ct&\Dt
\end{bmatrix}
=
\begin{bmatrix}
\bigl(A-B D^{-1} C\bigr)^{-1}
&
-A^{-1}B \bigl( D-C A^{-1}B\bigr)^{-1}
\\
 -D^{-1}C \bigl(A-B D^{-1} C\bigr)^{-1}
&
\bigl( D-C A^{-1}B\bigr)^{-1}
\end{bmatrix}
.
\eeq

Let us begin our proof of Theorem~\ref{thm:parind}.
The 
vector space of the $\gl_{ m+l}$-module $V\bt U$
can be identified with the tensor product $\U(\q)\ot V\ot U$
so that the Lie subalgebra $\q\subset\gl_{ m+l}$ acts via
left multiplication on the first tensor factor $\U(\q)$.
Then $V\ot U$ is identified with the subspace
\beql{onesub}
1\ot V\ot U\subset \U(\q)\ot V\ot U.
\eeq
Here 
any element of the subalgebra $\qp\subset\gl_{ m+l}$ acts as zero, while
the two direct summands
of the subalgebra $\gl_{ m}\oplus\gl_{ l}\subset\gl_{ m+l}$
act non-trivially only on the tensor factors $V$ and $U$, respectively.
All this determines the action of Lie algebra $\gl_{ m+l}$ on
$\U(\q)\ot V\ot U $. Consider $\Ec_{ m+l} ( V\bt U )$
as a~$\gl_{ m+l}$-module. Let us denote it by $W$ for short.
It is a~tensor product of two $\gl_{ m+l} $-modules,
\ben
W=(V\bt U)\ot\Pr \bigl(\CC^{ m+l}\ot\CC^N\bigr)=
\U(\q)\ot V\ot U\ot\Pr \bigl(\CC^{ m+l}\ot\CC^N\bigr).
\een

The vector spaces of the $\Y(\gl_N) $-modules
$\Ec_m(V)$ and $\Ec_{ l}^{ m} (U)$ are respectively
$V\ot \Pr \bigl(\CC^m\ot\CC^N\bigr)$ and $U\ot \Pr \bigl(\CC^l\ot\CC^N\bigr) $.
Identify the tensor product of these two vector spaces with
\beql{vuprod}
V\ot U\ot \Pr \bigl(\CC^m\ot\CC^N\bigr)\ot\Pr (\CC^l\ot\CC^N)=
V\ot U\ot \Pr \bigl(\CC^{ m+l}\ot\CC^N\bigr),
\eeq
where we use the standard direct sum decomposition
$
\CC^{ m+l}\ot\CC^N=
\CC^m\ot\CC^N\oplus\CC^l\ot\CC^N.
$

Regard the tensor product $V\ot U$ in~\eqref{vuprod} as a~module over
the subalgebra $\gl_{ m}\oplus\gl_{ l}\subset\gl_{ m+l}$. This subalgebra
also acts on $\Pr \bigl(\CC^{ m+l}\ot\CC^N\bigr)$ naturally. Define a~linear map
\ben
\chi\colon\ V\ot U\ot \Pr \bigl(\CC^{m+l}\ot\CC^N\bigr) \to W / ( \q W)
\een
by mapping
$
y\ot x\ot f \mapsto 1\ot y\ot x\ot f + \q W
$
for any 
$y\in V$, $x\in U$ and $f\in\Pr \bigl(\CC^{m+l}\ot\CC^N\bigr)$.
The map $\chi$ evidently intertwines the actions of the Lie
algebra $\gl_{ m}\oplus\gl_{ l}$.

The Lie subalgebra $\q\subset\gl_{ m+l}$ acts
on the tensor factors $V$ and $U$ of $W$ trivially. Hence the
bijectivity of the map $\chi$ will follow from its particular case
when $V$ and $U$ are the trivial modules~$\CC$ over
the Lie algebras $\gl_{ m}$ and $\gl_{ l}$ respectively.
In this case $W=\U(\q)\ot\Pr \bigl(\CC^{ m+l}\ot\CC^N\bigr)$ while
the subspace $\q W\subset W$ is spanned by the elements
$
X ( z\ot f )=
( X z )\ot f+z\ot( X f )$,
where~${z\in\U(\q)}$, $f\in\Pr \bigl(\CC^{m+l}\ot\CC^N\bigr)$ and $X\in\q$.
We may assume that $z$ is a~product of elements of $\q$.
The surjectivity of the map $\chi$ now follows by
induction on the number of the factors of $z$.

Let us show that in our case of the trivial modules $V$ and $U$
the map $\chi$ is injective.
Consider the action of $\q$ on the vector space
$
\Pr \bigl(\CC^{ m+l}\ot\CC^N\bigr)=
\Pr \bigl(\CC^m\ot\CC^N\bigr)\ot\Pr \bigl(\CC^l\ot\CC^N\bigr).
$
This vector space is a~direct sum over $n=0,1,2, \dots$ of its subspaces
$\Pr^{ n} \bigl(\CC^m\ot\CC^N\bigr)\ot\Pr \bigl(\CC^l\ot\CC^N\bigr)$.
Denote the latter subspace by $S_{ n}$.
The action of $\q$ annihilates $S_{ 0}$
and maps $S_{ n}\to S_{ n-1}$ when $n>0$.
For $r=0,1,2, \dots$ let $J_{ r}$ be the subspace of $\U(\q)$ spanned
by $r$ products of elements of $\q$. The Lie algebra $\q$ acts
on $\U(\q)$ via left multiplication. This action of $\q$ maps
$J_{ r}\to J_{ r+1}$ for any $r$.

Equip the vector space $W=\U(\q)\ot\Pr \bigl(\CC^{ m+l}\ot\CC^N\bigr)$
with $\ZZ $-grading so that the degree of the
subspace $J_{ r}\ot S_{ n}$ is $n-r$.
The action of $\q$ on $W$ has degree $- 1$ relative to the grading.
Suppose that the subspace $\q W$
contains a~non-zero vector $1\ot f $. We will bring this to a~contradiction.
Let $\fb\in\q\ot W$ be any element going to $1\ot f$
via the map $\q\ot W\to W$ that defines the action of $\q$ on $W$.
Since the action of $\q$ is graded,
we may assume that the element $\fb$ is homogeneous
relative to our $\ZZ $-grading on $W$. Let $n$ be the degree
of $\fb$. Then $n>0$ because $f\neq0$.

For any $r$, consider the component of $\fb$ in the direct summand
$\q\ot J_{ r}\ot S_{ n+r}$ of $\q\ot W$.
It is a~sum of elements of the form
$X_{ r}\ot z_{ r}\ot e_{ r}$ where
$X_{ r}\in\q$, $z_{ r}\in J_{ r}$, $e_{ r}\in S_{ n+r}$.
We will prove by induction on $r$ that the sum of the corresponding images
$( X_{ r} z_{ r} ) e_{ r}$ equals $(-1)^r f$.
So our component of $\fb$ is non-zero for any $r$.
This will be the contradiction.

For the induction base regard the component of $\fb$ in $\q\ot J_{ 0}\ot S_{ n}$.
It is a~sum of elements of the form $X\ot1\ot e$ where $e\in S_{ n}$.
The sum of corresponding images
$X e$ equals $f$ as needed.

Next, suppose that $r>0$ and make the induction assumption for $r-1$
instead of $r$. Write
the component of $\fb$ in $\q\ot J_{ r}\ot S_{ n+r}$ as above.
Then the sum of the elements $z_{ r}\ot( X_{ r} e_{ r} )$
equals the negative of the sum of the elements
$( X_{ r-1} z_{ r-1} )\ot e_{ r-1}$
from the induction assumption since
\begin{align*}
&X_{ r} ( z_{ r}\ot e_{ r} )=
( X_{ r} z_{ r} )\ot e_{ r}+
z_{ r}\ot( X_{ r} e_{ r} ),
\\
&X_{ r-1} ( z_{ r-1}\ot e_{ r-1} )=
( X_{ r-1} z_{ r-1} )\ot e_{ r-1}+
z_{ r-1}\ot( X_{ r-1} e_{ r-1} ),
\end{align*}
while the component in $J_{ r}\ot S_{ n+r-1}$ of
$1\ot f\in W$ is zero. By using the induction assumption itself,
we now infer that the sum of the images
$( z_{ r} X_{ r} ) e_{ r}$ equals
$- (-1)^{ r-1} f=(-1)^r f$.
Using the commutativity of $\U(\q)$ completes the induction step.

Let us now show that for any $U$ and $V$
the map $\chi$ intertwines the actions of 
$\Y(\gl_N)$. Consider the $(m+l)\times(m+l)$ matrix whose
$ab $-entry is $\de_{ab} u+E_{ ba}$. We regard
$E_{ ba}$ as an element of the algebra
$\U(\gl_{ m+l})$.
Write the matrix and its inverse as~\eqref{blockmat}.
By using the definition~\eqref{Delta}
and the observation made at the end of Section~\ref{sec:funecm},
the action of $\Y(\gl_N)$ on
the vector space~\eqref{vuprod} of the tensor product of
the $\Y(\gl_N) $-modules $\Ec_m(V)$ and $\Ec_{ l}^{ m} (U)$
is given by mapping $T_{ij}(u)$ to
\begin{gather}
\sum_{k=1}^N
\Biggl( \de_{ik} +
\sum_{a,b=1}^m
\bigl(A^{-1}\bigr)_{ab}\ot x_{ai} \di_{ bk} \Biggr)
\Biggl( \de_{kj} +
\sum_{c,d=1}^l
\bigl(( D-m )^{-1}\bigr)_{cd}\ot x_{ m+c,k} \di_{ m+d,j} \Biggr) \nonumber
\\
\qquad=\de_{ij} +
\sum_{a,b=1}^m
\bigl(A^{-1}\bigr)_{ab}\ot x_{ai} \di_{ bj} +
\sum_{c,d=1}^l
\bigl(( D-m )^{-1}\bigr)_{cd}\ot x_{ m+c,i} \di_{ m+d,j} \label{sum1}
\\
\phantom{\qquad=}{}
+
\sum_{k=1}^N
\sum_{a,b=1}^m
\sum_{c,d=1}^l
\bigl(A^{-1}\bigr)_{ab} \bigl(( D-m )^{-1}\bigr)_{cd}\ot
x_{ai} \di_{ bk} x_{ m+c,k} \di_{ m+d,j}.\label{sum2}
\end{gather}
Note that in the line~\eqref{sum2}, we have
$\di_{ bk} x_{ m+c,k}=x_{ m+c,k} \di_{ bk}$
since $b\leqslant m$.
The first tensor factors of the summands in
\eqref{sum1} and~\eqref{sum2} correspond to the
action of 
$\U( \gl_{ m}\oplus\gl_{ l} )$ on $V\ot U $.

By again using the observation we made at the end
of Section~\ref{sec:funecm}, the action of $\Y(\gl_N)$
on the vector space $W$ can be described by mapping the series $T_{ij}(u)$ to
\begin{align*}
\de_{ij}&+\sum_{a,b=1}^m
\At_{ ab}\ot x_{ai} \di_{ bj} +
\sum_{a=1}^m \sum_{d=1}^l
\Bt_{ ad}\ot x_{ai} \di_{ m+d,j}
\\
& +\sum_{b=1}^m \sum_{c=1}^l
\Ct_{ cb}\ot x_{ m+c,i} \di_{ bj} +
\sum_{c,d=1}^l
\Dt_{ cd}\ot x_{ m+c,i} \di_{ m+d,j}.
\end{align*}
The first tensor factors in the summands here correspond to the
action of $\U(\gl_{ m+l})$ on the vector space
$\U(\q)\ot V\ot U$ of the parabolically induced module $V\bt U $.

Let us apply these first tensor factors to elements of the
subspace~\eqref{onesub}. Using~\eqref{blockinverse} yields \smash{$
\At=\bigl(A-B D^{-1} C\bigr)^{-1} $}.
All entries of the matrix $C$ belong to $\qp$ and
thus act on the subspace~\eqref{onesub} as zero.
Furthermore, here $A=u+\Et$. All entries of the matrix $\Et$
belong to the subalgebra~${\gl_{ m}\subset\gl_{ m+l}}$.
The adjoint action of this subalgebra on $\gl_{ m+l}$
preserves $\qp $. Therefore, the results of applying
\smash{$\bigl(A^{-1}\bigr)_{ab}$} and~\smash{$\At_{ab}$} to elements of
the subspace~\eqref{onesub} are the same.
Similar arguments show that all entries of 
\ben
\Ct=- D^{-1}C (A-B D^{-1} C)^{-1}=- D^{-1}C \At
\een
act on the subspace~\eqref{onesub} as zero.

Now consider the matrix
\smash{$
\Dt=( D-C A^{-1}B)^{-1} $}.
In the notation of Lemma~\ref{lem:lemma2}, the $ab $-entry of the
matrix $A^{-1}$ is $F_{ab}(u) $, and the trace of $A^{-1}$ is~$Z(u)$.
By using that lemma, the $cd $-entry of the $l\times l$
matrix $D-C A^{-1}B$ equals
\begin{gather}
\de_{cd} u +E_{m+d,m+c}-\sum_{a,b=1}^m
E_{ a,m+c} F_{ab}(u) E_{ m+d,b}\notag
\\
\qquad =
\de_{cd} u +E_{m+d,m+c}
-\sum_{a,b=1}^m
E_{ a,m+c} E_{ m+d,b} F_{ab}(u) ( 1-Z(u))^{-1} =
\de_{cd} u +E_{m+d,m+c}\notag
\\
\phantom{\qquad =}{}-\sum_{a,b=1}^m
( E_{ m+d,b} E_{ a,m+c}+
\de_{cd} E_{ab}-\de_{ab} E_{ m+d,m+c} )
 F_{ab}(u) ( 1-Z(u))^{-1} \notag
\vspace{2mm}\\
\phantom{\qquad }{}=\de_{cd} \bigl( u-( m-u Z(u)) ( 1-Z(u))^{-1}\bigr)+
E_{m+d,m+c} \bigl( 1+Z(u) ( 1-Z(u))^{-1}\bigr)\label{dmcd}
\vspace{2mm}\\
\phantom{\qquad= }{}-
\sum_{a,b=1}^m
E_{ m+d,b} E_{ a,m+c}
 F_{ab}(u) ( 1-Z(u))^{-1}.\label{efactor}
\end{gather}
Here we used the identity
\ben
\sum_{a,b=1}^m E_{ab} F_{ab}(u) = m-u Z(u),
\een
which follows from the definitions of $F_{ab}(u)$ and $Z(u)$.
The sum of all terms in~\eqref{dmcd} is ${
( D-m)_{ cd} ( 1-Z(u))^{-1} }$.
The factor $E_{ a,m+c}$ in any summand in 
\eqref{efactor} belongs to $\qp$ while every element of $\qp$
acts on the subspace~\eqref{onesub} as zero.
The coefficients of the series $F_{ab}(u)$ and $Z(u)$ in~\eqref{efactor}
belong to $\U(\gl_{ m})$ while the adjoint action of subalgebra
$\gl_{ m}\subset\gl_{ m+l}$ preserves $\qp$. The adjoint action of
every element $E_{m+d,m+c}\in\gl_{m+l}$ also preserves $\qp $.
Therefore, the result of applying \smash{$\Dt_{cd}$} to elements of
the subspace~\eqref{onesub} is the same as that of applying
$
( 1-Z(u)) (( D-m)^{-1})_{cd} $.

Finally, consider the matrix
\ben
\Bt=- A^{-1}B \bigl( D-C A^{-1}B\bigr)^{-1}=- A^{-1}B \Dt.
\een
The above arguments show that the result of applying
the $ad $-entry of this matrix to
elements of~\eqref{onesub} is the same as that of applying
the $ad $-entry of the matrix
$
- A^{-1}B ( 1-Z(u)) ( D-m)^{-1} $.
By using Lemma~\ref{lem:lemma2} once again, the latter entry equals
\begin{gather*}
- \sum_{b=1}^m \sum_{c=1}^l
F_{ab}(u) E_{ m+c,b}
( 1-Z(u)) \bigl(( D-m)^{-1}\bigr)_{cd}
\\
\qquad=- \sum_{b=1}^m \sum_{c=1}^l
E_{ m+c,b} F_{ab}(u) \bigl(( D-m)^{-1}\bigr)_{cd}.
\end{gather*}

Thus we have proved that
the action of $\Y(\gl_N)$ on the elements of the subspace
\beql{1vu}
1\ot V\ot U\ot\Pr \bigl(\CC^{m+l}\ot\CC^N\bigr)\subset W
\eeq
can be described by mapping the series $T_{ij}(u)$ to the sum
\begin{align}
\de_{ij}&+\sum_{a,b=1}^m
\bigl(A^{-1}\bigr)_{ ab}\ot x_{ai} \di_{ bj} +
\sum_{c,d=1}^l
(1-Z(u)) \bigl(( D-m)^{-1}\bigr)_{ cd}\ot x_{ m+c,i} \di_{ m+d,j}\nonumber
\\
\label{exud}
&- \sum_{a,b=1}^m \sum_{c,d=1}^l
E_{ m+c,b} F_{ab}(u) \bigl(( D-m)^{-1}\bigr)_{cd}
\ot x_{ai} \di_{ m+d,j}.
\end{align}
Let us consider the action of $\Y(\gl_N)$
on the subspace~\eqref{1vu} modulo $\q W$. Since $E_{ m+c,b}\in\q$,
the expression in the line~\eqref{exud} can be then replaced by the sum
\begin{gather*}
\sum_{k=1}^N \sum_{a,b=1}^m \sum_{c,d=1}^l
F_{ab}(u) \bigl(( D-m)^{-1}\bigr)_{cd}
\ot x_{m+c,k} \di_{ bk} x_{ai} \di_{ m+d,j}
\\
\qquad=\sum_{k=1}^N \sum_{a,b=1}^m \sum_{c,d=1}^l
\bigl(A^{-1}\bigr)_{ab} \bigl(( D-m)^{-1}\bigr)_{cd}
\ot x_{m+c,k} x_{ai} \di_{ bk} \di_{ m+d,j}
\\
\phantom{\qquad=}{}+\sum_{c,d=1}^l
Z(u) \bigl(( D-m)^{-1}\bigr)_{cd}
\ot x_{m+c,i} \di_{ m+d,j}.
\end{gather*}
We used the operator equality
$\di_{ bk} x_{ai}=
x_{ai} \di_{ bk}+\de_{ab} \de_{ik} $.
By making this replacement we show that modulo $\q W$,
the action of $\Y(\gl_N)$ on the elements of the subspace~\eqref{1vu}
can be described by mapping the series $T_{ij}(u)$ to the sum
\begin{align*}
\de_{ij}&+\sum_{a,b=1}^m
\bigl(A^{-1}\bigr)_{ ab}\ot x_{ai} \di_{ bj} +
\sum_{c,d=1}^l
(1-Z(u)) \bigl(( D-m)^{-1}\bigr)_{ cd}\ot x_{ m+c,i} \di_{ m+d,j}
\\
&+\sum_{k=1}^N \sum_{a,b=1}^m \sum_{c,d=1}^l
\bigl(A^{-1}\bigr)_{ab} \bigl(( D-m)^{-1}\bigr)_{cd}
\ot x_{m+c,k} x_{ai} \di_{ bk} \di_{ m+d,j}
\\
&+\sum_{c,d=1}^l
Z(u) \bigl(( D-m)^{-1}\bigr)_{cd}
\ot x_{m+c,i} \di_{ m+d,j},
\end{align*}
which is equal to the sum of the series in the lines
\eqref{sum1} and~\eqref{sum2}.
This equality shows that the map $\chi$ intertwines the actions of
the Yangian $\Y(\gl_N)$.
Theorem~\ref{thm:parind} is now proved.

By the transitivity of induction, this theorem
can be extended from maximal to all
parabolic subalgebras of the Lie algebra $\gl_{ m}$.
Consider the case of the Borel
subalgebra $\h\oplus\np$ of $\gl_{ m}$.
Here $\h$ is the Cartan subalgebra of $\gl_{ m}$ spanned
by the elements $E_{aa}$ whereas
$\np$ is the nilpotent subalgebra of $\gl_{ m}$ spanned
by the elements $E_{ab}$ with $a<b$.

Take any element $\mu$ of the vector space $\h^\ast$ dual to
$\h$. Any such an element is called a~\textit{weight}.
Any weight $\mu$ can be identified with
the sequence $( \mu_1,\dots,\mu_m)$ of its \textit{labels},
where $\mu_a=\mu (E_{aa})$ for each $a=1,\dots,m$.
Consider the Verma module $M_{ \mu}$ over the Lie algebra
$\gl_{ m} $. It can be described as the quotient of the algebra
$\U(\gl_{ m})$ by the left ideal generated by all the elements~$E_{ab}$ with~${a<b}$ and the elements $E_{aa}-\mu_a$.
The elements of the Lie algebra $\gl_{ m}$ act on this quotient
via left multiplication. The image of the element $1\in\U(\gl_{ m})$
in this quotient is denoted by $1_\mu $. Then
$X 1_\mu=0$ for all $X\in\np$ while
$X 1_\mu=\mu (X) 1_\mu$ for all $X\in\h$.

For any positive $n$, we can
apply the Cherednik functor~\eqref{cherfun} to the
$\gl_{ m}$-module $V=M_{ \mu}$. Then we get the $\He_n$-module
\ben
W=\Cc_{ m}(M_{ \mu})=
\bigl( M_{ \mu}\ot(\CC^m)^{\ot n}\bigr)_{ \n}.
\een
Next, let us apply the Drinfeld functor~\eqref{drinfun} to this
$\He_n$-module $W$.
We get the $\Y(\gl_N)$-module
\ben
\Dc_{ n}(W)=
\bigl(\bigl( M_{ \mu}\ot(\CC^m)^{\ot n}\bigr)_{ \n}\ot
\bigl(\CC^N\bigr)^{\ot n}\bigr)^{ \Sym_n}
=\bigl( M_{ \mu}\ot\Sr^{ n}\bigl(\CC^m\ot\CC^N\bigr)\bigr)_{ \n}.
\een
The $\Y(\gl_N)$-module at the right-hand side of the last equality
is also defined for $n=0$.
In that case, the action of $\Y(\gl_N)$ is trivial, that is defined
via the counit homomorphism $\Y(\gl_N)\to\CC$.
By taking the direct sum over all $n=0,1,2, \dots$,
we obtain the $\Y(\gl_N) $-module
\ben
\Ec_m( M_{ \mu})_{ \n}=
\bigl( M_{ \mu}\ot\Sr \bigl(\CC^m\ot\CC^N\bigr)\bigr)_{ \n}.
\een
Observe that $\Ec_m( M_{ \mu})_{ \n}$ is also a~module over
the Cartan subalgebra $\h\subset\gl_{ m}$. By using the basis~${E_{11}, \dots, E_{mm}}$, identify $\h$ with the direct sum of $m$
copies of the Lie algebra $\gl_{ 1}$.
Consider the Verma modules $M_{ \mu_1}, \dots, M_{ \mu_m}$ over
$\gl_{ 1}$. By applying Theorem~\ref{thm:parind} repeatedly, we obtain the following.

\bco
\label{cor:bimequiv}
The bimodule $\Ec_m( M_{ \mu})_{ \n}$ of $\h$ and $\Y(\gl_N)$
is equivalent to the tensor product
\ben
\Ec_{ 1} ( M_{ \mu_1})
\ot
\Ec{ }_1^1 ( M_{ \mu_2})
\ot
\cdots
\ot
\Ec{ }_1^{m-1} ( M_{ \mu_m}).
\een
\eco

We complete this section with describing for any
$z,w\in\CC$ the bimodule $\Ec{}_1^{ z} (M_{ w})$
over $\gl_{ 1}$ and~$\Y(\gl_N)$.
The Verma module $M_{ w}$ over the Lie algebra
$\gl_{ 1}$ is one-dimensional, and the element~${E_{11}\in\gl_{ 1}}$ acts 
as multiplication by $w$.
The vector space of
$\Ec_{ 1} (M_{ w})$ is the symmetric algebra
$\Sr \bigl(\CC^{ 1}\ot\CC^N\bigr)=\Sr \bigl(\CC^N\bigr)$
which we identify with
$\Pr \bigl(\CC^{ 1}\ot\CC^N\bigr)=\Pr \bigl(\CC^N\bigr) $.
Then $E_{11}$ acts on~$\Ec_{ 1}(M_{ w})$ as the differential operator
\ben
w + \sum_{k=1}^N x_{1k} \di_{ 1k}.
\een

The action of $E_{11}$ on $\Ec{}_1^{ z} (M_{ w})$
is the same as on $\Ec_{ 1}(M_{ w}) $.
The generator \smash{$T_{ij}^{ (r)}$} of $\Y(\gl_N)$
with~${r=1,2, \dots}$
acts on $\Ec_{ 1}(M_{ w})$ as the differential operator
$
(- w)^{ r-1} x_{1i} \di_{ 1j} $.
This is the case $m=1$ of our Proposition~\ref{prop:dast}.
The operator $x_{1i} \di_{ 1j}$ describes the
action of the element $E_{ij}\in\gl_N$
on~${\Pr \bigl(\CC^{ 1}\ot\CC^N\bigr)=\Pr \bigl(\CC^N\bigr)}$.
Therefore, the action of $\Y(\gl_N)$ on
$\Ec_{ 1}(M_{ w})$ can be obtained from the action
of $\gl_N$ on $\Pr \bigl(\CC^N\bigr)$ by pulling back through
the evaluation homomorphism~\eqref{eval} and then
through the automorphism~\eqref{shift} where $t=- w$.
Hence the action of $\Y(\gl_N)$ on
$\Ec{}_1^{ z} (M_{ w})$
can be obtained from the action
of $\gl_N$ on $\Pr \bigl(\CC^N\bigr)$ by pulling back through
the evaluation homomorphism~\eqref{eval} and then
through the automorphism~\eqref{shift} where $t=z-w$.

\section{Zhelobenko operators}\label{sec:zheloper}

Let us consider the symmetric group $\Sym_m$ as the Weyl group of
the reductive Lie algebra $\gl_{ m}$. This group acts on the
vector space $\gl_{ m}$ so that for any $s\in\Sym_m$ and $a,b=1,\dots,m$
\ben
s\colon\ E_{ab}\mapsto E_{s(a)s(b)}.
\een
This action extends to an action of $\Sym_m$
by automorphisms of the associative algebra $\U(\gl_{ m})$.
The group $\Sym_m$ also acts on the dual vector space $\h^\ast $.
Let $E_{11}^{ \ast}, \dots, E_{mm}^{ \ast}$ be the basis
of $\h^\ast$ dual to the basis $E_{11}, \dots, E_{mm}$ of $\h $. Then
\ben
s\colon\ E_{aa}^{ \ast}\mapsto E_{s(a)s(a)}^{ \ast}.
\een
If we identify each weight $\mu\in\h^\ast$ with
the sequence $( \mu_1,\dots,\mu_m)$ of its labels, then
$
s\colon ( \mu_1,\dots,\mu_m) \allowbreak\mapsto
( \mu_{ s^{-1}(1)},\dots,\mu_{ s^{-1}(m)} ) $.

For all $a,b=1,\dots,m$, put $\ve_{ab}=E_{aa}^{ \ast}-E_{bb}^{ \ast}$.
The elements $\ve_{ab}\in\h^\ast$ with $a<b$ and $a>b$ are
the \textit{positive} and \textit{negative roots},
respectively. Note that $\ve_{ab}=0$ when $a=b$.
The elements~${\ve_c=\ve_{c,c+1}\in\h^\ast}$ with $c=1,\dots,m-1$ are
\textit{simple roots}. Put
$
E_{c}=E_{c,c+1} $,
$
F_{c}=E_{c+1,c}$ and~${H_c=E_{cc}-E_{c+1,c+1} }$.
For any index $c=1,\dots,m-1$, these three elements of the
Lie algebra~$\gl_{ m}$ span a~subalgebra
isomorphic to the Lie algebra $\mathfrak{sl}_{ 2}$.

Denote by $\ga$ the homomorphism
$\U(\gl_{ m})\to\PD \bigl(\CC^m\ot\CC^N\bigr)$ such that
$\ga (E_{ab})$ is the differential operator~\eqref{glmact}.
The group $\Sym_m$ acts by automorphisms of the algebra
$\PD \bigl(\CC^m\ot\CC^N\bigr)$ so that~${
s\colon x_{ak} \mapsto x_{s(a)k} }$, $
\di_{ bk} \mapsto\di_{ s(b)k} $.
Note that the homomorphism $\ga$ is $\Sym_m $-equivariant. Let~$\Ar$ be
the associative algebra generated by the algebras
$\U(\gl_{ m})$ and $\PD \bigl(\CC^m\ot\CC^N\bigr)$
with the commutation cross relations
\beql{defar}
[X,Y]=[ \ga (X),Y]
 \qquad\textrm{for}\
X\in\gl_{ m},
Y\in\PD \bigl(\CC^m\ot\CC^N\bigr).
\eeq

We can define an isomorphism of associative algebras
\beql{atp}
\Ar \to\U(\gl_{ m})\ot\PD \bigl(\CC^m\ot\CC^N\bigr)
\eeq
by mapping
$
X\mapsto X\ot1+1\ot\ga (X)$ and $
Y\mapsto 1\ot Y$
for all $X\in\gl_{ m}$ and $Y\in\PD \bigl(\CC^m\ot\CC^N\bigr)$.
This isomorphism is $\Sym_m$-equivariant, and the image
of the element $E_{ab}\in\gl_{ m}$ under this isomorphism
equals the sum~\eqref{eabact}.

Let us denote by \smash{$\Uo$}
the ring of fractions of the commutative
algebra $\U(\h)$ relative to the multiplicative set of
denominators generated by the elements of
\beql{denset}
\{ E_{aa}-E_{bb}+z\mid 1\leqslant a,b\leqslant m ;\,
a\neq b ;\, z\in\ZZ \}.
\eeq
The elements of this ring can also
be regarded as rational functions on the vector space
$\h^\ast $. The elements of
$\U(\h)\subset\Uo$
are then regarded as polynomial functions on $\h^\ast $.
Let $\Ab$ be the ring of fractions of $\Ar$
relative to the same generating set~\eqref{denset},
regarded as a~subset of $\Ar$
by using the embedding of $\h\subset\gl_{ m}$
into $\Ar $. The ring $\Ab$ is well defined
due to the relations in $\Ar $,
\ben
[ H,E_{ab} ]=\ve_{ab}(H) E_{ab},
\qquad
[ H,x_{ak} ]=
E_{aa}^{ \ast}(H) x_{ak},
\qquad
[ H,\di_{ bk} ]=
- E_{ bb}^{ \ast}(H) \di_{ bk}
\een
for $a,b=1,\dots,m$ and any $H\in\h $.
Due to these relations, $\Ar$ has a~basis of weight vectors
relative to the adjoint action of $\h$. For any such vector $Y$ and
any $a\neq b,z\in\ZZ$, there is $w\in\ZZ$ satisfying\!
\beql{orel}
Y( E_{aa}-E_{bb}+z )=
( E_{aa}-E_{bb}+w ) Y.
\eeq
It follows that the ring $\Ar$ obeys the left Ore condition relative
to the generating set~\eqref{denset}.
Using left multiplication by elements of $\Uo$,
the ring of fractions $\Ab$ becomes a~left module over $\Uo$.

The ring $\Ab$ is also an associative algebra over the field $\CC$.
For every index $c=1,\dots,m-1$ define a~linear map $\xi_{ c}\colon \Ar\to\Ab$
by setting
\beql{q1}
\xi_{ c} ( Y)=\sum_{r=0}^\infty
\bigl( r ! H_c^{ (r)} \bigr)^{-1} E_c^{ r}
\widehat{F}_c^{ r}( Y)
\eeq
for $Y\in\Ar $. Here for any $r\geqslant0$,
\smash{$
H_c^{ (r)}=H_c(H_c-1)\cdots(H_c-r+1)$}
and $\widehat{F}_c$ is the operator of adjoint action
corresponding to the element $F_c\in\Ar $,
$
\widehat{F}_c( Y)=[ F_c,Y ] $.
In particular, we set~\smash{$H_c^{ (0)}=1 $}.
For any given $Y\in\Ar$, only finitely many terms of the sum
\eqref{q1} differ from zero, hence the map $\xi_{ c}$ is well defined.

We denoted by $\n$
the nilpotent subalgebra of $\gl_{ m}$ spanned
by the elements $E_{ab}$ with $a>b$.
Let $\Jr$ be the right ideal of the algebra $\Ar$
generated by the elements of the subalgebra $\n\subset\gl_{ m}$.
Denote \smash{$\Jb=\Uo \Jr$},
this is a~right ideal of the algebra $\Ab$.

\bpr\label{prop:zprop1}
For any elements $X\in\h$ and $Y\in\Ar$, we have
\begin{align}
\label{q11}
&\xi_{ c} ( X Y )\in
( X+\ve_c(X)) \xi_{ c}( Y) + \Jb,
\\
\label{q12}
&\xi_{ c} ( Y X )\in
\xi_{ c} ( Y) ( X+\ve_c(X)) + \Jb.
\end{align}
\epr

\bpf
If $\ve_{ c}(X)=0$, then $[ E_c,X ]=[ F_c,X ]=0$.
Then we also have
\smash{$
\widehat{F}_c ( X Y )=X \widehat{F}_c (Y)$} and $
\widehat{F}_c ( YX )=\widehat{F}_c (Y) X$
so that the properties~\eqref{q11} and~\eqref{q12} are obvious
in this case. Since $\ker\ve_{ c}$ in $\h$ has codimension one,
it now suffices to prove these two properties for $X=H_c$ only.

For the element $X=H_c$, the proof of~\eqref{q11}
is based on the following commutation relations in the subalgebra of
$\U(\gl_{ m})$ generated by three elements $E_c$, $F_c$ and $H_c$.
For $r\geqslant1$, we have
\begin{align}
\label{had}
&\bigl[ E_c^{ r},H_c \bigr]
=
-2 r E_c^{ r},\\
\label{fad}
&\bigl[ E_c^{ r},F_c \bigr]
=
r (H_c-r+1) E_c^{ r-1}.
\end{align}

Let us use the symbol $ \equiv$ to indicate equalities in the algebra
$\Ab$ modulo the right ideal $\Jb $. By the definition~\eqref{q1}, for
any element $Y\in\Ar$ we have
\begin{align*}
\xi_{ c} ( H_c Y)
 ={}& H_c Y+
\sum_{r=1}^\infty
\bigl( r ! H_c^{ (r)} \bigr)^{-1} E_c^{ r}
\widehat{F}_c^{ r}( H_c Y)
\\
 ={}& H_c Y+
\sum_{r=1}^\infty
\bigl( r ! H_c^{ (r)} \bigr)^{-1} E_c^{ r}
\bigl( H_c \widehat{F}_c^{ r}( Y)+
2 r F_c \widehat{F}_c^{ r-1}( Y)\bigr)
\\
\equiv{}& H_c Y+
\sum_{r=1}^\infty
\bigl( r ! H_c^{ (r)} \bigr)^{-1}
( H_c-2 r) E_c^{ r} \widehat{F}_c^{ r}( Y)
\\
& +
\sum_{r=1}^\infty
\bigl( r ! H_c^{ (r)} \bigr)^{-1}
\cdot
2 r^2 (H_c-r+1) E_c^{ r-1} \widehat{F}_c^{ r-1}( Y)
\\
 ={}& H_c Y+
\sum_{r=1}^\infty
\bigl( r ! H_c^{ (r)} \bigr)^{-1}
( H_c-2 r) E_c^{ r} \widehat{F}_c^{ r}( Y)
\\
& +
\sum_{r=0}^\infty
\bigl( r ! H_c^{ (r)} \bigr)^{-1}
\cdot
2 (r+1) E_c^{ r} \widehat{F}_c^{ r}( Y)
\\
 ={}& ( H_c+2 ) \xi_{ c} ( Y)
 = ( H_c+\ve_c (H_c)) \xi_{ c} ( Y)
\phantom{\sum^\infty}
\end{align*}
as needed. To get the relation $ \equiv$ above,
we used the inclusion
$\Uo F_c \subset \Jb $.

Similarly, for any element $Y\in\Ar$ we have
\begin{align*}
\xi_{ c} ( YH_c )
 ={}& YH_c +
\sum_{r=1}^\infty
\bigl( r ! H_c^{ (r)} \bigr)^{-1} E_c^{ r}
\widehat{F}_c^{ r}( YH_c )
\\
 ={}& YH_c +
\sum_{r=1}^\infty
\bigl( r ! H_c^{ (r)} \bigr)^{-1} E_c^{ r}
\bigl( \widehat{F}_c^{ r}( Y) H_c +
2 r \widehat{F}_c^{ r-1}( Y) F_c \bigr)
\\
 ={}& YH_c +
\sum_{r=1}^\infty
\bigl( r ! H_c^{ (r)} \bigr)^{-1} E_c^{ r}
\bigl( \widehat{F}_c^{ r}( Y) H_c -
2 r \widehat{F}_c^{ r}( Y)+
2 r F_c \widehat{F}_c^{ r-1}( Y)\bigr)
\\
 \equiv{}& YH_c +
\sum_{r=1}^\infty
\bigl( r ! H_c^{ (r)} \bigr)^{-1} E_c^{ r}
\bigl( \widehat{F}_c^{ r}( Y) H_c -
2 r \widehat{F}_c^{ r}( Y)\bigr)
\\
& +
\sum_{r=1}^\infty
\bigl( r ! H_c^{ (r)} \bigr)^{-1}\cdot
2 r^2 (H_c-r+1) E_c^{ r-1}
\widehat{F}_c^{ r-1}( Y)
\\
 ={}& YH_c +
\sum_{r=1}^\infty
\bigl( r ! H_c^{ (r)} \bigr)^{-1} E_c^{ r}
\bigl( \widehat{F}_c^{ r}( Y) H_c -
2 r \widehat{F}_c^{ r}( Y)\bigr)
\\
& +
\sum_{r=0}^\infty
\bigl( r ! H_c^{ (r)} \bigr)^{-1}\cdot
2 (r+1) E_c^{ r}
\widehat{F}_c^{ r}( Y)
\\
 ={}& \xi_{ c} ( Y) ( H_c+2 )
 = \xi_{ c} ( Y) ( H_c+\ve_c (H_c)).
\end{align*}
Thus we also have proved~\eqref{q12} for $X=H_c$.
\epf

The property~\eqref{q11} allows us to define a~linear map
$
\bar\xi_{ c}\colon \Ab\to\Ab / \Jb
$
by setting
$
\bar\xi_{ c} (X Y)=Z \xi_{ c} ( Y) + \Jb$ for any $
X\in\Uo$ and $Y\in\Ar$,
where the element $Z\in\Uo$
is defined by the equality~${
Z(\mu)=X( \mu+\ve_c)}$ for any $
\mu\in\h^\ast$
when~$X$ and $Z$ are
regarded as rational functions on~$\h^\ast $.

The action of the group $\Sym_m$ on $\U(\h)$
extends to an action on $\Uo$ so that
$
( s X)(\mu)=X\bigl( s^{-1}(\mu)\bigr) $ for any $
s\in\Sym_m$
when the element $X\in\Uo$
is again regarded as a~rational function on~$\h^\ast$. The action
of $\Sym_m$ by automorphisms of the algebra $\Ar$
extends to an action by automorphisms of $\Ab$.
For each index~${c=1,\dots,m-1}$ let $s_c\in\Sym_m$ be
the transposition of $c$ and $c+1$. Thus $s_c=(c,c+1)$
in our previous notation.
Consider the image $s_c \bigl( \Jb\bigr)$,
this is again a~right ideal of~$\Ab$.

\bpr
\label{prop:zprop2}
We have $s_c \bigl( \Jb\bigr)\subset\ker \bar\xi_{ c}$.
\epr

\begin{proof}
Let $\n_{ c}$ be the vector subspace in $\gl_{ m}$ spanned
by the elements $E_{ab}$
where $a>b$ but the pair $(a,b)\neq(c+1,c)$. Then
$s_c \bigl( \Jb\bigr)\subset\Ab$ is the right ideal generated
by the subspace $\n_{ c}\subset\gl_{ m} $ and by
the element $E_c=E_{c,c+1} $. Here we use the embedding of
$\gl_{ m}$ into $\Ab $. Observe that
the subspace $\n_{ c}\subset\gl_{ m} $ is preserved by the
adjoint action of the elements $E_c$, $F_c$ and $H_c$ on $\gl_{ m}$.
Therefore, $\xi_{ c} (XY)\in\Jb$ for
any $X\in\n_c$ and $Y\in\Ar $, see~\eqref{q1}.
To prove Proposition~\ref{prop:zprop2}, it now remains to show that
$\xi_{ c} ( E_c Y )\in\Jb$ for any $Y\in\Ar$.
We have
\begin{align*}
\xi_{ c} ( E_c Y )
={}& E_c Y +
\sum_{r=1}^\infty
\bigl( r ! H_c^{ (r)} \bigr)^{-1} E_c^{ r}
\widehat{F}_c^{ r}( E_c Y )
\\
={}& E_c Y +
\sum_{r=1}^\infty
\bigl( r ! H_c^{ (r)} \bigr)^{-1} E_c^{ r}
\bigl( E_c \widehat{F}_c^{ r}( Y )-
r H_c \widehat{F}_c^{ r-1}( Y )\bigr)
\\
& -
\sum_{r=2}^\infty
\bigl( r ! H_c^{ (r)} \bigr)^{-1} E_c^{ r}\cdot
r (r-1) F_c \widehat{F}_c^{ r-2}( Y )
\\
 \equiv{}& E_c Y +
\sum_{r=1}^\infty
\bigl( r ! H_c^{ (r)} \bigr)^{-1}
\bigl(
E_c^{ r+1} \widehat{F}_c^{ r}( Y )-
r (H_c-2 r) E_c^{ r} \widehat{F}_c^{ r-1}( Y )\bigr)
\\
&-
\sum_{r=2}^\infty
\bigl( r ! H_c^{ (r)} \bigr)^{-1}
r^2 (r-1) (H_c-r+1) E_c^{ r-1}
\widehat{F}_c^{ r-2}( Y )
\\
={}& E_c Y +
\sum_{r=1}^\infty
\bigl( r ! H_c^{ (r)} \bigr)^{-1}
\bigl(
E_c^{ r+1} \widehat{F}_c^{ r}( Y )-
r (H_c-2 r) E_c^{ r} \widehat{F}_c^{ r-1}( Y )\bigr)
\\
& -
\sum_{r=1}^\infty
\bigl( r ! H_c^{ (r)} \bigr)^{-1}
r (r+1) E_c^{ r}
\widehat{F}_c^{ r-1}( Y )
\\
={}& E_c Y +
\sum_{r=1}^\infty
\bigl( r ! H_c^{ (r)} \bigr)^{-1}
\bigl(
E_c^{ r+1} \widehat{F}_c^{ r}( Y )-
r (H_c-r+1) E_c^{ r} \widehat{F}_c^{ r-1}( Y )\bigr).
\end{align*}
The sum of all terms in the last line is zero.
Like in the proof of Proposition~\ref{prop:zprop1}, here
we used~\eqref{had},\eqref{fad}
and indicated by the symbol $ \equiv$ the equality in
$\Ab$ modulo $\Jb $.
\epf

Proposition~\ref{prop:zprop2}
allows us to define for any $c=1,\dots,m-1$ a~linear map
\beql{xic}
\check\xi_{ c}\colon\ \Ab / \Jb\to\Ab / \Jb
\eeq
as the composition $\bar\xi_{ c} s_c$
applied to the elements of $\Ab$ taken modulo $\Jb $.
The next theorem states a~key property of the linear maps~\eqref{xic}.
For the original proof of the theorem, see~\cite[Section~6]{z:ec}.

\bth
\label{thm:zbraid}
The operators $\check\xi_{ 1},\dots,\check\xi_{ m-1}$
on $\Ab / \Jb$ satisfy the braid relations
\begin{align*}
&\check\xi_{ c} \check\xi_{ c+1} \check\xi_{ c}
 =
\check\xi_{ c+1} \check\xi_{ c} \check\xi_{ c+1}
\quad\textit{for}\
c<m-1,
\qquad\check\xi_{ c} \check\xi_{ d}
 =
\check\xi_{ d} \check\xi_{ c}
\quad\textit{for}\ c<d-1.
\end{align*}
\eth

It follows that
for any reduced decomposition $s=s_{ b} \cdots s_c$
in $\Sym_m$ the composition
$\check\xi_{ b} \dots \check\xi_{ c}$
of operators on $\Ab / \Jb$
does not depend on the choice of the decomposition.
Hence for any $s\in\Sym_m$ we can define a~linear operator
\beql{xis}
\check\xi_{ s}\colon\ \Ab / \Jb\to\Ab / \Jb
\eeq
by setting
$\check\xi_{ s}=\check\xi_{ b} \dots \check\xi_{ c}$
as above.
We call the operators $\check\xi_{ s}$ on 
$\Ab / \Jb$ the \textit{Zhelobenko operators}.

Recall that $\np$ is the nilpotent subalgebra of $\gl_{ m}$
spanned by all elements $E_{ab}$ with $a<b$.
Let~$\Jp$ be the left ideal of the algebra $\Ar$ generated by the
elements of the subalgebra $\np\subset\gl_{ m}$. Put~${\Jpb=\Uo\Jp }$.
Then $\Jpb$ is a~left ideal of the algebra $\Ab$.
Consider the image $s_c\bigl( \Jpb\bigr)$,
this is again a~left ideal of $\Ab$.
The proof of the next proposition is similar to that of
Proposition~\ref{prop:zprop2}.

\bpr
\label{prop:zprop3}
We have
$\bar\xi_{ c} \bigl( s_c\bigl(\Jpb \bigr)\bigr) \subset \Jpb+ \Jb $.
\epr

\bpf
Let $\np_{ c}$ be the vector subspace in $\gl_{ m}$ spanned
by all the elements $E_{ab}$
where $a<b$ but the pair $(a,b)\neq(c,c+1)$. Then
\smash{$s_c \bigl( \Jpb\bigr)\subset\Ab$} is the left ideal generated
by the subspace $\np_{ c}\subset\gl_{ m} $ and by
the element $F_c=E_{c+1,c}$. Here we use the embedding of
$\gl_{ m}$ into $\Ab$. Observe that
the subspace $\np_{ c}\subset\gl_{ m} $ is preserved by the
adjoint action of the element $F_c$ on $\gl_{ m}$.
Thus we have~\smash{$\xi_{ c} ( YX)\in \Jpb+ \Jb$}
for any $X\in\np_c$ and any $Y\in\Ar$,
see the definition~\eqref{q1}.

Note that
$\xi_{ c} ( YF_c)=\xi_{ c} ( Y) F_c$
for any $Y\in\Ar$, because
$\widehat{F}_c( YF_c)=\widehat{F}_c( Y) F_c$.
We will complete the proof of the proposition
by showing that here $\xi_{ c} ( Y) F_c\in\Jb$. Indeed,
\begin{align*}
\xi_{ c} ( Y) F_c
& =
\sum_{r=0}^\infty
\bigl( r ! H_c^{ (r)} \bigr)^{-1} E_c^{ r}
\widehat{F}_c^{ r}( Y) F_c
\\
& =
\sum_{r=0}^\infty
\bigl( r ! H_c^{ (r)} \bigr)^{-1} E_c^{ r} F_c
\widehat{F}_c^{ r}( Y)
 -
\sum_{r=0}^\infty
\bigl( r ! H_c^{ (r)} \bigr)^{-1} E_c^{ r}
\widehat{F}_c^{ r+1}( Y)
\\
& \equiv
\sum_{r=1}^\infty
\bigl( r ! H_c^{ (r)} \bigr)^{-1}r (H_c-r+1) E_c^{ r-1}
\widehat{F}_c^{ r}( Y)
 -
\sum_{r=0}^\infty
\bigl( r ! H_c^{ (r)} \bigr)^{-1} E_c^{ r}
\widehat{F}_c^{ r+1}( Y)
\\
& =
\sum_{r=1}^\infty
\bigl( (r-1) ! H_c^{ (r-1)} \bigr)^{-1} E_c^{ r-1}
\widehat{F}_c^{ r}( Y)
 -
\sum_{r=0}^\infty
\bigl( r ! H_c^{ (r)} \bigr)^{-1} E_c^{ r}
\widehat{F}_c^{ r+1}( Y).
\end{align*}
The sum of all terms in the last line is zero.
Here we used~\eqref{fad},
and again indicated by $ \equiv$ the equality in
$\Ab$ modulo the right ideal $\Jb $.
\epf

Proposition~\ref{prop:zprop3} implies that for any element $s\in\Sym_m$
the operator~\eqref{xis} defines a~linear~map $
\Ab / \bigl( \Jpb+ \Jb \bigr)\to\Ab / \bigl( \Jpb+ \Jb \bigr) $.
These operators on the vector space $\Ab / \bigl( \Jpb+ \Jb \bigr)$
will be employed in Section~\ref{sec:intop} below.


\section{Intertwining operators}
\label{sec:intop}

Let $\rho\in\h^\ast$ be the weight with
the sequence of labels $( 0,-1,\dots,1-m)$.
The \textit{shifted} action of any element $s\in\Sym_m$ on $\h^\ast$
is defined by mapping
\beql{saction}
\mu \mapsto s\circ\mu=s (\mu+\rho)-\rho.
\eeq
For any $\gl_{ m}$-module $V$ and any given $\la\in\h^\ast$ a~vector $v\in V$ is \textit{of weight} $\la$ if
$X v=\la (X) v$ for all $X\in\h$.
Denote by $V^\la$ the subspace in $V$ formed by all
vectors of weight $\la$.

At the end of Section~\ref{sec:funecm}, we defined an action of
the algebra $\Y(\gl_N)$ on the vector space~$\Ec_m(V)$.
This action commutes with the action of the Lie algebra $\gl_{ m}$
due to Proposition~\ref{prop:dast}.
Hence for any $\la\in\h^\ast$
we obtain an action of $\Y(\gl_N)$ on the space
$\Ec_m(V)_{ \n}^{ \la}$ of coinvariants of weight $\la$.

Now let $\mu\in\h^\ast$ be any weight such that
\begin{equation}
\label{muass}
\mu_a-\mu_b\notin\ZZ
\qquad \text{whenever} \quad a\neq b.
\end{equation}
Consider the corresponding Verma module $M_{ \mu}$ over $\gl_{ m}$.
In this section, for every 
$s\in\Sym_m$ we will show how the Zhelobenko operator~\eqref{xis}
determines an $\Y(\gl_N) $-intertwining operator
\beql{distoper}
\Ec_m( M_{ \mu})_{ \n}^{ \la} \to
\Ec_m( M_{ s \circ \mu})_{ \n}^{ s \circ \la}.
\eeq
Note that the source and target vector
spaces in~\eqref{distoper} are non-zero only if
all labels of $\la-\mu$ are non-negative integers. Then
$\la_a-\la_b\notin\ZZ$ whenever $a\neq b$.

Let $\Ir_{ \mu}$ be the left ideal of the algebra $\Ar$
generated by the elements
$
E_{ab}$ with $a<b $,
$
E_{aa}-\mu_a$ and $
\di_{ bk}$
for all indices $a$, $b$ and $k$.
Under isomorphism~\eqref{atp},
the ideal $\Ir_{ \mu}$ of the algebra $\Ar$ corresponds to the ideal of
$\U(\gl_{ m})\ot \PD \bigl(\CC^m\ot\CC^N\bigr)$
generated by the elements
\beql{latterideal}
E_{ab}\ot1
\qquad \text{with} \quad a<b,
\quad
E_{aa}\ot1-\mu_a
 \quad\text{and} \quad
1\ot\di_{ bk}
\eeq
for all possible $a$, $b$ and $k $.
Indeed, for any $a,b=1,\dots,m$
the image of $E_{ab}\in\Ar$ under~\eqref{atp}
is the sum~\eqref{eabact} which equals $E_{ab}\ot1$ plus certain elements
divisible on the right by the tensor products of the form
$1\ot\di_{ bk}$. The quotient space of
$\U(\gl_{ m})\ot \PD \bigl(\CC^m\ot\CC^N\bigr)$
with respect to the ideal generated by~\eqref{latterideal}
can be naturally identified with the vector space
$M_{ \mu}\ot\Pr \bigl( \CC^m\ot\CC^N\bigr)$.
By using~\eqref{atp}
the quotient space $\Ar / \Ir_{ \mu}$ can be then also identified with
$M_{ \mu}\ot\Pr \bigl( \CC^m\ot\CC^N\bigr)$.

Note that due to~\eqref{muass} we have
$
\mu_a-\mu_b+z\notin\ZZ $ for $a\neq b$ and $z\in\ZZ $.
By using the relations~\eqref{orel} in the algebra $\Ar$
for weight vectors $Y$
we can determine the subspace~${\Ib_{ \mu}=\Uo \Ir_{ \mu}}$
of $\Ab$.
This subspace is also a~left ideal of the algebra $\Ab $.
The quotient space~$\Ab / \Ib_{ \mu}$ can be then identified
with the tensor product
$M_{ \mu}\ot\Pr \bigl( \CC^m\ot\CC^N\bigr) $.
The quotient of $\Ab$ by the sum $\Ib_{ \mu}+\Jb$ can be then
identified with the space of $\n$-coinvariants of this tensor product,
\beql{dqci}
\Ab / \bigl( \Ib_{ \mu}+\Jb\bigr)=
\bigl( M_{ \mu}\ot\Pr \bigl( \CC^m\ot\CC^N\bigr)\bigr)_{ \n}.
\eeq

Consider the left ideal of the algebra $\Ar$ generated by all the elements
$\di_{ bk}$ where $b=1,\dots, m$ and $k=1,\dots,N$.
By the definitions~\eqref{defar} and~\eqref{q1},
the image of this ideal under the
map $\xi_{ c}$ is contained in the left ideal of $\Ab$
generated by the same elements. The latter ideal is preserved
by the action on $\Ab$ of $s_c\in\Sym_m $. Note that
by the definition~\eqref{saction} we get
$
s_c ( \mu+\ve_c)=s_c\circ\mu $.
Now~\eqref{q12} and Proposition~\ref{prop:zprop3} imply that
the Zhelobenko operator~\eqref{xic} induces a~linear map
\ben
\Ab / \bigl( \Ib_{ \mu}+\Jb\bigr)
\to
\Ab / \bigl( \Ib_{ s_c \circ \mu}+\Jb\bigr),
\een
see the very end of Section~\ref{sec:zheloper}.
By using 
\eqref{dqci}, the operator~\eqref{xic} induces a~linear map
\beql{indmap}
\bigl( M_{ \mu}\ot\Pr \bigl( \CC^m\ot\CC^N\bigr)\bigr)_{ \n}
 \to
\bigl( M_{ s_c \circ \mu}\ot\Pr \bigl( \CC^m\ot\CC^N\bigr)\bigr)_{ \n}.
\eeq

\bpr
\label{inserted}
For every index $r=1,2, \dots$
the map~\eqref{indmap} commutes with the action of the generator
\smash{$T_{ij}^{ (r)}$} of $\Y(\gl_N)$ on the source
and target vector spaces as the element
\eqref{combact}.
\epr

\bpf
Let $Y$ be the element of the algebra $\Ar$
corresponding to the element $\eqref{combact}$ of
the tensor product $\U(\gl_{ m})\ot \PD \bigl(\CC^m\ot\CC^N\bigr)$
via the isomorphism~\eqref{atp}.
The element $Y$ then belongs to the
centralizer of the subalgebra $\U(\gl_{ m})$ in $\Ar$.
So the left multiplication in $\Ab$ by $Y$
preserves the right ideal $\Jb\subset\Ab$
and commutes with the linear map
$\bar\xi_{ c}\colon \Ab\to\Ab / \Jb$,
see the definition~\eqref{q1}.
This left multiplication also commutes with the action of the
element $s_c\in\Sym_m$ on $\Ab$, because
the element $Y$ of the algebra $\Ar$ is $\Sym_m$-invariant.
\epf

The property~\eqref{q11} implies that
the restriction of the linear map~\eqref{indmap} to the subspace
of vectors of weight $\la$ is a~map
\ben
\bigl( M_{ \mu}\ot\Pr \bigl( \CC^m\ot\CC^N\bigr)\bigr)_{ \n}^{ \la}
 \to
\bigl( M_{ s_c \circ \mu}\ot\Pr \bigl( \CC^m
\ot\CC^N\bigr)\bigr)_{ \n}^{ s_c \circ \la}.
\een
Let us denote this map by $I_{ c}$.
It commutes with the action of $\Y(\gl_N) $
by Proposition~\ref{inserted}.

By choosing any reduced decomposition $s=s_c\dots s_{c^{ \prime}}$
in $\Sym_m$
and by taking the composition of operators
$I_c\dots I_{c^{ \prime}}$
we obtain an $\Y(\gl_N)$-intertwining operator
\beql{islamu}
I_s\colon\
\bigl( M_{ \mu}\ot\Pr \bigl( \CC^m\ot\CC^N\bigr)\bigr)_{ \n}^{ \la}
 \to
\bigl( M_{ s \circ \mu}\ot\Pr \bigl( \CC^m
\ot\CC^N\bigr)\bigr)_{ \n}^{ s \circ \la}.
\eeq
It does not depend on the choice of a~decomposition of
$s$ by Theorem~\ref{thm:zbraid}.
This is the operator~\eqref{distoper} which we intended to exhibit.
Here we identified the symmetric algebra
$\Sr \bigl( \CC^m\ot\CC^N\bigr)$ with the ring
$\Pr \bigl( \CC^m\ot\CC^N\bigr)$ in the same way as we did in
the beginning of Section~\ref{sec:funecm}.

From now on, we will assume that all labels of the weight $\nu=\la-\mu$
are non-negative integers.
Let
$( \nu_1,\dots,\nu_m)$ be the sequence of these labels.
Consider the vector
\beql{munuvec}
1_\mu\ot x_{11}^{ \nu_1}\cdots x_{m1}^{ \nu_m}
 \in
M_{ \mu}\ot\Pr \bigl( \CC^m\ot\CC^N\bigr)
\eeq
Notice that $x_{11}^{ \nu_1}\cdots x_{m1}^{ \nu_m}$
is a~\textit{highest vector} with respect to the
action of the Lie algebra $\gl_N$ on~${\Pr \bigl( \CC^m\ot\CC^N\bigr)}$.
That is, every element $E_{ij}\in\gl_N$ with $i<j$
annihilates this vector.
Relative to the action of the Lie algebra $\gl_{ m}$,
this vector is of weight $\nu $. Hence
the vector~\eqref{munuvec} is of weight $\mu+\nu=\la$
relative to $\gl_{ m}$.
 Let $v_{ \mu}^{ \la}$ be the image of the vector~\eqref{munuvec} in
\smash{$\bigl( M_{ \mu}\ot\Pr \bigl( \CC^m\ot\CC^N\bigr)\bigr)_{ \n}^{ \la}$}.

\bpr
\label{prop:isis}
Under the condition~\eqref{muass},
the vector \smash{$I_s\bigl( v_{ \mu}^{ \la} \bigr)$} equals
\smash{$ v_{ s \circ \mu}^{ s \circ \la}$} multiplied by
\beql{isim}
\prod\limits_{\substack{1\leqslant a<b\leqslant m \\ s(a)>s(b)}}
\ \prod_{l=1}^{\nu_b}\hspace{16pt}
\frac{ \mu_a-\mu_b-a+b-l}{ \la_a-\la_b-a+b+l}.
\eeq
\epr

\begin{proof}
It suffices to prove the proposition for $s=s_c$ with $c=1,\dots, m-1$.
Moreover, it then suffices to consider only the case when $m=2$ and hence
$c=1 $. Suppose this is the case.
Then under the identification~\eqref{dqci} the vector
$
v_{ \mu}^{ \la}
 \in
\bigl( M_{ \mu}\ot\Pr \bigl( \CC^{ 2}\ot\CC^N\bigr)\bigr)_{ \n}
$
gets identified with the image in the quotient vector space
$\Ab / \bigl( \Ib_{ \mu}+\Jb\bigr)$ of the element
$
x_{11}^{ \nu_1} x_{21}^{ \nu_2}
 \in \Ar\subset\Ab $.
By applying the transposition $s_1\in\Sym_2$ to this element, we obtain
$
x_{11}^{ \nu_2} x_{21}^{ \nu_1} \in \Ar.
$
By applying the operator $\xi_{1}$ to the latter element, we obtain
the sum of elements of $\Ab$,
\beql{sumel}
\sum_{r=0}^\infty
\bigl( r ! H_1^{ (r)} \bigr)^{-1} E_1^{ r}
\widehat{F}_1^{ r} \bigl( x_{11}^{ \nu_2} x_{21}^{ \nu_1}\bigr).
\eeq

In particular, here by the definition of the algebra $\Ar$ we have
\ben
\widehat{F}_1\bigl( x_{11}^{ \nu_2} x_{21}^{ \nu_1}\bigr)=
\big[ F_1, x_{11}^{ \nu_2} x_{21}^{ \nu_1} \big]=
\sum_{k=1}^N
\big[ x_{2k} \di_{ 1k}, x_{11}^{ \nu_2} x_{21}^{ \nu_1} \big]
=\nu_2 x_{11}^{ \nu_2-1} x_{21}^{ \nu_1+1}.
\een
Thus the sum~\eqref{sumel} equals
\beql{sumell}
\sum_{r=0}^{\nu_2}
\bigl( r ! H_1^{ (r)} \bigr)^{-1} E_1^{ r}
 \cdot
\prod_{l=1}^r ( \nu_2-l+1 )
 \cdot
x_{11}^{ \nu_2-r} x_{21}^{ \nu_1+r}.
\eeq

Since the element $E_1\in\Ar$
is a~generator of the left ideal $\Ir_{ s_1 \circ \mu}$,
the image of the sum~\eqref{sumell} in the quotient vector space
$\Ab / \bigl( \Ib_{ s_1 \circ \mu}+\Jb\bigr)$
coincides with the image of
\beql{sume}
\sum_{r=0}^{\nu_2}
\bigl( r ! H_1^{ (r)} \bigr)^{-1}
 \cdot
\prod_{l=1}^r ( \nu_2-l+1 )
 \cdot
\widehat{E}_1^{ r}
\bigl( x_{11}^{ \nu_2-r} x_{21}^{ \nu_1+r}\bigr).
\eeq
Here $\widehat{E}_1$ is the operator
of adjoint action on $\PD \bigl(\CC^{ 2}\ot\CC^N\bigr) $
corresponding to the element $E_1\in\Ar$.
By~\eqref{defar}, it coincides with the
operator of adjoint action of
\ben
\ga (E_1) = \sum_{k=1}^N
x_{1k} \di_{ 2k}.
\een
Therefore, the sum~\eqref{sume} of elements of the algebra $\Ab$ equals
\beql{sumelll}
\sum_{r=0}^{\nu_2}
\bigl( r ! H_1^{ (r)} \bigr)^{-1}
 \cdot
\prod_{l=1}^r ( \nu_1+l ) ( \nu_2-l+1 )
 \cdot
x_{11}^{ \nu_2} x_{21}^{ \nu_1}.
\eeq

In the sum~\eqref{sumelll}, the symbol $H_1^{ (r)}$
stands for the product in the algebra $\Ar $,
\ben
\prod_{l=1}^r
( H_1-l+1 )
 =
\prod_{l=1}^r
( E_{11}-E_{22}-l+1 ).
\een
The operator of adjoint action on $\PD \bigl(\CC^{ 2}\ot\CC^N\bigr)$
corresponding to the element $H_1\in\Ar$
coincides with the operator of adjoint action of the element
\ben
\ga (H_1) = \sum_{k=1}^N
( x_{1k} \di_{ 1k}-x_{2k} \di_{ 2k}).
\een
The latter operator acts on $x_{11}^{ \nu_2} x_{21}^{ \nu_1}$
as multiplication by $ \nu_2-\nu_1 $.
Since the elements
$E_{11}-\mu_2+1$ and~${E_{22}-\mu_1-1}$
are also generators of the left ideal
$\Ir_{ s_1 \circ \mu}$,
the image of the sum~\eqref{sumelll} in~${\Ab / \bigl( \Ib_{ s_1 \circ \mu}+\Jb\bigr)}$
coincides with the image of the sum
\ben
\sum_{r=0}^{\nu_2}
 \prod_{l=1}^r
\frac
{( \nu_1+l ) ( \nu_2-l+1 )}
{ l ( \mu_2-\mu_1+\nu_2-\nu_1-l-1 )}
 \cdot
x_{11}^{ \nu_2} x_{21}^{ \nu_1}.
\een
The latter image in the quotient space
$\Ab / \bigl( \Ib_{ s_1 \circ \mu}+\Jb\bigr)$
is identified with the vector
\ben
v_{ s_1 \circ \mu}^{ s_1 \circ \la}
 \in
\bigl( M_{ s_1 \circ \mu}\ot
\Pr \bigl( \CC^{ 2}\ot\CC^N\bigr)\bigr)_{ \n}
\een
multiplied by the sum
\ben
\sum_{r=0}^{\nu_2}
 \prod_{l=1}^r
\frac
{( \nu_1+l ) ( \nu_2-l+1 )}
{ l ( \mu_2-\mu_1+\nu_2-\nu_1-l-1 )}
 =
\prod_{l=1}^{\nu_2}
\frac{ \mu_1-\mu_2-l+1}{ \la_1-\la_2+l+1}.
\een

Let us prove the last equality. Recall that
$
\mu_1-\mu_2+\nu_1-\nu_2=\la_1-\la_2 $.
Denote $ \nu_1=z $, $ \nu_2=n$ and $ \la_1-\la_2=t$.
Then the equality we have to prove takes the form
\beql{eqtwo}
\sum_{r=0}^{n}
 \prod_{l=1}^r
\frac
{( z+l ) ( n-l+1 )}
{ l (- t-l-1 )}
 =
\prod_{l=1}^{n}
\frac{t-z+n-l+1}{t+l+1}.
\eeq
Regard both sides of~\eqref{eqtwo} as polynomials in $z$ of degree $n$
with coefficients from the field $\CC(t)$.
Let $f_{n t}(z)$ be any such a~polynomial satisfying the following
recursive conditions:
\begin{align*}
\label{ccc}
&f_{ 0 t}(z)=1,
\qquad
f_{n t}(-1)=1,
\\
&f_{n t}( z-1 )-f_{n t}(z)=
n ( t+2 )^{-1} f_{n-1, t+1}(z)
\qquad\textrm{for} \quad n\geqslant1.
\end{align*}
These conditions uniquely determine the polynomial $f_{n t}(z)$.
One can easily see that both~sides of~\eqref{eqtwo} satisfy these conditions.
This observation proves~\eqref{eqtwo}.
\epf

\bre
\label{rem:uniter}
The $\Y(\gl_N) $-intertwining operator
\eqref{islamu} was defined only if the weight $\mu$ obeys the conditions~\eqref{muass}.
We also assumed that all labels of the weight
$\nu=\la-\mu$ are non-negative integers.
Recall that the sequence of labels $( \rho_1,\dots,\rho_m)$
of the weight $\rho$ is $( 0,\dots,1-m )$.
For any~${w\in\CC}$ and $n=0,1,2, \dots$,
let $\Sr_w^{ n} \bigl(\CC^N\bigr)$ be
the $\Y(\gl_N)$-module obtained from the standard action
of $\U(\gl_N)$ on $\Sr^{ n}\bigl(\CC^N\bigr) $ by pulling back through
the homomorphism~\eqref{eval}, and then back
through the automorphism~\eqref{shift} of $\Y(\gl_N)$, where $t=- w$.
Using Corollary~\ref{cor:bimequiv} and the observations made
at the end of Section~\ref{sec:parind},
we can replace the source and the target $\Y(\gl_N) $-modules in~\eqref{distoper} by equivalent modules. Since $\la=\mu+\nu$,
we then get an intertwining operator
\beql{ssnn}
\Sr_{ \mu_1+\rho_1}^{ \nu_1}\bigl(\CC^N\bigr)
\ot\cdots\ot
\Sr_{ \mu_m+\rho_m}^{ \nu_m}\bigl(\CC^N\bigr)
 \to
\Sr_{ \widetilde\mu_1+\widetilde\rho_1}^{ \widetilde\nu_1}\bigl(\CC^N\bigr)
\ot\cdots\ot
\Sr_{ \widetilde\mu_m+\widetilde\rho_m}^{ \widetilde\nu_m}\bigl(\CC^N\bigr)
\eeq
where we write
\ben
\widetilde\mu_a=\mu_{s^{-1}(a)},
\qquad
\widetilde\nu_a=\nu_{s^{-1}(a)},
\qquad
\widetilde\rho_a=\rho_{s^{-1}(a)}
\een
for $a=1,\dots,m$. It is well known that
under the condition~\eqref{muass} on the sequence $( \mu_1,\dots,\mu_m)$
both tensor products in~\eqref{ssnn} are irreducible $\Y(\gl_N) $-modules
equivalent to each other, see, for instance,~\cite[Theorem 3.4]{nt:imrn}.
Hence the intertwining operator~\eqref{ssnn} is unique up to a~multiplier from
$\CC$. For the intertwining operator corresponding to~\eqref{islamu} this multiplier is determined by Proposition~\ref{prop:isis}.
Yet another expression for the intertwining operator
\eqref{islamu} can be obtained by employing a~method from~\cite{c:fa}
called the {\it fusion procedure},
see, for instance,~\cite[Section 2]{nt:imrn}.
\ere

\bre
The product~\eqref{isim} in Proposition~\ref{prop:isis}
does not depend on the choice of reduced decomposition
$s=s_{ b} \dots s_c$ in $\Sym_m$.
Hence the uniqueness of the intertwining operator~\eqref{ssnn}
provides another proof of the independence of the composition
$I_b \cdots I_c$ on the choice of a~reduced
decomposition of $s$ in $\Sym_m$,
not involving Theorem~\ref{thm:zbraid}.
\ere

\section{Olshanski homomorphism}\label{sec:ohom}

Let $K$ be a~positive integer.
The decomposition $\CC^{ N+K}=\CC^N\op \CC^K$
defines an embedding
of the direct sum $\gl_N\op \gl_K$ of Lie algebras into $\gl_{ N+K}$.
As a~subalgebra of $\gl_{ N+K}$,
the direct summand~$\gl_N$ is spanned by the elements
$E_{ij}\in\gl_{ N+K}$, where
$i,j=1,\dots,N$. The direct summand $\gl_K$ is spanned by
the elements $E_{ij}$, where $i,j=N+1,\dots,N+K $.
Denote by $\Cr_K$ the centralizer in~${\U(\gl_{ N+K})}$ of the subalgebra $\gl_K\subset\gl_{ N+K}$.
In this section, we will link
the homomorphism~\eqref{lastrem} defined in
Corollary~\ref{cor:ytenprod} to a~homomorphism $\Y(\gl_N)\to\Cr_K$ defined by Olshanski.

Consider the Yangian $\Y(\gl_{ N+K})$.
By mapping the generators \smash{$T_{ij}^{ (r)}$} of
$\Y(\gl_N)$ to the elements of $\Y(\gl_{ N+K})$
denoted by the same symbols, we define a~natural embedding of associative algebras~${\Y(\gl_N)\to\Y(\gl_{ N+K})}$.
We will denote it $\io_K$. Its injectivity
follows from the injectivity of the homomorphism
$\U(\gl_N[ t ])\to\grpr \Y(\gl_N)$ defined by
\eqref{asshom}, see, for instance,~\cite[Section~1.4]{m:ams}.
Note that $\io_K$ is not a~Hopf algebra homomorphism.
We also have a~surjective homomorphism
\ben
\pi_{ N+K}\colon\ \Y(\gl_{ N+K})\to\U(\gl_{ N+K}),
\een
see the definition~\eqref{eval}. The composition
$\pi_{ N+K} \io_K$ coincides with the homomorphism $\pi_N$.
Here we regard $\U(\gl_N)$ as a~subalgebra of $\U(\gl_{ N+K})$
by using the above embedding of $\gl_N$ to $\gl_{ N+K}$.

Further, consider the involutive automorphism $\om_{ N+K}$
of the algebra $\Y(\gl_{ N+K})$, see~\eqref{1.51}.
The image of the composition of homomorphisms
\ben
\pi_{ N+K} \om_{ N+K} \io_K\colon\
\Y(\gl_N)\to\U(\gl_{ N+K})
\een
belongs to subalgebra $\Cr_K\subset\U(\gl_{ N+K})$.
Moreover, this image along with the centre of 
$\U(\gl_{ N+K})$ generates the subalgebra $\Cr_K$.
For the proofs of these two assertions, see~\cite[Section~2.1]{o:asm}.
The \textit{Olshanski homomorphism} $\Y(\gl_N)\to\Cr_K$
is the composition
\beql{al}
\al_K=\pi_{ N+K} \om_{ N+K} \io_K \tau_{ -K}.
\eeq

Set $\Cr_0=\U(\gl_N)$ and $\al_{ 0}=\pi_N$.
The family of homomorphisms $\al_{ 0}$, $\al_1$, $\al_2$, $\dots$ has a~property of {\it stability}.
Let $\Ir$ be the left ideal of the algebra
$\U(\gl_{ N+K})$
generated by the elements $E_{ i, N+K}$, where $i=1,\dots,N+K $.
Let $\Dr$ be the centralizer in $\U(\gl_{ N+K})$ of the element
$E_{ N+K, N+K}$. Then the intersection $\Ir\cap\Dr$
is a~two-sided ideal of $\Dr$. Furthermore,
\beql{aldec}
\Dr=\U(\gl_{ N+K-1})\op( \Ir\cap\Dr).
\eeq
For the proofs of the last two assertions, see again~\cite[Section 2.1]{o:asm}.
As $\Ir\cap\Dr$
is a~two-sided ideal of $\Dr $, the projection
to the first direct summand in~\eqref{aldec} is a~homomorphism.
It is equivariant relative to the adjoint action of
$\gl_{ N+K-1}$ because this action preserves both summands in~\eqref{aldec}.
Hence the restriction of this homomorphism to the subalgebra $\Cr_K\subset\Dr$
takes values in $\Cr_{ K-1}$. Let $\up_K\colon \Cr_K\to\Cr_{ K-1}$ be this restriction. It has been proved in~\cite[Section 2.1]{o:asm} that for any $K$%
\beql{alst}
\up_K \al_K=\al_{ K-1}.
\eeq

Let us describe the homomorphism $\al_K$ more explicitly.
For any $i,j=1,\dots,N+K$, regard~$E_{ij}$ as an element of the associative algebra $\U(\gl_{ N+K})$.
Consider the $(N+K)\times(N+K)$ matrix whose
$ij $-entry is $\de_{ij}-E_{ij} u^{-1}$.
Consider the inverse of this matrix as a~formal power
series in~$u^{-1}$ with matrix coefficients.
Denote by $E_{ij}(u)$ the $ij$-entry of the inverse matrix, so that
\ben
E_{ij}(u)=
\de_{ij}+E_{ij} u^{-1}+
\sum_{r=1}^\infty
\sum_{k_1,\dots,k_r=1}^{N+K}
E_{ik_1} E_{k_1k_2}\cdots E_{k_{r-1}k_r} E_{ k_rj}
u^{ -r-1}.
\een
Then by the definition~\eqref{al}
$
\al_K\colon T_{ij}(u)\mapsto E_{ij}( u+K )$ for $ i,j=1,\dots,N $.
Here each of the formal power series in $(u+K )^{-1}$
should be re-expanded in $u^{-1}$.

In the present article, we will employ a~homomorphism $\Y(\gl_N)\to\Cr_K$
\beql{bed}
\be_K=\al_K \om_N=
\pi_{ N+K} \om_{ N+K} \io_K \om_N \tau_K.
\eeq
The last equality in~\eqref{bed} follows from the definition~\eqref{al}
and from the relation
$
\tau_{ -K} \om_N=\om_N \tau_K $,
see the definitions~\eqref{shift} and~\eqref{1.51}.
The reason for using the homomorphism $\be_K$ rather than
$\al_K$ will become clear when we state Proposition~\ref{arol}.
Using the definitions of $\be_K$ and~$\be_{ K-1}$ only,
the equality~\eqref{alst} can be restated as
$
\up_K \be_K=\be_{ K-1} $.

Now consider the Lie algebra $\gl_{ m}$ and its Cartan subalgebra $\h$.
Let $\mu\in\h^\ast$ be a~weight such that its labels are non-negative
integers satisfying the inequalities $\mu_1\geqslant\dots\geqslant\mu_m$.
Let $V_\mu$ be the irreducible $\gl_{ m} $-module of
highest weight $\mu$. Then for $n=\mu_1+\dots+\mu_m$ we have
\ben
\Hom_{\gl_{ m}}\bigl( V_\mu,(\CC^m)^{\ot n} \bigr)\neq\{0\}.
\een
By setting $\mu_{m+1}=\mu_{m+2}=\dots=0$, we define a~partition
$( \mu_1,\mu_2, \dots )$ of $n$.
When there is no confusion
with a~weight of $\gl_{ m}$, this partition will be denoted by $\mu$ too.
Let $\mup=(\mup_{ 1},\mup_{ 2},\dots )$ be
the partition \textit{conjugate} to $\mu $.
By definition, the part
$\mup_{ b}$ equals the number of indices $a\geqslant1$ such that
$\mu_a\geqslant b$. In particular, $\ell(\mu)=\mup_{ 1}$
is the \textit{length} of the partition $\mu $.
Note that $\ell(\mu)\leqslant m$.

Let $\la$ and $\mu$ be two partitions such that
\beql{lcon}
\ell(\la)\leqslant m,N+K
\qquad\textrm{and}\qquad
\ell(\mu)\leqslant m,K.
\end{equation}
Denote by $L_\la$ and $L_\mu$
the corresponding irreducible modules
over the Lie algebras $\gl_{ N+K}$ and~$\gl_K$.
We use this notation to distinguish from the irreducible modules
$V_{ \la}$ and $V_{ \mu}$ over $\gl_{ m}$.

By using the action of the Lie algebra $\gl_K$ on $L_\la$ via its
embedding into $\gl_{ N+K}$
as the second direct summand of the subalgebra
$\gl_N\op\gl_K\subset\gl_{ N+K}$, consider the vector space
\beql{hll}
\Hom_{\gl_K}( L_\mu,L_\la).
\eeq
The subalgebra $\Cr_K\subset\U(\gl_{ N+K})$ acts on this vector
space via the action of $\U(\gl_{ N+K})$ on $L_\la$.
Moreover, this action of $\Cr_K$ on~\eqref{hll} is either irreducible or zero
\cite[Theorem~9.1.12]{dix}. Hence the following identifications
of $\Cr_K $-modules are unique up to rescaling of the
vector spaces:
\begin{align}
\notag
\Hom_{\gl_K}( L_\mu,L_\la)
&=\Hom_{\gl_K}\bigl( L_\mu,
\Hom_{\gl_{ m}}\bigl( V_\la,\Sr \bigl( \CC^m\ot\CC^{ N+K} \bigr)\bigr)\bigr)
\\
\notag
&=
\Hom_{\gl_K}\bigl( L_\mu,
\Hom_{\gl_{ m}}\bigl( V_\la,
\Sr \bigl( \CC^m\ot\CC^K \bigr)\ot\Sr \bigl( \CC^m\ot\CC^N \bigr)\bigr)\bigr)
\\
&=
\label{hlls}
\Hom_{\gl_{ m}}\bigl( V_\la,V_\mu \ot\Sr \bigl( \CC^m\ot\CC^N \bigr) \bigr).
\end{align}
Here we use classical identifications~\cite[Section 2.1]{h:pit}
of modules over $\gl_{N+K}$ and $\gl_{ m}$ respectively,
\ben
L_\la=
\Hom_{\gl_{ m}}\bigl( V_\la,
\Sr \bigl( \CC^m\ot\CC^{ N+K} \bigr)\bigr)
\qquad\textrm{and}\qquad
\Hom_{\gl_K}\bigl( L_\mu,\Sr \bigl( \CC^m\ot\CC^K \bigr)\bigr)=V_\mu.
\een
We also use the tensor factorisation coming from the decomposition
$\CC^{ N+K}=\CC^N\op \CC^K$,
\beql{smnl}
\Sr \bigl( \CC^m\ot\CC^{ N+K} \bigr)=
\Sr \bigl( \CC^m\ot\CC^K \bigr)\ot
\Sr \bigl( \CC^m\ot\CC^N \bigr).
\eeq

By pulling back through the homomorphism $\be_K\colon \Y(\gl_N)\to\Cr_K$,
the vector space~\eqref{hll} becomes a~module over the Yangian
$\Y(\gl_N)$. On the other hand, the last target vector space
\ben
V_\mu \ot\Sr \bigl( \CC^m\ot\CC^N \bigr)
\een
in~\eqref{hlls}
coincides with the vector space of the bimodule $\Ec_m(V_\mu)$ over
$\gl_{ m}$ and $\Y(\gl_N)$, see the beginning of Section~\ref{sec:funecm}.
Using this bimodule structure along with
the identifications~\eqref{hlls}, the vector space~\eqref{hll} becomes
yet another module over the Yangian $\Y(\gl_N)$.
The next proposition states that these two $\Y(\gl_N)$-modules are the same.
It also
makes~\cite[Remark 12]{a} more precise.

\bpr
\label{arol}
The action of $\Y(\gl_N)$ on the vector space~\eqref{hll}
via the homomorphism $\be_K$ coincides with the action obtained from
the bimodule $\Ec_m(V_\mu)$ via the identifications~\eqref{hlls}.
\epr

\bpf
We will give a~direct proof.
An alternative proof can be given by using~\cite[Lemma~4.2]{bk}.
Consider the action of the subalgebra $\Cr_K\subset\U(\gl_{ N+K})$
on $\Sr \bigl( \CC^m\ot\CC^{ N+K} \bigr) $.
The Yangian $\Y(\gl_N)$ acts on this vector space via the homomorphism
$\be_K\colon \Y(\gl_N)\to\Cr_K$. Let us identify this vector space with
$\Pr \bigl( \CC^m\ot\CC^{ N+K} \bigr)$
so that the standard basis vectors of $\CC^m\ot\CC^{ N+K}$
are identified with the coordinate functions
$x_{ai}$
where
$a=1,\dots,m$
and
$i=1,\dots,N+K $.
Using the factorisation
\beql{pmnl}
\Pr \bigl( \CC^m\ot\CC^{ N+K} \bigr)=
\Pr \bigl( \CC^m\ot\CC^K \bigr)\ot
\Pr \bigl( \CC^m\ot\CC^N \bigr)
\eeq
equivalent to~\eqref{smnl}, we will prove
for $r=1,2, \dots$ and $i,j=1,\dots,N$ that the generator
\smash{$T_{ij}^{ (r)}$} of~$\Y(\gl_N)$ acts on the vector space~\eqref{pmnl}
as the element~\eqref{combact} of 
$\U(\gl_{ m})\ot\PD \bigl(\CC^{ m}\ot\CC^N\bigr)$. Hence
Proposition~\ref{arol} will follow from Proposition~\ref{prop:dast}.

For $i,j=1,\dots,N+K$,
the element $E_{ij}\in\U(\gl_{ N+K})$ acts on
$\Pr \bigl( \CC^{ m}\ot\CC^{ N+K} \bigr)$ as the 
operator~\smash{$
\sum_{c=1}^m
x_{ci} \di_{ cj} $}.
Consider the $(N+K)\times(N+K)$ matrix whose $ij$-entry is
\ben
\de_{ij}+(u-K)^{-1}
\sum_{c=1}^m
x_{ci} \di_{ cj}.
\een
Write this matrix and its inverse as in~\eqref{blockmat}.
But this time the blocks $A$, $B$, $C$, $D$ and $\At$, $\Bt$,~$\Ct$,~$\Dt$ are
matrices of sizes $N\times N$, $N\times K$, $K\times N$, $K\times K$, respectively. The action of 
$\Y(\gl_N)$ on the vector space
$\Pr \bigl( \CC^m\ot\CC^{ N+K} \bigr)$ via the homomorphism
$\be_K\colon \Y(\gl_N)\to\Cr_K$ is described by mapping
the series $T_{ij}(u)$ with $i,j=1,\dots,N$ to the
$ij $-entry of the matrix \smash{$\At^{ -1} $}, see the definition~\eqref{bed}.

Consider the $(N+K)\times m$ matrix whose $ic $-entry is
the operator of multiplication by $x_{ci}$ in~${\Pr \bigl( \CC^m\ot\CC^{ N+K} \bigr)}$. Also consider
the $m\times(N+K)$ matrix whose $cj $-entry is
the operator $\di_{cj}$ on~$\smash{\Pr \bigl( \CC^m\ot\CC^{ N+K} \bigr)}$.
Write these two matrices as
\smash{$\bigl[
\begin{smallmatrix}
 G
\\
 H
\end{smallmatrix}\bigr]
$} and \smash{$
\bigl[
 \Gt \Ht\bigr]$},
where $G$, $H$, \smash{$\Gt$}, \smash{$\Ht$} are matrices of sizes
$N\times m$, $K\times m$, $m\times N$ and $m\times K$, respectively.
Then
\ben
\begin{bmatrix}
 A&B
\\
 C&D
\end{bmatrix}
=
1+(u-K)^{-1}
\begin{bmatrix}
 G
\\
 H
\end{bmatrix}
\begin{bmatrix}
 \Gt \Ht
\end{bmatrix}
=
1+(u-K)^{-1}
\begin{bmatrix} G \Gt&G \Ht
\\
 H \Gt&H \Ht
\end{bmatrix},
\een
where $1$ stands for the $(N+K)\times(N+K)$ identity matrix.
By using the formula~\eqref{blockinverse}, we get
\begin{align}
\notag
\At^{ -1}
&=A-B D^{-1} C
=1+( u-K )^{-1} G \Gt-
( u-K )^{-2} G \Ht \bigl( 1+(u-K)^{-1} H \Ht \bigr)^{-1} H \Gt
\\
\label{pulq}
&=1+G \bigl( u-K+\Ht H \bigr)^{-1} \Gt,
\end{align}
where $1$ stands for the $N\times N$ identity matrix.

Consider the $m\times m$ matrix $u-K+\Ht H$ appearing
in the line~\eqref{pulq}. Its $ab $-entry is
\beql{11.11}
\de_{ab} (u-K)+\sum_{k=1}^K
\di_{ a,N+k} x_{ b,N+k}
 =
\de_{ab} u+\sum_{k=1}^K
x_{ b,N+k} \di_{ a,N+k}.
\eeq
Here the sum over $k=1,\dots,K$ corresponds
to the action of the element $E_{ ba}\in\U(\gl_{ m})$
on the first tensor factor in the decomposition~\eqref{pmnl}.

Denote by $Z_{ab}(u)$ the $ab$-entry of the matrix inverse to
$u-K+\Ht H$. Then for $i,j=1,\dots, N$, the $ij$-entry of the
$N\times N$ matrix sum in the line~\eqref{pulq} can be written as
\ben
\de_{ij} +\sum_{a,b=1}^m x_{ai} Z_{ab}(u) \di_{ bj}
 =
\de_{ij} +\sum_{a,b=1}^m Z_{ab}(u) x_{ai} \di_{ bj}.
\een
But this $N\times N$ matrix sum is also equal to $\At^{ -1} $.
By using~\eqref{11.11} and the observation made
at the end of Section~\ref{sec:funecm}, we now complete the proof
of the proposition.
\epf

\bre
The homomorphism $\U(\gl_{ m})\to\PD \bigl(\CC^m\ot\CC^K \bigr)$
defining the action of $\gl_{ m}$
on the tensor factor $\Pr \bigl( \CC^m\ot\CC^K \bigr)$ in~\eqref{pmnl}
is injective if $K\geqslant m$,
see, for instance,~\cite[Section~2.1]{h:pit}.
Our proof of Proposition~\ref{arol} thus also implies
Corollary~\ref{cor:ytenprod}, independently of Proposition~\ref{prop:dast}.
\ere

Observe that our proof of Proposition~\ref{arol} remains
valid if we set $K=0$. In that case, we assume that $\gl_K=\{0\}$.
Now for any given partitions $\la$ and $\mu$ consider all
integers~$K$ satisfying~\eqref{lcon}. Then consider the corresponding $\Y(\gl_N)$-modules~\eqref{hll}
where the integers~$K$ may vary. By choosing a~positive integer
$m$ such that $\ell(\la),\ell(\mu)\leqslant m$,
we derive from Proposition~\ref{arol} the following known fact
\cite[Theorem~1.6]{n:sel}.

\bco
For all integers $K$ satisfying \eqref{lcon}, the $\Y(\gl_N)$-modules~\eqref{hll} are equivalent.
\eco

Now fix any partitions $\la$ and $\mu$ with
$\ell(\la),\ell(\mu)\leqslant m$. Choose any integer $K$ large
enough to satisfy the conditions~\eqref{lcon}. Then
the algebra $\Cr_K$ acts on the vector
space~\eqref{hlls} irreducibly unless this vector space is zero,
while the central elements of the algebra
$\U(\gl_{ N+K})$ act on~\eqref{hlls} via multiplication by scalars.
So Proposition~\ref{arol} implies another known fact
\cite[Theorem 10]{a}.

\bco
The action of the algebra $\Y(\gl_N)$ on the vector space~\eqref{hlls}
inherited from the bimodule $\Ec_m(V_{\mu})$ is irreducible or zero
for any partitions $\la$ and $\mu$ with $\ell(\la),\ell(\mu)\leqslant m$.
\eco

\bre
It is well known that the vector space~\eqref{hll}
is not zero if and only if
\begin{gather}
\la_a\geqslant\mu_a
\qquad\textrm{and}\qquad
\lap_{ b}-\mup_{ b}\leqslant N
\qquad
\textrm{for all}\
a=1,\dots,m
\ \textrm{and}\
b=1,2,\dots.\label{llcon}
\end{gather}
See~\cite[Section 66]{z:ams} for instance.
By choosing any integer $K$ obeying the conditions
\eqref{lcon}, and then identifying the two vector spaces~\eqref{hll}
and~\eqref{hlls}, we also prove that the vector space~\eqref{hlls}
is not zero if and only if the inequalities~\eqref{llcon} hold.
\ere

\section{Bibliographical notes}
\label{sec:bibnot}

The purpose of the present article is to provide basic 
facts related to the functors~\eqref{cherfun} and~\eqref{drinfun}
with detailed proofs included. We do not aim to review all
relevant results. Some foundational works
are already mentioned in Section~\ref{sec:intro}.
Let us now mention more, referring to other sections.

{\bf Section~\ref{sec:daha}.}
An explicit description of the affine Hecke algebra corresponding to the group
$\operatorname{GL}_{ n}$ over a~$p $-adic field via generators and relations was
found by Bernstein and Zelevinsky.
It was used by Rogawski~\cite{r:im}
to study irreducible finite-dimensional modules over that Hecke algebra,
and by Drinfeld~\cite{d:fa} to introduce the algebra $\He_n$.
The pairwise commuting elements~\eqref{murel} of the symmetric
group ring $\CC \Sym_n$ were independently discovered by
Jucys~\cite{j:sp} and Murphy~\cite{m:nc}.
The definition of elements~\eqref{driel} belongs to Drinfeld~\cite{d:fa}.
Generalisations of $\He_n$
for root systems other than that of $\operatorname{GL}_{ n}$ were given
by Lusztig~\cite{l:jams} who called them
{\it graded affine Hecke algebras}.

{\bf Section~\ref{sec:chefun}.}
Proposition~\ref{prop:ast} belongs to Cherednik~\cite{c:msj}.
The functor~\eqref{cherfun} is a~particular case of a~general construction
due to Zelevinsky~\cite{z}. Restriction of the functor
\eqref{cherfun} to the 
category~$\mathcal{O}$ of $\gl_{ m} $-modules was used by
Arakawa and Suzuki~\cite{as:jal} and by Suzuki~\cite{s:ejrt,s:aspm}
for algebraic proofs of Zelevinsky's conjecture~\cite{z:fa}
on multiplicities of composition factors in
the standard modules of the algebra
$\He_n$ and of Rogawski's conjecture~\cite{r:im}
on Jantzen filtration on these modules.
The first conjecture was initially proved
by Ginzburg~\cite{g:smd} by
using geometric methods. An analogue of the functor
\eqref{cherfun} for the affine
Lie algebra $\widehat{\mathfrak{sl}}_{ m}$
instead of $\gl_{ m}$ was defined by Arakawa, Suzuki and
Tsuchiya~\cite{ast:pm} and studied by Suzuki~\cite{s:cras} and by
Khoroshkin and Nazarov~\cite{kn,kn:aspm}.
There $\He_n$ is replaced by the
{\it degenerate double affine Hecke algebra} of $\mathfrak{gl}_{ n}$
defined by Cherednik~\cite{c:imrn,c:msj,c:cup}.

{\bf Section~\ref{sec:yang}.}
The Yangian $\Y(\gl_N)$ has several equivalent definitions.
We use the definition that appeared first, see the survey by
Kulish and Sklyanin~\cite{ks:qs}. The algebraic properties
of $\Y(\gl_N)$ were studied by Molev, Nazarov and Olshanski~\cite{mno}. That work also treats the twisted Yangians
corresponding to the orthogonal and symplectic Lie algebras
$\so_N$ and $\sp_N$.
These were defined by Olshanski~\cite{o:ty} with assistance
from Nazarov, see~\cite[pp.~273--274]{mo}.
Further details on the algebraic
properties of the Yangian $\Y(\gl_N)$ and its twisted analogues
were given by Molev~\cite{m:ams}.
Irreducible finite-dimensional modules over
$\Y(\gl_N)$ were classified by Drinfeld~\cite{d:nr} by
using the works of Tarasov~\cite{t1,t2}. In the latter works only
the case of $N=2$ was considered.
Irreducible finite-dimensional modules over the twisted Yangians
were classified by Molev~\cite{m:jmp,m:ams}.

{\bf Section~\ref{sec:drinfun}.}
Lemma~\ref{lem:bghp} is due to
Bernard, Gaudin, Haldane and Pasquier~\cite{bghp:ybe}.
An antisymmetric version of the functor~\eqref{drinfun}
was studied by Arakawa~\cite{a} and
Khoroshkin and Nazarov~\cite{kn:mmj}.
In that version, the invariants of the
group $\Sym_n$ in~\eqref{drinfun}
are replaced by the skew invariants.
The analogue of
\eqref{drinfun} for the
Yangian of the general linear Lie superalgebra $\gl_{M|N}$
was studied by Lu and Mukhin~\cite{lm:imrn}.
This Yangian was introduced by Nazarov~\cite{n:lmp}
for any positive integer $M $.
For the Yangian of the queer Lie superalgebra $\mathfrak{q}_{ N}$
an analogue of~\eqref{drinfun} was defined by Nazarov~\cite{n:yq}.
The latter Yangian was introduced by Nazarov~\cite{n:lnm}.
Theorem~\ref{thm:drindelt} belongs to Drinfeld~\cite{d:fa}.
Theorem~\ref{thm:hirrep} was stated by Drinfeld~\cite{d:fa}
for $N>n$ only. In full generality this theorem was proved by Arakawa
\cite{a} who also established when the image of an irreducible $\He_n$-module
by the functor~\eqref{drinfun} is not zero.
Our proofs of both theorems follow Arakawa~\cite{a} and Nazarov~\cite{n:yq}.

{\bf Sections~\ref{sec:funecm} and~\ref{sec:parind}.}
Proposition~\ref{prop:dast} and Theorem~\ref{thm:parind}
are due to Khoroshkin and Nazarov~\cite{kn:tg}.
Their antisymmetric versions 
were also obtained by Khoroshkin and Nazarov~\cite{kn:mmj}.
The functor~$\Ec_m$ involves the classical dual pair
$(\gl_{ m},\gl_N)$ of Lie algebras which act on the symmetric algebra~${\Sr \bigl(\CC^m\ot\CC^N\bigr)}$.
The antisymmetric version involves the dual pair
$(\gl_{ m},\gl_N)$ acting on the exterior algebra
$\Lambda \bigl(\CC^m\ot\CC^N\bigr)$. An analogue of $\Ec_m$ for
twisted Yangians was defined by Khoroshkin and Nazarov~\cite{kn:sel,kn:sel:err}.
It involves the dual pairs
$(\sp_{ 2 m},\so_N)$ and $(\so_{ 2 m},\sp_N)$
acting on $\Sr \bigl(\CC^m\ot\CC^N\bigr)$.
These dual pairs were discovered by Howe~\cite{h:tams}.
An antisymmetric version of this analogue
was given by Khoroshkin and Nazarov~\cite{kn:spmj}.
It involves the dual pairs
$(\so_{ 2 m},\so_N)$ and $(\sp_{ 2 m},\sp_N)$
acting on $\Lambda \bigl(\CC^m\ot\CC^N\bigr)$. These dual pairs
were also discovered by Howe~\cite{h:tams}.
All corresponding analogues of Proposition~\ref{prop:dast} and Theorem~\ref{thm:parind}
were given by Khoroshkin and Nazarov~\cite{kn:sel,kn:spmj}.

{\bf Section~\ref{sec:zheloper}.}
Our definition of the operators~\eqref{xis} goes back to the works of
Asherova, Smirnov and Tolstoy~\cite{ast:tmp1,ast:tmp2,ast:mn}.
The collection of operators~\eqref{xis} for all $s\in\Sym_m$
corresponds to the \textit{extremal cocycle} on the group $\Sym_m$
defined by Zhelobenko~\cite{z:ec}. The connection between the works
\cite{ast:tmp1,ast:tmp2,ast:mn,z:ec} was also explained by
Zhelobenko~\cite{z:ep,z:it}. All these works deal with the Weyl group
of any complex reductive Lie algebra $\mathfrak{g}$.
In its present form, the definition of the operators~\eqref{xis} belongs to
Khoroshkin and Ogievetsky~\cite{ko}
who considered any $\mathfrak{g}$.
Propositions~\ref{prop:zprop1}, \ref{prop:zprop2}, \ref{prop:zprop3}
go back to Zhelobenko~\cite{z:ec}.
Our proofs follow Khoroshkin and Nazarov~\cite{kn:tg}.
Theorem~\ref{thm:zbraid} also goes back to Zhelobenko~\cite{z:ec}.
Antisymmetric versions of
Propositions~\ref{prop:zprop1}, \ref{prop:zprop2}, \ref{prop:zprop3}
for $\mathfrak{g}=\gl_{ m}$
were used by Khoroshkin and Nazarov~\cite{kn:mmj}.
For $\mathfrak{g}=\so_{ 2 m},\sp_{ 2 m}$
these results of~\cite{z:ec} were used by
Khoroshkin and Nazarov~\cite{kn:sel,kn:spmj}.
The extremal cocycle on the Weyl group of any
$\mathfrak{g}$ was used by Khoroshkin, Nazarov and Vinberg~\cite{knv}
to describe $\mathfrak{g} $-invariants
in the tensor product $\U(\mathfrak{g})\ot V$
for any finite-dimensional $\mathfrak{g} $-module~$V$.
The proof in that work is geometric.
An algebraic proof of this description was later given by Joseph~\cite{j}.
Extremal cocycles on Weyl groups of simple Lie algebras
$\mathfrak{g}$ were studied by Tarasov and Varchenko~\cite{tv:dec}
and by Etingof and Varchenko~\cite{ev}
as examples of {\it dynamical Weyl groups}.

{\bf Section~\ref{sec:intop}.}
The correspondence between intertwining operators on
$m $-fold tensor products of modules
over $\Y(\gl_N)$ of the
form $\Sr_w^{ n} \bigl(\CC^N\bigr)$
and the results of Zhelobenko~\cite{z:ec} for the Lie algebra~$\gl_{ m}$ was first established by Tarasov and Varchenko~\cite{tv:dkz}.
That work used the classical theorem stating that the images of
$\gl_{ m}$ and $\gl_N$ in $\PD \bigl(\CC^m\ot\CC^N\bigr)$ generate
the commutants of each other, see our Remark~\ref{rem:clad}.
The work~\cite{tv:dkz} was inspired by
the results of Toledano--Laredo~\cite{t:kdt}.
Results relevant to this correspondence were
earlier obtained by Smirnov and Tolstoy~\cite{st:ep}.
Our present construction of the intertwining operator~\eqref{distoper}
provides an explanation of that connection and
appeared in~\cite{kn:tg}.
The identity~\eqref{eqtwo} used in our proof of Proposition~\ref{prop:isis}
was also used by Tarasov and Varchenko~\cite{tv:dec}.
An analogue of this construction for twisted Yangians was given
by Khoroshkin and Nazarov~\cite{kn:sel}.
Antisymmetric versions of this construction and of the analogue
were also given by Khoroshkin and Nazarov~\cite{kn:mmj,kn:spmj}.
The results of~\cite{kn:mmj,knv,kn:spmj} were used by
Khoroshkin and Nazarov~\cite{kn:tams} to give 
realisations of
all irreducible finite-dimensional modules over $\Y(\gl_N)$ and
over the twisted Yangian of $\sp_N$.
The work~\cite{kn:tams} also gives
realisations of all those irreducible finite-dimensional modules
over the twisted Yangian of $\so_N$ where
the action of~$\so_N$
integrates to an action of the complex
special orthogonal group $\mathrm{SO}_N$.
These results of~\cite{kn:tams} are analogous
to the realisations of irreducible finite-dimensional
modules over the quantized universal enveloping algebra of
$\widehat{\mathfrak{sl}}_{N}$ given by Akasaka and Kashiwara~\cite{ak}.
More details on these realisations from the work~\cite{kn:tams}
were later given by Khoroshkin, Nazarov and Papi~\cite{knp}.

{\bf Section~\ref{sec:ohom}.}
The homomorphism~\eqref{al} was found by Olshanski~\cite{o:smd,o:asm}.
Proposition~\ref{arol} first appeared in~\cite{kn:tg}.
Irreducible $\Y(\gl_N) $-modules of the form~\eqref{hll}
were studied by Cherednik~\cite{c:dmj}, Molev~\cite{m:dm},
Nazarov~\cite{n:sel},
Nazarov and Tarasov~\cite{nt:rims,nt:imrn,nt:jram,nt:dmj,nt:imrn:add}.
The antisymmetric version of Proposition~\ref{arol} for
$\Y(\gl_N)$ was studied by Khoroshkin and Nazarov~\cite{kn:mmj}.
The analogue of the homomorphism
\eqref{al} for the twisted Yangians
was found by Olshanski~\cite{o:ty}.
The analogue of our Proposition~\ref{arol} for the twisted Yangians
was given by Khoroshkin and Nazarov~\cite{kn:sel}.
The antisymmetric version of the latter analogue
was also given by Khoroshkin and Nazarov~\cite{kn:spmj}.
Analogues of $\Y(\gl_N) $-modules
\eqref{hll} for the twisted Yangians were studied by Nazarov~\cite{n:sel}
and Molev~\cite{m:sel}. In the setting
of {\it family algebras} of Kirillov~\cite{k},
the $\Y(\gl_N) $-modules~\eqref{hll} and their generalisations
were studied by Joseph~\cite{j:tg,j:sel}.
Analogues of the twisted Yangians for symmetric pairs other than
the pairs $(\gl_N,\so_N)$ and $(\gl_N,\sp_N)$ used in~\cite{o:smd,o:asm,o:ty}
were studied by Molev and Ragoucy~\cite{mr}, Guay and Regelskis~\cite{gr}
and by Lu, Wang and Zhang~\cite{lwz}.

\subsection*{Acknowledgements}

We would like to express our gratitude to the anonymous reviewers for their
thorough evaluation of the manuscript and for their helpful comments
and insightful corrections.
The first author gratefully acknowledges support from the Israel Science Foundation under Grant 3422/24.

\pdfbookmark[1]{References}{ref}
\LastPageEnding

\end{document}